\documentclass[a4paper,11pt]{article} %
\usepackage[vlined]{algorithm2e}
\usepackage[normalem]{ulem}
\usepackage{cancel}

\SetFuncSty{textsc}
\SetKwFunction{frun}{Run} 
\SetKwHangingKw{arun}{\frun}
\SetKwFunction{fset}{Set}
\SetKwHangingKw{aset}{\fset}
\SetKwFunction{fselect}{Select}
\SetKwHangingKw{aselect}{\fselect}
\SetKwFunction{fcompute}{Compute}
\SetKwHangingKw{acompute}{\fcompute}
\SetKwFunction{fsolve}{Solve}
\SetKwHangingKw{asolve}{\fsolve}
\SetKwFunction{festimate}{Estimate}
\SetKwHangingKw{aestimate}{\festimate}
\SetKwFunction{fmark}{Mark}
\SetKwHangingKw{amark}{\fmark}
\SetKwFunction{frefine}{Refine}
\SetKwHangingKw{arefine}{\frefine}
\SetKwFunction{compute}{Compute}
\SetKwFunction{set}{Set}

\newcommand{\osc}{{\rm Osc}}
\newcommand{\pw}{{\rm pw}}
\newcommand{\ctr}{{\rm ctr}}
\newcommand{\dtr}{{\rm dtr}}
\newcommand{\inter}{{\rm I}}
\newcommand{\ip}{{\rm IP}}

\newcommand{\Ebdry}{{\mathcal{E}_{\partial\Omega}}}

{\algorithm}%
{\endalgorithm}

\usepackage{amsmath,amsthm,amssymb,enumerate, amsbsy}
\usepackage[T1]{fontenc}
\usepackage{gensymb}
\usepackage{longtable}
\usepackage[dvipsnames]{xcolor}
\usepackage[square,sort&compress,comma,numbers]{natbib}
\usepackage[sc]{mathpazo}
\usepackage{multirow} 
\usepackage{newtxtext,newtxmath}
\usepackage{subfig}
\usepackage{graphicx}
\usepackage{epstopdf}
\usepackage{hyperref}
\usepackage{booktabs}

\usepackage{cancel}
\usepackage[framemethod=tikz]{mdframed}

\usepackage[colorinlistoftodos]{todonotes}
\usepackage{epsfig, setspace, subfig}
\usepackage{hyphenat}
\usepackage{cancel}
\usepackage[margin=2.5cm]{geometry}
\usepackage{tikz}
\usetikzlibrary{arrows.meta}
\usepackage[titletoc]{appendix}
\usepackage{caption}
\usetikzlibrary{shapes,calc}
\usepackage{verbatim}
\usepackage{mathrsfs}
\usepackage{accents}
\usepackage[utf8]{inputenc}
\usepackage{float}
\restylefloat{table}
\usepackage{multirow,diagbox,tabularx,blindtext,tabulary,tabularht,longtable,blkarray}

\usetikzlibrary{decorations.pathmorphing}
\usetikzlibrary{decorations.pathreplacing}
\usetikzlibrary{positioning}
\usetikzlibrary{shapes}
\usetikzlibrary{arrows}
\usetikzlibrary{patterns}
\usetikzlibrary{fadings}
\usetikzlibrary{plotmarks}
\usetikzlibrary{calc}
\usetikzlibrary{intersections}
\tikzstyle{every picture}+=[font=\footnotesize]
\usepackage{paralist}
\usepackage{empheq}
\usepackage{bbm}
\usepackage{latexsym}           %
\usepackage{enumerate}
\usepackage{enumitem}
\usepackage{algpseudocode}
\usepackage[vlined]{algorithm2e}

\setlist{noitemsep, topsep=0.8ex, partopsep=0pt%
	, leftmargin=3em}
\setlist[1]{labelindent=\parindent}

\newlist{axioms}{enumerate}{1}
\setlist[axioms]{font=\bfseries}

\newlist{alphenum}{enumerate}{1}
\setlist[alphenum]{label=\textbf{(\alph*)}, leftmargin=4em}

\newlist{alphienum}{enumerate}{1}
\setlist[alphienum]{label=\textit{(\alph*)}}

\newlist{romanenum}{enumerate}{1}
\setlist[romanenum]{label=\textit{(\roman*)}}

\newlist{romaninenum}{enumerate*}{1}
\setlist[romaninenum]{label=\textit{(\roman*)}}
\usepackage[vlined]{algorithm2e}
\SetKwIF{If}{ElseIf}{Else}{if}{}{else if}{else}{endif}
\SetKwFor{For}{for}{}{endfor}
\usepackage[noabbrev, capitalise]{cleveref}
\usepackage{tabu}
\usepackage{pgfplots}
\usepackage{float}
\usepackage{subcaption}
\pgfplotsset{compat=1.18}
\crefname{equation}{\unskip}{\unskip}
\creflabelformat{equation}{#2(#1)#3}
\newtheorem{theorem}{Theorem}[section]

\newtheorem{lemma}[theorem]{Lemma}

\theoremstyle{definition}

\theoremstyle{remark}

\newtheorem{rem}[theorem]{Remark}

\numberwithin{equation}{section}

\newcommand{\I}{{\rm I}}
\newcommand{\R}{\mathbb{R}}

\newcommand{\D}{\mathcal{D}}
\newcommand{\T}{\mathcal{T}}
\newcommand{\E}{\mathcal{E}}

\newcommand{\dx}{\,{ \rm d}x}
\newcommand{\ds}{\, {\rm d}s}

\newcommand{\Eint}{\E_{\rm I}}
\newcommand{\cint}{C_{\rm int}}
\newcommand{\csr}{C_{\rm sr}}
\newcommand{\cenrich}{C_{\rm E}}
\newcommand{\ca}{C_{a}}

\newcommand{\norm}[1]{{\vert\kern-0.25ex\vert #1 
		\vert\kern-0.25ex \vert}}

\newcounter{const}
\NewDocumentCommand{\constant}{o}
 {%
  \IfValueTF{#1}%
  {C_{#1}}%
  {\refstepcounter{const}%
  C_{\theconst}}%
 }

\title{Discontinuous Galerkin and $C^0$IP methods for semilinear problems in Smectic-A liquid crystals}

\author{\stepcounter{footnote} \stepcounter{footnote} \stepcounter{footnote} 
 Ruma R. Maity\footnote{Department of Mathematics, Indian Institute of Science, Bangalore, 560012 India, Email: rumaranim@iisc.ac.in
 } $\;\;$
  Shivani Mangal \footnote{Department of Mathematics, Indian Institute of Technology Bombay,  
  Powai, Mumbai - 400076, India. Email: 22d0791@iitb.ac.in, shivanimangal64@gmail.com}  $\;\;$
  Neela Nataraj\footnote{Department of Mathematics, Indian Institute of Technology Bombay, 
  Powai, Mumbai - 400076, India. Email: neela@math.iitb.ac.in} }

\begin{document}

\maketitle
\begin{abstract}

In this paper, we study the discontinuous Galerkin  finite element approximation to  regular solutions of a fourth-order nonlinear  partial differential equation that models the density variations in Smectic-A liquid crystal phase. 
Reduced regularity of the exact solution in polygons and the higher order nature of the nonlinear problem introduce additional challenges in finite element analysis and computations in contrast to  nematic liquid crystal models. 
We establish the existence and local uniqueness of the discrete solution and derive  {\it{a priori}} error estimates in the energy and piecewise $H^1$ norms.  The analysis employs Newton-Kantorovich theorem that relies on the well-posedness of a discrete linearized problem, the local Lipschitz continuity of the second Fréchet derivative of the associated energy functional at a stationary point in the discontinuous Galerkin framework, control of the non-convexity of the bulk potential, and duality arguments. 
An automatic, locally computable choice of the stability parameter that depends only on the mesh
geometry of the triangulation is adopted. Such a choice was previously introduced for $C^0$ interior penalty
discretizations of linear problems with Dirichlet boundary conditions in literature. We adapt it to the
discontinuous Galerkin and $C^0$ interior penalty schemes for the nonlinear problem considered here.
The proposed
choice  guarantees coercivity of the discrete biharmonic bilinear form with an explicit constant.
The theoretical results are illustrated  by computational experiments that are consistent with the predicted convergence behavior. Numerical experiments also illustrate the effect of the user parameter on accuracy and conditioning.
\end{abstract}
\section{Introduction}

{Liquid crystals (LCs)} are a distinct state of matter that exhibit properties intermediate between those of conventional liquids and solid crystals. They combine the fluidity of liquids with the anisotropic optical, electrical, and magnetic properties of crystalline solids. In 1922, {Georges Friedel}  classified liquid crystals into three broad categories: {nematic, cholesteric,} and {smectic} phases (see \cite{virga1994} for details). Among these, {smectic phases} are characterized by the formation of well-defined layers, which can slide over one another similarly to soap films. The term {smectic} is derived from the Latin word {smecticus}, meaning {\it cleaning} or {\it having soap-like properties}.  

\medskip\noindent
Smectic liquid crystals exhibit {positional order} along one direction. Within this class, different subphases exist. In the Smectic-A phase, molecules align perpendicular to the layer plane, maintaining a uniform orientation along the layer normal. In contrast, in the Smectic-C phase, molecules tilt away from the layer normal at a fixed angle. Despite this orientational order, both Smectic-A and Smectic-C phases retain liquid-like properties within the layers, allowing for fluidity and self-healing behavior.  

\medskip\noindent
There are several models that describe Smectic-A liquid crystals \cite{Model_Problem_Xia, BallBedfordModel, PSS-Model, DEGENNESModel, Xia_Farrell_2023}. The model discussed in \cite{Xia_Farrell_2023} describes the behavior of Smectic-A liquid crystals using a phenomenological free energy functional that captures the orientational order and layered structure of smectic phases and is formulated in terms of a real-valued density variation $u(x)$ and a tensor-valued Landau-de Gennes nematic order parameter $\mathbf{Q}(x)$. 
This model is used to study smectic structures under geometric frustration, including focal conic domains, oily streaks, and other defect-mediated textures \cite{Apala_model}, \cite{Model_Problem_Xia}.

\medskip \noindent The finite element analysis of the density equation for Smectic-A liquid
crystals in \cite{Xia_Farrell_2023} is restricted to the $C^0$ interior penalty
method, assumes $u \in H^4(\Omega)$ on convex domains, and relies on an
enrichment operator \cite{Brenner_2010} designed for clamped boundary conditions. These assumptions exclude solutions of reduced regularity on general polygons
and do not match the simply supported boundary conditions of the model. In this paper, we
remove these restrictions by analysing both discontinuous Galerkin (dG) and $C^0$
interior penalty ($C^0$IP) methods for nonhomogeneous simply supported boundary conditions
on polygonal domains, under the weaker assumption
$u \in H^{2+\alpha}(\Omega)$, $\alpha > 0$.

\medskip \noindent
Let { $\Omega\subset \mathbb{R}^2$ be an open, bounded, and connected polygonal domain} with Lipschitz boundary $\partial\Omega$.
The modified Landau-de Gennes (mLdG) energy \cite{Xia_Farrell_2023, Model_Problem_Xia,Apala_model} for the orientational order parameter $\mathbf{Q}(x)$ and the positional order parameter $u(x)$ is given by 
\begin{align*}
   \mathscr{J}(\mathbf{Q}, u)&= \int_\Omega \left(W(u)+\frac{a_0}{2}\big| D^2u +q^2\left(\mathbf{Q}+{\mathbf{I}_2}/{2}\right)u\big|^2+f_n(\mathbf{Q},\nabla\mathbf{Q})\right)\dx,
\end{align*}
with the smectic bulk density $W(u)$ given by
\begin{align}\label{equn:smec-bulkdensity}
    W(u):=\frac{a_1}{2}u^2+\frac{a_2}{3}u^3+\frac{a_3}{4}u^4,
\end{align}
and the LdG free energy $f_n(\mathbf{Q},\nabla\mathbf{Q})$ given by 
\begin{equation*}
    f_n(\mathbf{Q},\nabla\mathbf{Q}) :=
\frac{K}{2}|\nabla\mathbf{Q}|^2+\left(\frac{A}{2}(\text{tr}(\mathbf{Q}^2))+\frac{C}{4}(\text{tr}(\mathbf{Q}^2))^2\right).
\end{equation*}
Here $a_0>0$ is the nematic-smectic coupling parameter, $K$ is a positive elastic constant dependent on the material, $A$ is the rescaled temperature, and $C>0$ is a material-dependent bulk constant.   In the smectic bulk density, $a_1$ is the temperature dependent parameter, and $a_2,a_3$ are material-dependent constants with $a_3>0$, 
$q$ is the wave number of the Smectic-A  layers, inversely proportional to the thickness of smectic layers, and $\mathbf{I}_2$ is the $2\times2$ identity matrix. 

\medskip \noindent 
The energy $\mathscr{J}(\bullet,\bullet)$ under consideration is a generalization of the free energy density discussed in \cite{PSS-Model} and is adapted by using the Landau-de Gennes $\mathbf{Q}$-tensor-valued order parameter in place of the nematic director field.
In the model proposed in \cite{Model_Problem_Xia}, and subsequently investigated in \cite{Apala_model}, the authors focus on the physical interpretation of the phenomenological parameters in the  nematic-smectic coupling
energy, and discuss the Isotropic-Nematic-Smectic phase transition together with the stable smectic phases on a square domain based on the asymptotic arguments on the physical edge length. Furthermore, the existence of global minimizers for the mLdG free energy is established in suitable admissible spaces.

\medskip\noindent For numerical discretizations, the classical conforming finite element methods for fourth order problems, for example Argyris elements \cite[Example 3.2.10]{Brenner} with $P_5$ basis functions having 21 degrees of freedom on each element, are cumbersome. Due to their easier implementation, dG schemes and their variant $C^0$IP method appear more attractive in comparison to conforming discretizations.
Some recent references for finite element analysis for the mLdG energy models are  presented in Table \ref{table:methods_details}. In \cite{Norbert_smectic}, the authors have discussed discretization of the corresponding coupled \textit{linear} system using a mixed formulation and have reported results of the numerical experiments for the non-linear problem. The article \cite{farrell2023finiteelementdiscretizationsmecticdensity} analyzes and compares three finite element formulations for density variation of Smectic-A liquid crystals based on 
conforming elements, the $C^0$IP method,
and a mixed finite element formulation.  The articles \cite{Ruma_dG, Ruma_m2an, Carstensen2025AdaptiveCR,CARSTENSEN202627, ruma_ferronematics} discuss  approximation of the nematic order parameter $\mathbf{Q}$  extensively using conforming and nonstandard lower order finite element methods.

\medskip\noindent
The article \cite{Xia_Farrell_2023} analyses the decoupled {\it nonlinear} model, that is, the case when $q=0$. Following \cite{Xia_Farrell_2023}, we also refer to the decoupled model as Smectic-A model. The analysis of the simpler nonlinear model is crucial for the study of the discretization of the coupled system and is addressed in this article. The energy corresponding to density variation $u$ reads
\begin{equation}\label{energy-zerobdry} 
    \min\limits_{u\in H^2(\Omega)\cap H^1_{g_1}(\Omega)} \mathcal{J}(u)= \int _\Omega \left(\frac{a_0}{2}\left| D^2u \right|^2+W(u)\right)\dx,%
\end{equation}
where $H^1_{g_1}(\Omega):=\{u\in H^1(\Omega):u=g_1  \;\text{on}\; \partial\Omega\}$ %
and $g_1 \in H^{3/2}(\partial\Omega)$ is the boundary data. The corresponding Euler-Lagrange equations in \cite{Xia_Farrell_2023} read 
 $   a_0\nabla\cdot(\nabla\cdot {D}^2 u)+a_1 u+a_2 u^2+a_3 u^3 = 0 \text{ in }\; \Omega,$ with {\it three} boundary conditions $
    u=g_1 ,\; {D}^2 u\cdot {n}={D}^2 g_1  \cdot {n} \text{ on }\partial\Omega.$
Our derivation of Euler-Lagrange equations shows that the  second boundary condition reads $\partial^2u/\partial{n}^2={n}\cdot{D}^2u \:{n} =0$. However, this does not impact the weak formulation in \cite{Xia_Farrell_2023} as for a test function $v\in H^2(\Omega)\cap H^1_0(\Omega)$, the linear form (see the right-hand side of \cite[equation (11)]{Xia_Farrell_2023}) reads
$$ \int_{\partial \Omega} n \cdot (D^2 u \: \nabla v) \ds= \int_{\partial \Omega} n \cdot (D^2u \: \tau \:\partial v/\partial \tau +
D^2u \: n \:\partial v/\partial n) \ds =
\int_{\partial \Omega} (\partial^2u/\partial n^2) \:
(\partial v/\partial n )\ds.
$$
{ The paper \cite{Xia_Farrell_2023} establishes existence of minimizers and error estimates in energy and $L^2$ norms employing the $C^0$IP discretization for the fourth-order problem.}
In this paper, we extend this analysis in three directions: (a) we treat both
the discontinuous Galerkin finite element method (dGFEM) and the $C^0$IP method;
(b) we provide a locally defined penalty parameter, depending only on the mesh
geometry and a user parameter $\omega$, with an explicit discrete coercivity
constant; and (c) we derive error estimates under the weaker regularity
assumption $u \in H^{2+\alpha}(\Omega)$, $\alpha > 0$, where
$\Omega \subset \mathbb{R}^2$ is a polygon.

\begin{table}[ht]
\centering
\footnotesize
\setlength{\tabcolsep}{4pt}
\renewcommand{\arraystretch}{0.95}
\captionsetup{font=scriptsize}
\begin{tabular}{lcc}
\toprule
\textbf{Minimize energy} & \textbf{Reference} & \textbf{Contribution} %
\\ 
\midrule
\textbf{ $\int_\Omega \left(\frac{a_0}{2}\big| D^2u +q^2%
T u\big|^2+\frac{a_1}{2}u^2\right)\dx$} 
& \cite{Norbert_smectic}
& Mixed FEM for a modified linearised  model and 
\\ 
&&implementation for a nonlinear version
\\

\textbf{ $\int_\Omega \left(\frac{a_0}{2}\big| D^2u +q^2{T}u\big|^2+\frac{a_1}{2}u^2\right)\dx$} 
& 
\cite{farrell2023finiteelementdiscretizationsmecticdensity}
& Three FEM based methods for a simplified model\\
&& for density variation with error estimates\\
&&{ for a given $T$ }\\
\textbf{ $\int_\Omega f_n(\mathbf{Q},\nabla\mathbf{Q})\dx$} 
& 
\cite{Ruma_dG, Ruma_m2an, Carstensen2025AdaptiveCR,CARSTENSEN202627, ruma_ferronematics}
& \textit{a priori} and \textit{a posteriori} error analysis 
\\ 
 && for nonstandard FEMs
 \\
\textbf{ $\int_\Omega \left(\frac{a_0}{2}\big| D^2u \big|^2+{\frac{a_1}{2}u^2+\frac{a_3}{4}u^4}\right)\dx$}
& \cite{Xia_Farrell_2023}
& \textit{a priori} error analysis for a $C^0$IP discretization\\
 \textbf{ $\int_\Omega \left(\frac{a_0}{2}\big| D^2u \big|^2+\frac{a_1}{2}u^2+\frac{a_2}{3}u^3+\frac{a_3}{4}u^4\right)\dx$}
& this work
& \textit{a priori} error analysis for dG and $C^0$IP discretizations\\
&& with automatic selection of the penalty parameters\\ 
\bottomrule
\end{tabular}%
\caption{Literature on FEM approximations for the solutions of the mLdG energy.}
\label{table:methods_details}
\end{table}

\medskip \noindent
Given $g_2 \in L^2(\partial \Omega)$, in this paper, we study a more general version of the 
energy corresponding to density variation $u$ from \cite{Xia_Farrell_2023} that reads

\begin{equation}\label{energy} 
    \min\limits_{u\in H^2(\Omega)\cap H^1_{g_1}(\Omega)} \mathcal{J}(u)= \int_\Omega \left(\frac{a_0}{2}\left| D^2u \right|^2+W(u)\right)\dx -a_0\int _{\partial\Omega}  g_2 ({\partial u}/{\partial {n}})\ds.
\end{equation}
This leads to the Euler-Lagrange equations and boundary conditions given by 
\begin{align}
  &  a_0\nabla\cdot(\nabla\cdot {D}^2 u)+a_1 u+a_2 u^2+a_3 u^3 = 0 \text{ in } \Omega\label{pde} \\
  &  u=g_1 ,\; {\partial^2u/\partial{n}^2 =g_2}  \text{ on }\;\partial\Omega\label{boundary}.
\end{align}
\noindent 
There are many results available in the literature for linear and semilinear fourth-order problems approximated using nonstandard finite element methods; see for example, \cite{Gouranga_dG,Enrichment, Brenner_Sung_C0IP, NN-CC-semilinear-abstract, SULI_dG_formulation, Gudi2013}, to cite a few. The papers \cite{Enrichment, Brenner_Sung_C0IP, NN-CC-semilinear-abstract, Gudi2013}  deal with nonstandard finite elements like the nonconforming, dG, $C^0$IP methods for the biharmonic problem with homogeneous clamped boundary conditions; whereas \cite{SULI_dG_formulation, Suli-Mozolevski-dG-biharmonic} discuss dGFEM for the biharmonic problem with nonhomogeneous clamped boundary conditions. In \cite{Gouranga_dG}, the authors approximate the solution of a {fourth-order PDE with quadratic nonlinearity} under {clamped homogeneous boundary conditions} using dGFEM. Several of these works deal with clamped boundary conditions, and the analysis employs a companion operator defined with the help of the Morley interpolation operator. This paper utilizes a different enrichment operator, modified from \cite{NEILAN-enrichment}, for the analysis of the problem under consideration with nonhomogeneous simply-supported boundary conditions.

\medskip\noindent
The {\it novel} contributions of this article are:
\begin{itemize}
  \item dG and $C^0$IP discretizations of a semilinear fourth-order problem
    with nonhomogeneous simply supported boundary conditions on polygons,
    arising in a Smectic-A liquid crystal model;
  \item a locally computable penalty parameter, depending only on the mesh
    geometry and  user parameter $\omega$, with explicit boundedness and
    coercivity constants for both methods;
  \item existence and local uniqueness of the discrete solution, and quadratic
    convergence of Newton's method, by the Newton--Kantorovich theorem;
  \item error estimates in the energy norm (of optimal order) and in the broken
    $H^1$ norm for $u \in H^{2+\alpha}(\Omega)$, $\alpha > 0$, using an
    enrichment operator adapted to the simply supported boundary conditions;
  \item numerical experiments that illustrate the convergence rates, the choice
    of $\omega$, and the existence of multiple discrete solutions.
\end{itemize}

\medskip\noindent
In Section \ref{Preliminary}, we discuss the dG finite element formulation of the problem and present some preliminary results. The boundedness results that are useful to prove a discrete inf-sup condition (in Section \ref{discrete-inf-sup}) and the existence and local uniqueness of the discrete problem (in Section~\ref{NK-application}) are proved in Section \ref{auxiliary}.
 The existence and local uniqueness of the discrete solution and  \textit{a priori} error estimate in the energy norm are proved using Newton-Kantorovich theorem in Section~\ref{NK-application}. Section \ref{sec: lower order} establishes error estimates in lower-order norms. In Section~\ref{c0ip}, the $C^0$IP discretization is discussed and the error estimates are stated. The results of the numerical experiments are presented in Section~\ref{Numerical-Experiments} and Section ~\ref{conclusions} provides concluding remarks and future directions.

\medskip\noindent
Standard notation for Lebesgue and Sobolev spaces and their norms are utilized throughout this paper. For a domain $\D\subset \R^2$, the standard semi-norm and norm on $H^s(\D)$ for real $s$ are denoted by $|\bullet|_{s,\D}$ and $\|\bullet\|_{s,\D}$ (denoted as $|\bullet|_s$ and $\|\bullet\|_s$ when $\D=\Omega$). {Let $(\bullet, \bullet)$  denote the standard $L^2$ inner product and $\|\bullet\|_{L^p}$ denote the standard norm on $L^p(\Omega)$.} { The notation $|\bullet|$ is used to represent the modulus for real numbers and the Frobenius norm for matrices.} 
 Let $D^2\bullet$ denote the Hessian matrix. Note that the $H^2$ semi-norm $|\bullet|_{2,\D}=\|D^2\bullet\|_{0,\D}=(\int_{\D} |D^2\bullet|^2)^{1/2}$ is a norm on $H^2(\D)\cap H^1_0(\D)$ \cite{Poincare_Brenner_H^2}. For real numbers $a>0,\; b>0$, and $\epsilon>0$, Young's inequality reads $ab\leq \frac{a^2}{2\epsilon} +\frac{b^2\epsilon}{2}$. We use the notation $a\lesssim b$ to represent the relation $a \leq C b$ for some generic constant $C$, where $C$ does not depend on the mesh parameter.

\section{Preliminaries}\label{Preliminary}
In this section, we introduce the weak formulation and dG finite element formulation that corresponds to \eqref{pde}-\eqref{boundary}. Some inequalities required in the sequel are also presented in this section.%
\subsection{The weak formulation}\label{continuous-weak-formulation}
The weak formulation that corresponds to \eqref{pde}--\eqref{boundary} seeks $u\in \mathcal{A}(g_1 ):=H^2(\Omega)\cap H^1_{g_1}(\Omega)$ such that 
\begin{equation}\label{pde:weak-formulation}
   {\langle N(u),v\rangle:=} A(u,v)+(DW(u),v)-L(v)=0\; \text{for all}\; v\in V:= H^2(\Omega)\cap H^1_0(\Omega), 
\end{equation}
where $N: H^2(\Omega) \rightarrow V^* $ and for $v,w\in H^2(\Omega)$, 
     $ \displaystyle A(w,v):=a_0\int _{\Omega} D^2 w: D^2 v \dx,$ $ (DW(w),v):=\int _{\Omega}(a_1 w+a_2w^2+a_3 w^3)v \dx,$ $L(v):=a_0\int _{\partial\Omega}  g_2 ({\partial v}/{\partial {n}})\ds$, 
     and 
     equip $V$ with the norm $\|\bullet\|_V:=|\bullet|_{2}$.
In the sequel, we approximate a regular solution  $u$ of \eqref{pde:weak-formulation}. A solution $u$ is said to be regular \cite[Definition 2.4]{Regular_Solution} if the Fr\'echet derivative $DN(u)\in {\mathscr{L}}(V,V^*)$ of $N(\bullet)$ at $u$ defined by  
\begin{align}
    & \langle DN(u)w,v \rangle:=A(w,v)+b_u(w,v) \; \text{for all } w,v \in V \notag\\
   \text{ with } & b_u(w,v):=\int_{\Omega}D^2W(u)wv\dx=\int_{\Omega}(a_1 +2a_2u+3a_3 u^2)wv \dx \label{buDefinition}
\end{align}
is an isomorphism and  the following inf-sup condition is satisfied:
\begin{equation}\label{ciso}
    0<\beta:=\inf\limits_{\substack{w  \in {{V}}\\ \|{w}\|_{V}=1}} \sup\limits_{\substack{v  \in {{V}}\\ \|{v}\|_{V}=1}} \langle DN(u)w, v \rangle. 
\end{equation}
For all $w,v\in V$, the boundedness $|A(w,v)|\leq  a_0 \|w\|_V\|v\|_V$ and coercivity $A(v,v)=a_0\|v\|_V^2    $ hold.

\medskip\noindent

\subsection{The dGFEM formulation}\label{discrete-formulation}\label{discrete-weak-formulation}
Let $\T$ denote a shape-regular triangulation \cite{Ciarlet_book} of the polygonal Lipschitz domain $\overline{\Omega}\subset \R^2$ into compact triangles. 
Let $h_K$ be the diameter of $K$, $h_{\rm max}:= \max\limits_{K\in\T}h_K$ and without loss of generality, we assume that $h_{\max} \leq 1$.
Let $|K|$ denote the area of a triangle $K\in\T$. An interior edge $e$ of $\mathcal{T}$ is the (non-empty, one-dimensional)
intersection $e = \partial K_+ \cap \partial K_-$ of two neighbouring elements
$K_+, K_- \in \mathcal{T}$, and a boundary edge is a (one-dimensional)
intersection $e = \partial K \cap \partial\Omega$ for some $K \in \mathcal{T}$. Let $\Eint$ (resp. $\Ebdry$) denote the set of interior edges (resp. boundary edges) in the triangulation, $\E:=\Eint \cup \Ebdry$, and let $h_e=|e|$ denote the length of an edge $e\in \E$. 
Since $\T$ is shape-regular \cite[Section 2]{Suli-Mozolevski-dG-biharmonic}, there exists a constant $\csr\in (0,1],$ independent of $h_{\max}$, such that $\csr h_K\leq h_e \leq h_K,$ for all $e{\subset} \partial K$ and $K\in \T.$
For a nonnegative integer $s$, define the broken Sobolev space in $\T$ as
  $ H^s(\T)=\{v\in L^2(\Omega):v|_K\in H^s(K)\text{ for all } K\in\T\}$ with piecewise $H^s$ norm and seminorm denoted by $\|\bullet\|_{s,\T}$ and $|\bullet|_{s,\T}$, respectively. Denote the $L^2$ norm on an edge $e$ of $K$ by $\|\bullet\|_{0,e}$.  Let $P_2(K)$ denote the set of all polynomials of degree less than or equal to 2 defined in $K$ and let 
 $  P_2(\T)=\{v\in L^2(\Omega):v|_K\in P_2(K) \text{ for all } K\in\T\}.$ 

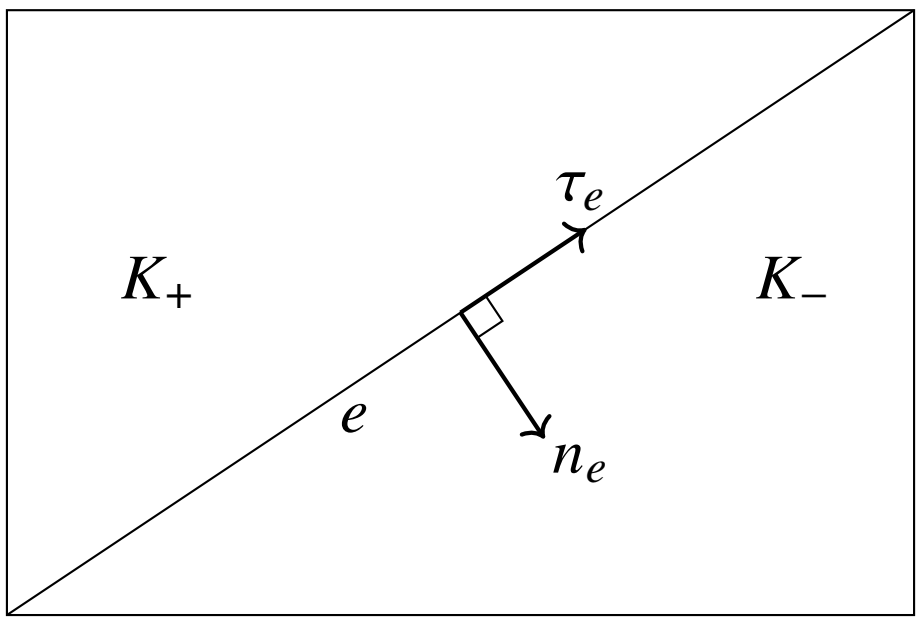
\begin{figure}[h]
  \centering
\begin{tikzpicture}

  \draw[black, thin] (0,0) rectangle (6,4);

  \draw[black, thin] (0,0) -- (6,4);

\pgfmathsetmacro{\ux}{2/sqrt(13)}
  \pgfmathsetmacro{\uy}{-3/sqrt(13)}
  \pgfmathsetmacro{\px}{3/sqrt(13)}
  \pgfmathsetmacro{\py}{2/sqrt(13)}
  \draw[black, thick, ->] (3,2) -- (3 + 4/7.211, 2 - 6/7.211);
  \draw[black, thick, ->] (3,2) -- (3 + 6/7.211, 2 + 4/7.211);

 \pgfmathsetmacro{\s}{0.2} 
 \draw[black, thin]
    ({3 + \s*\ux}, {2 + \s*\uy})
    -- ({3 + \s*\ux + \s*\px}, {2 + \s*\uy + \s*\py})
    -- ({3 + \s*\px}, {2 + \s*\py})
    -- (3, 2);

  \node[black] at (3.8, 1) {\large $n_e$};
  \node[black] at (1.0, 2.2) {\large $K_+$};
  \node[black] at (2.3, 1.3) {\large $e$};
  \node[black] at (5.2, 2.2) {\large $K_-$};
  \node[black] at (3.8, 2.8) {\large $\tau_e$};

\end{tikzpicture}
\caption{An interior edge $e$ shared by two triangles $K_{\pm}$ with the unit normal $n_e$ and unit tangent $\tau_e$}
\label{normal-tangent}
\end{figure}

\medskip\noindent
For any edge $e\in\Eint$, there exist exactly two triangles $K_+$ and $K_-$ such that ${\partial}{K_+}\cap {\partial}{K_-}={e}$. Define the outward normal unit vectors $n_e$ and $-n_e$ on $e$ corresponding to $\partial K_+$ and $\partial K_-$, respectively. For convention, let the unit normal of $e$ be $n_e$, and the unit tangent $\tau_e$ of $e$ be obtained by rotating $n_e$ by a counterclockwise right-angle (see Figure \ref{normal-tangent}). For notational brevity, the vectors $n_e$ and $\tau_e$ are sometimes denoted as $n$ and $\tau$, respectively, when it is clear from the context that the edge under consideration is $e$. 

\medskip\noindent
Define the jump of 
$v\in H^1(\T)$ over $e$ by $[v]_e=(v|_{K_+})|_{e}-(v|_{K_-})|_{e}$ and the average over $e$ by $\{v\}_e=\frac{1}{2}\left((v|_{K_+}){|_e}+(v|_{K_-}){|_e}\right)$. Extend the definition of the jump and the average to an edge lying on the boundary by $[v]_e=v|_e$ and $\{v\}_e=v|_e$ for $e \in \Ebdry$.

\medskip\noindent
For any $\omega>1$, define the local penalty parameters in the dG method as
\begin{align}
    \sigma_{1,e}&:=\left\{\begin{aligned}\label{def_penaltypara_dG}
        &{45 \omega h_e^2}\left(\frac{1}{|K_+|}+\frac{1}{|K_-|}\right)\quad\text{ if } e=\partial K_+\cap \partial K_-\in \Eint\\
        &\frac{180 \omega h_e^2}{|K_+|}\qquad\qquad\qquad\quad\text{ if } e=\partial K_+\cap\partial\Omega\in \Ebdry, \text{ and }\\
    \end{aligned}\right.\\
    \sigma_{2,e}&:= \frac{3\omega h_e^2}{4}\left(\frac{1}{|K_+|}+\frac{1}{|K_-|}\right)\qquad\text{ if } e=\partial K_+\cap \partial K_-\in \Eint. \label{def_penaltypara2_dG}
\end{align}
The definitions of the local penalty parameters are inspired from \cite[equation (1.5)]{local-penalty-parameter} for the $C^0$IP method; the motivation for the precise definition will be clear from {Lemma} \ref{bddA}. The shape-regularity of the triangulation shows that the penalty parameters are bounded; details are provided in \cite{Linear-Neumann}.

\medskip\noindent
The lowest order dG finite element formulation that corresponds to  \eqref{pde}-\eqref{boundary} seeks the zero  $u_{h}\in V_h:=P_2(\T)$ of  the nonlinear operator $N_h: V_h \rightarrow V_h^*$ such that for all $v_{h}\in V_h$,
\begin{equation}\label{discreteProb}
    \langle N_h(u_h),v_h\rangle:=  A_{{h}}(u_{h},v_{h})+(DW(u_{h}),v_{h})-L_{h}(v_{h})=0,
\end{equation}
where for all $w_h, v_h\in V_h$,
\begin{align}\label{Ah_deftn}
A_{h}(w_{h}&,v_{h}):=a_0\big( a_{\pw}(w_{h},v_{h})-J(w_{h},v_{h})-J(v_{h},w_{h})+J_{\sigma}(w_{h},v_{h}) \big) 
\end{align}
\begin{align*}
   \text{ with }\; a_{\pw}(w_{h},v_{h})&:=\sum\limits_{K\in\T}\int _{K} D^2 w_{h}: D^2 v_{h} \dx,\\
J(w_{h},v_{h})&:=\sum_{e\in\Eint} \int_e  \{\partial^2 w_{h}/\partial {n}^2\}_e [\partial v_{h}/\partial {n}]_{e}\ds+\sum_{e\in\E} \int_e  \{\partial^2 w_{h}/\partial {n} \partial {\tau}\}_e [\partial v_{h}/\partial {\tau}]_{e}\ds,\\
   J_{\sigma}(w_{h},v_{h})&:=\sum_{e\in\E} \frac{\sigma_{1,e}}{ h_e ^3}\int_e  [w_{h}]_e [v_{h}]_e\ds+\sum_{e\in\Eint} \frac{\sigma_{2,e}}{ h_e }\int_e  \left[{\partial w_{h}}/{\partial {n}}\right]_e\left[{\partial v_{h}}/{\partial {n}}\right]_e\ds,\\
(DW(w_{h}),v_{h})&:=\int _{\Omega}(a_1 w_{h}+a_2w_{h}^2+a_3 w_{h}^3) v_{h} \dx, \text{ and }\\
    L_{h}(v_{h})&:={a_0\sum\limits_{e\in\Ebdry}\int _e \big(  g_2 ({\partial v_h}/{\partial {n}})-({\partial g_1 }/{\partial {\tau}}) \: ({\partial^2v_{h}}/{\partial {n}\partial {\tau}})+\frac{\sigma_{1,e}}{ h_e ^3} g_1  v_{h}\big)\ds.}
\end{align*}
The details of the derivation of the dG formulation are presented in Appendix \ref{appen: discreter formulation derivation}. For $v\in H^2(\T)$, define the mesh dependent energy norm $\|\bullet\|_{h}$ by
\begin{equation}\label{energy-normdG}
    \|v\|_{h}^2:=\sum\limits_{K\in\T}|v|_{2,K}^2+\sum\limits_{e\in\E}\frac{\sigma_{1,e}}{ h_e ^3}\|[v]_e \|_{0,e}^2+\sum\limits_{e\in\Eint}\frac{\sigma_{2,e}}{ h_e }\left\|\left[{\partial v}/{\partial {n}}\right]_e \right\|_{0,e}^2.
\end{equation}
\begin{rem}[variations of dG]
    All results presented in the sequel (except the $H^1$ estimate of Section \ref{sec: lower order} which uses adjoint consistency) can be extended for variations of dG method with the bilinear form $A_h(\bullet,\bullet)$ defined by
    \begin{align*}
        A_{h}(w_{h}&,v_{h}):=a_0\big( a_{\pw}(w_{h},v_{h})- J(w_{h},v_{h})+\theta J(v_{h},w_{h})+J_{\sigma}(w_{h},v_{h}) \big) \text{ for all } w_h, v_h\in V_h,
    \end{align*}
and $L_h(\bullet)$ defined by
\begin{align*}
    L_{h}(v_{h})&:=a_0\sum\limits_{e\in\Ebdry}\int _e \big(  g_2 ({\partial v_h}/{\partial {n}})+   \theta({\partial g_1 }/{\partial {\tau}}) \: ({\partial^2v_{h}}/{\partial {n}\partial {\tau}})+\frac{\sigma_{1,e}}{ h_e ^3} g_1  v_{h}\big)\ds \text{ for all } v_h\in V_h,
\end{align*}
and for any $\theta\in [-1,1]$. However, for the sake of notational simplicity, we choose $\theta=-1$ in the rest of the sequel.    
\end{rem}
{
\begin{rem}[Extension to 3D]
    The formulation \eqref{discreteProb} is presented for $\Omega\subset \mathbb{R}^2$. For $\Omega\subset \mathbb{R}^3$, the tangential direction for any face $e$ of a tetrahedron $K$ is no longer a single vector in $\mathbb{R}^2$, but rather a plane spanned by two tangential vectors $\tau_1$ and $\tau_2$. This gives rise to the following modified definitions of $J(\bullet, \bullet)$ and $L_h(\bullet)$:
    \begin{align*}
        J(w_{h},v_{h})&:=\sum_{e\in\Eint} \int_e  \{\partial^2 w_{h}/\partial {n}^2\}_e [\partial v_{h}/\partial {n}]_{e}\ds+\sum_{e\in\E} \int_e  \{\partial^2 w_{h}/\partial {n} \partial {\tau_1}\}_e [\partial v_{h}/\partial {\tau_1}]_{e}\ds\\
        &\quad+\sum_{e\in\E} \int_e  \{\partial^2 w_{h}/\partial {n} \partial {\tau_2}\}_e [\partial v_{h}/\partial {\tau_2}]_{e}\ds,\\
        L_{h}(v_{h})&:=a_0\sum\limits_{e\in\Ebdry}\int _e \big( g_2 ({\partial v_h}/{\partial {n}}) -({\partial g_1 }/{\partial {\tau_1}}) \: ({\partial^2v_{h}}/{\partial {n}\partial {\tau_1}})\\
        &\qquad\qquad\qquad-({\partial g_1 }/{\partial {\tau_2}}) \: ({\partial^2v_{h}}/{\partial {n}\partial {\tau_2}})+\frac{\sigma_{1,e}}{ h_e ^3} g_1  v_{h}\big)\ds.
    \end{align*}
The estimates for the terms with tangential derivatives
are expected to carry over with different trace and inverse constants, and the explicit local
parameters $\sigma_{1,e},\sigma_{2,e}$ would have to be recomputed accordingly. This is not,
however, the main difficulty. The best-approximation analysis relies on the enrichment operator
of Lemma~\ref{enrichment}, which is based on the Hsieh--Clough--Tocher macro-element. A
three-dimensional analogue requires a $C^1$ macro-element on tetrahedra, such as the
Worsey--Farin element~\cite{Worsey-Farin}, whose construction is considerably more involved, and the
properties of Lemma~\ref{enrichment} would have to be established for the resulting operator. We do
not pursue this here: the analysis in this paper is restricted to $\Omega\subset\mathbb{R}^2$, and the
three-dimensional case is left for future work.
\end{rem}
}

\subsection{Some standard inequalities}\label{preliminary}
In this subsection, we present a few results that will be useful in the sequel. 
\begin{lemma}[Poincar\'e inequalities]\label{Poincare}
 Let $\Omega$ be a bounded domain in $\R^2$ with Lipschitz boundary $\partial\Omega$. Then, %

\noindent $(a)$ for $v\in H^1(\T)$ and $1\leq p<\infty$,
 $\displaystyle     \|v\|_{L^p}^2\lesssim \left( \sum_{K\in\T}| v|_{1,K}^2+\|v\|_{0,\partial\Omega}^2+\sum_{e\in\Eint}\frac{1}{ h_e }\|[v]_e \|_{0,e}^2\right)$,

\noindent $(b)$ for $v\in  H^2(\T)$, 
  $ \|v\|_{0}^2+\sum\limits_{K\in\T}|v|_{1,K}^2 \lesssim \left(\sum\limits_{K\in\T}|v|_{2,K}^2+\sum\limits_{e\in\E}\frac{1}{ h_e ^3}\|[ v]_e\|_{0,e}^2+\sum\limits_{e\in\Eint}\frac{1}{ h_e }\|[\partial v/\partial n]_e\|_{0,e}^2\right).$ 
\end{lemma}  
\noindent For a proof of $(a)$, see \cite[Theorem 3.7, Remark 3.8]{Poincare_Suli}. For a proof of $(b)$, we refer to  \cite[Theorem 3.1]{Poincare_Brenner_H^2}. \qed

\begin{rem}[norm equivalence]\label{norm_equivalence}
As pointed out in \cite[Remark 3.1]{local-penalty-parameter}, it can be established that 
for a shape-regular triangulation $\T$, the discrete norm $\|\bullet\|_h$ is equivalent to the norm $\|\bullet\|_{\#}$ defined below, which does not include the penalty parameters.  
    \begin{equation*}    \|v\|^2_{\#}:= \sum\limits_{K\in\T}|v|_{2,K}^2+\sum\limits_{e\in\E}\frac{1}{ h_e ^3}\|[v]_e \|_{0,e}^2+\sum\limits_{e\in\Eint}\frac{1}{ h_e }\left\|\left[{\partial v}/{\partial {n}}\right]_e \right\|_{0,e}^2.
\end{equation*} 
 The boundedness and stability constants are independent of the parameter $\sigma_{1,e}$, $\sigma_{2,e}$ (see Lemma~\ref{bddA} for details)  and this  justifies that $\|\bullet\|_h$
is a suitable choice for the energy norm on $V_h$. Although any equivalent norm (say $\|\bullet\|_{\#}$)  also leads to a stable discretization, the stability constant might depend on $\sigma_{1,e}$, $\sigma_{2,e}$. \qed 
\end{rem}

\medskip\noindent
It follows from Lemma~\ref{Poincare}, Remark~\ref{norm_equivalence}, and  elementary manipulations that there exists  $C_{\rm P}>0$ such that the inequality displayed below holds. 
  \begin{equation}\label{PoincareLp}
   \|v\|_{L^p} \leq C_{\rm P}\|v\|_{h}\quad \text{ for all } v\in H^2(\T)\; \text{ and}\; 1
   \leq p < \infty.
\end{equation} 
Also, the embedding result $H^2(\Omega)\hookrightarrow L^p(\Omega)$ shows that there exists $C_{\rm em}>0$ such that 
\begin{equation}\label{embedding}
   \|v\|_{L^p} \leq C_{\rm em}\|v\|_{2}\quad \text{ for all } v\in H^2(\Omega)\; \text{ and}\; 1
   \leq p \leq \infty.
\end{equation} 

\begin{lemma}[trace inequalities]{\cite[(2.10)]{BrennerTrace}}\cite[Theorem 3]{exact-discretetrace}%
\label{trace}
 There exist positive constants $C_{\ctr}$ and $C_{\dtr}$ independent of the mesh size $h_{K}$ such that for any $K\in\T, e\in \E$ with $e\subset \partial K$, and $s\in(1/2,1]$, the following hold: 
      $   (a)\;\|v\|_{0,e}  \leq C_{\ctr}  (h_K^{s-1/2} |v|_{s,K} + h_K^{-1/2} \|v\|_{0,K})$ \text{ for all }  $v\in H^s(K),\;$ and  
      $   (b)\; \|v\|_{0,e} \leq \sqrt{\frac{(r+1)(r+2)h_e}{2|K|}}\|v\|_{0,K}  \text{ for all } \; v\in P_r(K),\; r\geq 0 \;$. 
In the sequel, we also use 
     $   \|v\|_{0,e}  \leq C_{\dtr} h_K^{-1/2} \|v\|_{0,K} $, where 
     $ C_{\dtr} $ depends on $r$ and the shape-regularity constant $C_{\rm sr}$.
\end{lemma}

\begin{lemma}[inverse inequality]\label{inverse inequality}\cite{Exact-inverse}\cite{CC-NN-book} For all $v_h\in V_h$ and $e\in \E$, the  inverse estimate
  $ \|\partial v_h/\partial\tau\|_{0,e}\leq \sqrt{60}h_e^{-1}\|v_h\|_{0,e}$ holds. Moreover, for $v_h\in P_1(e)$, the sharper estimate $ \|\partial v_h/\partial\tau\|_{0,e}\leq \sqrt{12}h_e^{-1}\|v_h\|_{0,e}$ holds.
\end{lemma}   
\begin{lemma}[interpolation estimates]\label{interpolation}
There exists a linear operator $I_{h}:H^{2+\alpha}(\Omega)\to V_h$  
such that for $0\leq\alpha\leq 1$ %
and $v\in H^{2+\alpha}(\Omega)$, we have
 \begin{align*}
  &(a)\, \|v-I_{{h}}v\|_{\ell,K}\leq \cint h_K^{2+\alpha-\ell}\|v\|_{2+\alpha,K}\; \text{ for } \ell=0,1,2,\quad(b)\,
    \|v-I_{h} v\|_{h} \lesssim %
    h_{\rm max}^\alpha \|v\|_{2+\alpha}, \\
&(c)\;\sqrt{\sum_{e\in\E} h_e\|[\partial(v-I_{h}
    v)/\partial n]_e \|_{0,e}^2}+\sqrt{\sum_{e\in\E} h_e\|[\partial(v-I_{h}
    v)/\partial \tau]_e \|_{0,e}^2}\lesssim h_{\rm max}^{1+\alpha}\|v\|_{2+\alpha},\text{ and } \\
    &(d)\;\sqrt{\sum_{e\in\E} \frac{\sigma_{1,e}}{60 h_e}\|[\partial(v-I_{h}
    v)/\partial \tau]_e \|_{0,e}^2}\lesssim h_{\rm max}^{\alpha}\|v\|_{2+\alpha}.
\end{align*}

\medskip \noindent
        \noindent We refer to \cite[Thm.~18.14]{Ern-Guermond} (see also
\cite[Lemma~4.5]{Interpolation_Babuska}) for a proof of $(a)$ and to \cite{Linear-Neumann} for the proofs of  $(b)$--$(d)$. %
In the sequel, the constants absorbed in $\lesssim$ for $(b)$--$(d)$ depend on $C_{\rm int}, C_{\ctr}, \sigma_{1,e}, \sigma_{2,e}$ (which are bounded) and are denoted with the generic notation $C_{\inter}$ for notational simplicity. %
\end{lemma}
\begin{lemma}[enrichment operator]\label{enrichment}%
\cite{Linear-Neumann} %
Let $\widetilde{S}_h^4$ be the finite element space consisting of $P_4$ Hsieh-Clough-Tocher (HCT) macro elements. {Let $|w_h|_J^2:=J_{\sigma}(w_h, w_h)$ be the jump seminorm on $V_h$.} Then there exist $E_{h} : V_h\longrightarrow \widetilde{S}_h^4\cap H^2(\Omega) \cap H^1_0(\Omega)$ and a constant $\Lambda_{\rm E}>0$ 
such that the following estimates hold for $m = 0, 1, 2$.
\begin{align*}
        &(a)\; \sqrt{\sum_{K\in\T}h_K^{2m-4}|w_{h}-E_{h} w_{h}|_{m, K}^2}\leq 
        \Lambda_{\rm E} {|w_{h}|_{J}},\;(b)\quad \|w_{h}-E_{h} w_{h}\|_{h} \lesssim \inf\limits_{w\in V}{|w_{h}-w|_{J}},\;\;\text{ and }\\
        &(c)\; \sqrt{\sum_{e\in\E}h_e^{-1}\| \{\partial (w_{h}-E_{h} w_{h})/\partial {n}\}_e\|_{0,e}^2}+ \sqrt{\sum_{e\in\E}h_e^{-1}\| \{\partial (w_{h}-E_{h} w_{h})/\partial {\tau}\}_e\|_{0,e}^2} \lesssim   {|w_{h}|_{J}}. 
    \end{align*}
     The proof of $(a)$ follows the approach of \cite{NEILAN-enrichment}, with suitable modifications to account for the boundary conditions; a complete proof is provided in \cite{Linear-Neumann}. The proofs of $(b)$--$(c)$ are also presented in \cite{Linear-Neumann}.
     In the sequel, the constants absorbed in $\lesssim$ for $(b)$--$(c)$ depend on $\Lambda_{\rm E
     }, C_{\dtr}, \csr, \sigma_{1,e}, \sigma_{2,e}$, and are denoted with the generic notation $\cenrich$. 
\end{lemma}
{\begin{lemma}[local efficiency estimates]\cite[Lemma 4.4] {Linear-Neumann}\label{bounds_apriori} Recall $A(w,v):=a_0\int _{\Omega} D^2 w: D^2 v \dx$ and $L(v):=a_0\int _{\partial\Omega}  g_2 ({\partial v}/{\partial {n}})\ds$. For $F\in L^2(\Omega)$, let $u\in \mathcal{A}(g_1)$ be a solution of 
    $A(u,v)=(F,v)+L(v)\; \text{for all}\; v\in V:= H^2(\Omega)\cap H^1_0(\Omega)$. For $v_{h}\in V_{h}$, the following estimates hold true:
    \begin{align*}
      &(a)\; \sum\limits_{e\in\Eint} h_e \|[{\partial^2v_h}/{\partial{n}^2}]\|_{0,e}^2  \leq \constant[\ref{jump}]^2\left( |u-v_h|_{2,\T}^2 + \osc_2(F)^2+\osc_2(g_2)^2\right),\\
      &(b)\; \sum\limits_{e\in\Ebdry} h_e\|[({\partial^2v_h}/{\partial{n}^2})-g_2]\|_{0,e}^2  \leq \constant[\ref{jump}]^2\left(|u-v_h|_{2,\T}^2+\osc_2(F)^2+\osc_2(g_2)^2\right),
    \end{align*}
where $\constant{\label{jump}}>0$ is a constant independent of $h_{\rm max}$, $\osc_2(F):=\Bigl(\sum\limits_{K\in \mathcal{T}}h_K^{4}\inf\limits_{\overline{f}\in P_{0}(K)}\|F-\overline{f}\|^2_{0,K}\Bigr)^{1/2}\leq C_{F} h_{\max}^{2}$, and $\osc_2(g_2):=\Bigl(\sum\limits_{e\in \Ebdry}h_e\inf\limits_{\overline{g}\in P_{0}(e)}\|g_2-\overline{g}\|^2_{0,e}\Bigr)^{1/2} \leq C_{g_2} h_{\max}^\alpha$ with $P_0(e)$ (and $P_0(K)$) denoting the set of constants on $e$ (respectively $K$) and $C_F, C_{g_2}>0$.

\end{lemma}

\section{Auxiliary Results}\label{auxiliary}
In this section, we discuss boundedness and coercivity results required for the analysis.

\medskip\noindent
For $\varphi\in  H^2(\Omega)$, it follows from the Cauchy--Schwarz inequality and \eqref{embedding} that
\begin{align}\label{constant D2W}
    \|D^2W(\varphi)\|_{L^\infty}=\|a_1 +2a_2\varphi+3a_3 \varphi^2\|_{L^\infty}\leq|a_1|+2C_{\rm em}|a_2|\|\varphi\|_2+3a_3C_{\rm em}^2\|\varphi\|_2^2=:{C}(\varphi).
\end{align}
\begin{lemma}[boundedness of $b_\varphi(\bullet,\bullet)$]\label{bddB}
 For all $\varphi\in H^2(\Omega)$ and $ w,v\in H^2(\Omega)+ V_h$, it holds $$|b_\varphi(w,v)|\leq C(\varphi)\|w\|_{0}\|v\|_{0}.$$%

\noindent
\end{lemma}
\noindent\textit{Proof.}
Recall the bilinear form $b_{\varphi}(\bullet,\bullet)$ from \eqref{buDefinition} defined by $ b_{\varphi}(w,v):=\int _{\Omega}(a_1+2a_2\varphi+3 a_3 \varphi^2)wv\dx.$ The Cauchy--Schwarz inequality and \eqref{constant D2W} (with $p=\infty$) yield
\begin{align*}
    |b_\varphi(w,v)|&\leq (\|D^2W(\varphi)\|_{L^\infty})\|w\|_{0}\|v\|_{0}\leq C(\varphi) \|w\|_{0}\|v\|_{0}.\qquad \qquad \qquad \qed%
\end{align*}

\begin{lemma}[Boundedness and coercivity of $A_{{h}}(\bullet, \bullet)$]\label{bddA}
Given any $\omega>1$, 
(a) for all  $w_h, v_h \in V_h$, 
$|A_{{h}}(w_{h},v_{h})|\leq 2a_0\|w_{h}\|_{{h}} \|v_{h}\|_{{h}}  $ and
(b) %
for all $v_h\in V_{h}$ and $\constant{\label{ellipticAConstt}}:=a_0(1-\sqrt{1/\omega})>0$,
$A_h(v_h,v_h) \ge\constant[\ref{ellipticAConstt}]\|v_h\|_h^2.$
\end{lemma}
\begin{rem}
    The parameter $\omega >1$ is free and a choice of $\omega$ provides a fixed stability constant $\constant[\ref{ellipticAConstt}]$.  
\end{rem}
\begin{proof}[Proof of boundedness in $(a)$]
 Let $w_h,v_h\in V_h.$  The Cauchy--Schwarz  inequality yields
    \begin{align}\label{equn:bdd0}
    a_{\pw}(w_{h},v_{h})
    \leq |w_{h}|_{2,\mathcal{T}} |v_{h}|_{2,\mathcal{T}}.
    \end{align}
    Elementary manipulations and the Cauchy--Schwarz inequality show
    \begin{align}
    J(w_h,v_h) & =
     \sum_{e\in\Eint}    \int_{e} \left\{ {\partial^2 w_{h}}/{\partial {n}^2} \right\}_e \left[{\partial v_{h}}/{\partial {n}}\right]_e \ds + \sum_{e\in\E} \int_{e} \left\{ {\partial^2 w_{h}}/{\partial {n}\partial\tau} \right\}_e \left[{\partial v_{h}}/{\partial \tau}\right]_e \ds \notag \\  
     & \leq  \sqrt{\sum_{e\in\Eint} \frac{h_e}{\sigma_{2,e}} \norm{\{ {\partial^2 w_{h}}/{\partial {n}^2} \}_e}_{0,e}^2} 
     \sqrt{ \sum_{e\in\Eint} \frac{\sigma_{2,e}}{h_e} \norm{\left[{\partial v_{h}}/{\partial {n}}\right]_e}_{0,e}^2}\notag\\
& \quad + \sqrt{\sum_{e\in\E} \frac{60 h_e}{\sigma_{1,e}} \norm{  \{ {\partial^2 w_{h}}/{\partial {n}\partial\tau}\}_e    }_{0,e}^2} 
 \sqrt{\sum_{e\in\E} \frac{\sigma_{1,e}}{60 h_e} \norm{\left[{\partial v_{h}}/{\partial {\tau}}\right]_e}_{0,e}^2}\label{JP2P2}. 
    \end{align}
Next we estimate the terms appearing on the right hand side of \eqref{JP2P2}. The submultiplicativity of the Frobenius norm leads to $|D^2 w_h(x)\; n|^2  \leq |D^2 w_h(x)|^2 |n|^2 \leq  |D^2 w_h(x)|^2$
for almost every $x\in e$, since $|n|=1$. Hence
\begin{align}\label{normal plus tangent}
    |D^2 w_h(x)\; n\cdot n|^2 +|D^2 w_h(x)\; n\cdot\tau|^2=|D^2 w_h(x)\; n|^2\leq  |D^2 w_h(x)|^2
\end{align}
for almost every $x\in e$.
\noindent
For an edge $e\in \Eint$ shared by the triangles $K_\pm$, the definition of the average, \eqref{normal plus tangent}, and the Young's inequality 
lead to
\begin{align*}
    \|\{{\partial^2 w_h}/{\partial {n}^2}\}_e\|_{0,e}^2+\|\{{\partial^2 w_h}/{\partial {n}\partial\tau}\}_e\|_{0,e}^2&=  \|\{D^2 w_h(x)\; n\cdot n\}_e\|^2 +\|\{D^2 w_h(x)\; n\cdot\tau\}_e\|^2\\
    &\leq \frac{1}{4} \|D^2w_h|_{K_+}+D^2 w_h|_{K_-}\|_{0,e}^2\\
    &\leq \frac{1}{4} \left((1+\gamma)\|D^2w_h|_{K_+}\|_{0,e}^2+(1+\gamma^{-1})\|D^2w_h|_{K_-}\|_{0,e}^2\right).
\end{align*}
This and an application of Lemma \ref{trace}.b for $r=0$ lead to
\begin{align*}
    \|\{{\partial^2 w_h}/{\partial {n}^2}\}_e\|_{0,e}^2+\|\{{\partial^2 w_h}/{\partial {n}\partial\tau}\}_e\|_{0,e}^2&\leq \frac{h_e}{4}\left(\frac{1+\gamma}{|K_+|}\|D^2 w_h\|_{0,K_+}^2+\frac{1+\gamma^{-1}}{|K_-|}\|D^2 w_h\|_{0,K_-}^2\right).%
\end{align*}
The multiplicative constant $\max\{(1+\gamma)/|K_+|,(1+\gamma^{-1})/|K_-|\}$ is minimal when $(1+\gamma)/|K_+|=(1+\gamma^{-1})/|K_-|$. Hence the optimal value $\gamma=|K_+|/|K_-|$ leads to
\begin{align*}
    \|\{{\partial^2 w_h}/{\partial {n}^2}\}_e\|_{0,e}^2+\|\{{\partial^2 w_h}/{\partial {n}\partial\tau}\}_e\|_{0,e}^2&\leq \frac{h_e}{4}\left(\frac{1}{|K_+|}+\frac{1}{|K_-|}\right)\|D^2 w_h\|_{0,K_+\cup K_-}^2.
\end{align*}
  A multiplication with ${ h_e}/{ \sigma_{2,e} }$, the definition of the penalty parameter $\sigma_{2,e}$ from \eqref{def_penaltypara2_dG}, and the identity $\sigma_{1,e}=60\sigma_{2,e}$ for $e\in \Eint$  result in
\begin{align}\label{new_avgbound_dG2}
    \frac{ h_e}{ \sigma_{2,e} } \|\{{\partial^2 w_h}/{\partial {n}^2}\}_e\|_{0,e}^2+\frac{ 60h_e}{ \sigma_{1,e} } \|\{{\partial^2 w_h}/{\partial {n}\partial\tau}\}_e\|_{0,e}^2&\leq \frac{1}{3\omega }\|D^2 w_h\|_{0,K_+\cup K_-}^2.
\end{align}
For a boundary edge $e\in \Ebdry$ with $e\subset \partial K_+$ for some $K_+\in\T$, Lemma \ref{trace}.b (with $r=0$) yields $\|\{{\partial^2 w_h}/{\partial {n}\partial\tau}\}_e\|_{0,e}^2=\|{\partial^2 w_h}/{\partial {n}\partial\tau}\|_{0,e}^2\leq \|D^2 w_h|_{K_+}\|_{0,e}^2\leq \frac{h_e}{|K_+|}\|D^2 w_h\|_{0,K_+}^2.$
This and the definition of $\sigma_{1,e}$ from \eqref{def_penaltypara_dG} result in  
\begin{align}\label{tangential avg on boundary}
    \frac{60 h_e}{  \sigma_{1,e} } \|\{{\partial^2 w_h}/{\partial {n}\partial\tau}\}_e\|_{0,e}^2\leq \frac{1}{3\omega }\|D^2 w_h\|_{0,K_+}^2
\end{align}
for boundary edges $e\in \Ebdry$.
Summing \eqref{new_avgbound_dG2} over the interior edges $e\in \Eint$ and \eqref{tangential avg on boundary} over $e\in \Ebdry$, and using that each triangle has three edges, we obtain
\begin{align}\label{equn:bdd1}
    \sum_{e\in\Eint}\frac{ h_e}{ \sigma_{2,e} } \|\{{\partial^2 w_h}/{\partial {n}^2}\}_e\|_{0,e}^2+\sum_{e\in\E}\frac{ 60h_e}{ \sigma_{1,e} } \|\{{\partial^2 w_h}/{\partial {n}\partial\tau}\}_e\|_{0,e}^2&\leq \frac{1}{\omega  }| w_h|_{2,\T}^2.
\end{align}
An application of Lemma \ref{inverse inequality} provides the bound 
    \begin{align}\label{equn:bdd3}
       \sum\limits_{e\in\E}  \frac{\sigma_{1,e}}{60 h_e } \| [{\partial v_{h}}/{\partial \tau}]_e  \|_{0,e}^2 \leq \sum\limits_{e\in\E} \frac{\sigma_{1,e}}{h_e^3 } \| [v_{h}]_e \|_{0,e}^2.
    \end{align}
A combination of the estimates in \eqref{equn:bdd1}--\eqref{equn:bdd3} in \eqref{JP2P2}, and the discrete Cauchy--Schwarz inequality provide
\begin{align}\label{equn:bdd4}
    J(w_h,v_h) &\leq \frac{1}{\sqrt{\omega }}|w_{h}|_{2,\T}\sqrt{  J_\sigma(v_h,v_h)}.
\end{align}
Analogous arguments show
\begin{align}\label{equn:bdd5}
   J(v_h,w_h) \leq \frac{1}{\sqrt{\omega }}|v_{h}|_{2,\T}\sqrt{  J_\sigma(w_h,w_h)}.
\end{align}
The Cauchy--Schwarz inequality reveals
\begin{align}\label{equn:bdd6}
        J_\sigma(w_{h},v_{h})
       & \leq \sqrt{J_\sigma(w_h,w_h)}\sqrt{J_\sigma(v_h,v_h)}.
\end{align}
The definition of $A_h(\bullet,\bullet)$,  \eqref{equn:bdd0}, \eqref{equn:bdd4}-\eqref{equn:bdd6}, and the discrete Cauchy--Schwarz inequality leads to 
\begin{align*}
     A_{{h}}(w_{h},v_{h})&\leq a_0\sqrt{(1+(1/{\omega }))|w_h|_{2,\T}^2+2J_\sigma(w_h,w_h)}%
      \sqrt{(1+(1/{\omega  }))|v_h|_{2,\T}^2+2J_\sigma(v_h,v_h)}.%
\end{align*}
Since $\omega>1$, $a_0\max\{1+(1/{\omega}),2\}=2a_0$. This and the definition of the norm $\|\bullet \|_h$ conclude the proof of boundedness of $A_h(\bullet, \bullet)$. 
\end{proof}
\begin{proof}[Proof of coercivity in $(b)$]
The definition of $A_{h}(\bullet, \bullet)$ in \eqref{Ah_deftn} leads to \begin{align}\label{equn:coer1}
        A_{{h}}(v_{h},v_{h})-\constant[\ref{ellipticAConstt}]\|v_{h}\|_{h}^2&= (a_0-\constant[\ref{ellipticAConstt}])|v_{h}|_{2,\T}^2-2a_0J(v_{h},v_{h})+(a_0-\constant[\ref{ellipticAConstt}])J_{\sigma}(v_h,v_h).%
    \end{align}
\noindent It follows from \eqref{equn:bdd5} with $w_h=v_h$ and Young's inequality $2ab\le a^2+b^2$ that
\begin{align*}
    2J(v_h,v_h)\le\frac{2}{\sqrt\omega}\,|v_h|_{2,\mathcal T}\sqrt{J_\sigma(v_h,v_h)}
\le\frac1{\sqrt\omega}\Big(|v_h|_{2,\mathcal T}^2+J_\sigma(v_h,v_h)\Big).
\end{align*}
\noindent An application of this in \eqref{equn:coer1} leads to
\begin{align*}%
    A_{{h}}(v_{h},v_{h})-\constant[\ref{ellipticAConstt}]\|v_{h}\|_{h}^2
    &\geq \Big(a_0-\constant[\ref{ellipticAConstt}]-\frac{a_0}{\sqrt{\omega }}\Big)\big(|v_{h}|_{2,\T}^2+J_{\sigma}(v_h,v_h)\big)=\Big(a_0-C_2-\frac{a_0}{\sqrt\omega}\Big)\|v_h\|_h^2.
\end{align*}
The maximum value that $\constant[\ref{ellipticAConstt}]$ can attain is therefore $\constant[\ref{ellipticAConstt}]:=a_0(1-\sqrt{1/\omega })$, which is positive because $\omega>1$. This concludes the proof.
\end{proof}
{
\begin{rem}[boundedness of $A(\chi_h,v_h)$ with $\chi_h:=w_{h}-E_{h} w_{h}$ and $w_h,v_h\in V_h$]\label{boundedAP2P4}  For $e\in\E$, let $K_e$ be the HCT sub-triangle of $K$ containing $e$; with a barycentric split, $|K_e|=|K|/3$. Lemma \ref{trace}.b (with $r=2$) on $K_e$ yields
\begin{align*}
    \|D^2\chi_h\|_{0,e}^2\leq 6 \frac{h_e}{|K_e|}\|D^2\chi_h\|_{0,K_e}^2= 18 \frac{h_e}{|K|}\|D^2\chi_h\|_{0,K_e}^2.
\end{align*}
This and arguments analogous to \eqref{new_avgbound_dG2} yield
\begin{align*}
    \frac{ h_e}{ \sigma_{2,e} } \|\{{\partial^2 \chi_h}/{\partial {n}^2}\}_e\|_{0,e}^2+\frac{ 60h_e}{ \sigma_{1,e} } \|\{{\partial^2 \chi_h}/{\partial {n}\partial\tau}\}_e\|_{0,e}^2&\leq \frac{6}{\omega }\|D^2 \chi_h\|_{0,K_+\cup K_-}^2.
\end{align*}
Distinct edges of $K$ use distinct sub-triangles, so summing over the edges does not produce any factor of 3:
\begin{align*}
     \sum_{e\in \Eint}\frac{ h_e}{\sigma_{2,e} } \|\left\{{\partial^2 \chi_h}/{\partial {n}^2}\right\}_e\|_{0,e}^2+\sum_{e\in \E}\frac{60 h_e}{\sigma_{1,e} } \|\left\{{\partial^2 \chi_h}/{\partial {n}\partial\tau}\right\}_e\|_{0,e}^2\leq \frac{6}{\omega }|\chi_h|_{2,\T}^2.
\end{align*}
Since $E_h w_h\in H^2(\Omega)\cap H^1_0(\Omega)$,  $[\chi_h]=[w_h]$. This and the above displayed inequality yield 
\begin{align}\label{JP4P2}
    J(\chi_h,v_h)\leq \sqrt{6/\omega}|\chi_h|_{2,\T}\sqrt{J_{\sigma}(v_h,v_h)}\leq \sqrt{6}|\chi_h|_{2,\T}\sqrt{J_{\sigma}(v_h,v_h)}
\end{align}
 for $\omega>1$. The identities $J(v_h, \chi_h)=J(v_h, w_h)$ and $J_{\sigma}(\chi_h,v_h)=J_{\sigma}(w_h, v_h)$ hold owing to $E_h w_h\in H^2(\Omega)\cap H^1_0(\Omega)$. Hence the estimates in the proof of Lemma \ref{bddA}.a apply. This yields 
$$|A_{{h}}(\chi_h, v_{h})|\leq a_0\ca\|v_{h}\|_{{h}} \|\chi_h\|_{{h}} \text{ for all } w_h, v_h \in V_h$$
with $\ca=2+\sqrt{1/\omega}+\sqrt{6/\omega}$.
\end{rem}
}

\noindent Next we obtain {two key estimates} that are technical and are used frequently in the error analysis.
\begin{lemma}[bounds for $A_h(\bullet,\bullet)$]\label{boundedA}
 (a)  Let $f\in L^2(\Omega)$ and $\alpha\in[0,1]$ be arbitrary. Let $\xi\in H^{2+\alpha}(\Omega)\cap V$ be the solution of $A(\xi,w)=(f,w)$ for all $w\in V$. For any $w_{h}\in V_h$, there exists $\constant[\ref{BoundedAConsttHom}] > 0$, independent of $w_h$ and $h_{\max}$, 
 such that
    $
        A_{h}(I_{h}\xi,w_{h}-E_{h} w_{h}) \leq a_0\constant{}\label{BoundedAConsttHom} \left(h_{\rm max}^\alpha \|\xi\|_{2+\alpha}+\osc_2(f)\right)|w_{h}|_{J}.$ 

\medskip\noindent    
(b) Let $u\in H^{2+\alpha}(\Omega)\cap H^1_{g_1}(\Omega)$ be a solution of \eqref{pde:weak-formulation}. For any $w_{h}\in V_h$ and $\alpha\in[0,1]$, there exists $\constant[\ref{BoundedAConsttNonHom}] > 0$,  independent of $w_h$ and $h_{\max}$,  
such that
     $
         A_{h}(I_{h} u,w_{h}-E_{h} w_{h})- L_{h}(w_{h}-E_{h} w_{h}) \leq a_0\constant{}\label{BoundedAConsttNonHom} \big(h_{\rm max}^\alpha\|u\|_{2+\alpha}+\osc_2(DW(u))+\osc_2(g_2)\big)|w_{h}|_{J}.
    $
\end{lemma}
\begin{rem}[Oscillation of $DW(u)$]\label{osc DW}
Since $u\in H^2(\Omega)\subset H^1(\Omega)\cap L^\infty(\Omega)$ and $DW$ is a polynomial,
$DW(u)\in H^1(\Omega)$ with $\nabla DW(u)=D^2W(u)\nabla u$. Choosing $\bar f=0$, respectively the
elementwise mean of $DW(u)$ together with the Poincar\'e inequality
$\|v-\bar v\|_{0,K}\le\pi^{-1}h_K|v|_{1,K}$ on  $K$ yields
\[
\mathrm{Osc}_2(DW(u))\le\min\big\{h_{\max}^2\,\|DW(u)\|_{0},\ \pi^{-1}h_{\max}^3\,C(u)\,|u|_{1}\big\},
\]
with $C(u)=|a_1|+2|a_2|\|u\|_{L^\infty}+3a_3\|u\|_{L^\infty}^2\le|a_1|+2|a_2|C_{\rm em}\|u\|_2
+3a_3C_{\rm em}^2\|u\|_2^2$ as in Lemma~3.1. In particular,
$\mathrm{Osc}_2(DW(u))=O(h_{\max}^2)\le O(h_{\max}^\alpha)$ for $0<\alpha\le1$ and $h_{\max}\le1$. In the sequel we use $\mathrm{Osc}_2(DW(u))\leq C_{\rm DW}h_{\max}^\alpha$ where $C_{\rm DW}:=\min\{\|DW(u)\|_{0},\ \pi^{-1}\,C(u)\,|u|_{1}\}$.
\end{rem}
\begin{proof}[Proof of Lemma \ref{boundedA}.a.]
{
\medskip \noindent   Let $w_{h}\in V_h$ be arbitrary. Introduce $\chi_h:=w_{h}-E_{h} w_{h}$, where $\chi_h\in H^2(\T)$ and is a $P_4$ polynomial on the HCT refinement. 
\noindent
The definition of $a_{\pw}(\bullet,\bullet)$, an integration
by parts, and the fact that $D^2(I_{h}\xi)$ is a constant matrix lead to
\begin{align*}
     a_{\pw}(I_{h}\xi,\chi_h)&=\sum\limits_{K\in\T}\int _{K} D^2 (I_{h}\xi): D^2 \chi_h \dx=\sum\limits_{K\in\T}\int _{\partial K} D^2 (I_{h}\xi) n \cdot\nabla\chi_h\ds.
\end{align*}
The identities $\nabla\chi_h=(\partial\chi_h/\partial n) n+(\partial\chi_h/\partial \tau)\tau$, $D^2 (I_{h}\xi) n\cdot n=\partial^2 (I_h\xi)/\partial n^2$, and $D^2 (I_{h}\xi) n\cdot \tau=\partial^2 (I_h\xi)/\partial n \partial\tau$ show that the  boundary integral on the right hand side of the above displayed inequality can be rewritten as jumps and averages over the edges to obtain 
\begin{align}\label{equn:IBP-apw}
     a_{\pw}(I_{h}\xi,\chi_h)
     &=\sum_{e\in\E} \int_e  [\partial^2 (I_{h}\xi)/\partial {n}^2]_e  \{\partial \chi_h/\partial {n}\}_e \ds \notag \\
     &\quad+\sum_{e\in\Eint} \int_e  [\partial^2 (I_{h}\xi)/\partial n\partial \tau]_e  \{\partial \chi_h/\partial {\tau}\}_e \ds+J(I_h\xi,\chi_h).
\end{align}
This, the definition of $A_{h}(\bullet,\bullet)$, and $[\xi]_e=0$ for all $e\in\E$, $[\partial\xi/\partial n]_e=0$ for all $e\in \Eint$, and elementary manipulations lead to 
\begin{align}
    A_{h}(I_{h}\xi,\chi_h)
    &=  a_0\Big(\sum_{e\in\E} \int_e  [\partial^2 (I_{h}\xi)/\partial {n}^2]_e  \{\partial \chi_h/\partial {n}\}_e \ds+\sum_{e\in\Eint} \int_e  [\partial^2 (I_{h}\xi)/\partial n\partial {\tau}]_e  \{\partial \chi_h/\partial {\tau}\}_e \ds 
     \notag\\  &
    \quad -J(\chi_h,I_{h}
    \xi)+J_{\sigma}(I_{h}\xi-\xi,\chi_h)\Big)=:a_0(T_1+T_2-T_3+T_4).\label{3210}
\end{align}

\medskip \noindent We next obtain the bounds for $T_1$-$T_4$. The explicit constants appearing in the bounds for $T_1$--$T_4$ below are presented in the first block of Table~\ref{Constants section 3}.

\smallskip\noindent {\it Step 1} (bound of $T_1$). The Cauchy–Schwarz inequality yields
\begin{align*}
   T_1&:= \sum\limits_{e\in\E}\int _e [\partial^2 (I_{h}\xi)/\partial {n}^2]_e  \{\partial \chi_h/\partial {n}\}_e \ds\leq \sqrt{ \sum_{e\in\E}h_e\|[\partial^2 (I_{h}\xi)/\partial {n}^2]_e \|_{0,e}^2}\sqrt{\sum_{e\in\E}h_e^{-1}\| \{\partial \chi_h/\partial {n}\}_e\|_{0,e}^2}.
\end{align*} 
An application of Lemma \ref{bounds_apriori}.a, b (with $g_1=g_2=0$) and Lemma \ref{enrichment}.c yields
\begin{align*}
    T_1\leq \constant[\ref{jump}]\cenrich\left(|I_h\xi-\xi|_{2,\T}+\osc_2(f)\right)|w_h|_{J}\lesssim \big(h_{\rm max}^{\alpha} \|\xi\|_{2+\alpha}+\osc_2(f)\big)|w_h|_{J}
\end{align*}
with Lemma \ref{interpolation}.b in the last step.

\begin{table}[t]
\centering
\scriptsize
\setlength{\tabcolsep}{4pt}
\renewcommand{\arraystretch}{0.95}
\captionsetup{font=scriptsize}

\begin{tabular}{|c|c|c|}
\hline
\textbf{Lemma} & \textbf{Term(s)} & \textbf{Constant} \\
\hline

\multirow{4}{*}{Lemma \ref{boundedA}.a}
& $T_1$ & $\sqrt{2}\constant[\ref{jump}]\cenrich\max\{1,C_{\inter}\}$ \\
\cline{2-3}
& $T_2$ & ${2\sqrt{3}\,C_{\rm E}} (\sigma_{\min})^{-1/2}C_{\inter}$ \\
\cline{2-3}
& $T_3$ & $\sqrt{6}\,C_{\inter}\Lambda_{\rm E}$ \\
\cline{2-3}
& $T_4$ & $C_{\inter}$ \\
\hline

\multirow{5}{*}{Lemma \ref{boundedA}.b }
& $T_1, T_6$ & $\constant[\ref{jump}]\cenrich  C_{\inter} $ \\
\cline{2-3}
& $T_2$ & ${2\sqrt{3}\,C_{\rm E}} (\sigma_{\min})^{-1/2} C_{\inter}$ \\
\cline{2-3}
& $T_3, T_4$ & $\sqrt{6}C_{\inter}\,\Lambda_{\rm E}$ \\
\cline{2-3}
& $T_5$ & $C_{\inter}$ \\
\hline

\end{tabular}

\caption{Absorbed constants in the proof of Lemma \ref{boundedA}}
\label{Constants section 3}
\end{table}

\medskip\noindent 

\noindent
{\it Step 2} (bound of $T_2$). An application of the Cauchy--Schwarz inequality followed by Lemma \ref{inverse inequality} yields
\begin{align*}
    T_2 &:= \sum_{e\in\Eint} \int_e  [\partial^2 (I_{h} \xi)/\partial {n} \partial {\tau}]_e  \{\partial \chi_h/\partial {\tau}\}_e \ds\\
    &\leq \; \sqrt{12}\sqrt{ \sum_{e\in\Eint}h_{e}^{-1}\|[\partial (I_{h}\xi)/\partial {n}]_e \|_{0,e}^2}\sqrt{\sum_{e\in\E}h_e^{-1}\| \{\partial \chi_h/\partial {\tau}\}_e\|_{0,e}^2}\\
    &\leq \; 2\sqrt{3} \cenrich |w_h|_{J}\sqrt{ \sum_{e\in\Eint}h_{e}^{-1}\|[\partial (\xi-I_{h}\xi)/\partial {n}]_e \|_{0,e}^2}
\end{align*}
with $[\partial \xi/\partial n]_e=0$ for all $e\in \Eint$ and Lemma \ref{enrichment}.c in the last step.  Hence}
\[
T_2
\le {2\sqrt{3}\,C_{\rm E}} (\sigma_{\min})^{-1/2}\,\|\xi-I_h\xi\|_h\,|w_h|_J ,
\]
where $\sigma_{\min}:=\min_{e}\sigma_{2,e}>0$. Lemma \ref{interpolation}.b then gives
$T_2\lesssim h_{\max}^\alpha\|\xi\|_{2+\alpha}|w_h|_J$.

\noindent
{\it Step 3} (bound of $T_3$).  
The estimate \eqref{JP4P2} yields $T_3: = J( \chi_h,I_{h}\xi)  \leq \sqrt{6}| \chi_h|_{2,\T}|I_h\xi-\xi|_{J}$ with  $[\partial\xi/\partial n]_e=0$ for all $e\in \Eint$, $[\xi]_e=0$ for all $e\in \E$ in the last step. Apply Lemma \ref{enrichment}.a (with $m=2$) and Lemma \ref{interpolation}.b  to conclude $T_3\lesssim h_{\rm max}^{\alpha}\|\xi\|_{2+\alpha}|w_h|_{J}.$

\medskip
\noindent {\it Step 4} (bound of $T_4$). Recall that $T_4:= J_{\sigma}(I_{h}\xi-\xi,\chi_h)$. The bound  $ T_4 \lesssim %
  h_{\rm max}^{\alpha}  \|\xi\|_{2+\alpha} |w_h|_J$ follows easily from the Cauchy--Schwarz inequality with  Lemma \ref{interpolation}.b and $|\chi_h|_{J}=|w_h|_J$. %

\medskip
\noindent{\it Step 5} (conclusion). A substitution of the bounds for $T_1$ to $ T_4$ from  Steps 1-4 
in \eqref{3210} 
shows 
\begin{align}\label{alpha=1}
    A_{h}(I_{h}\xi,\chi_h)\lesssim a_0 %
    \big(h_{\rm max}^{\alpha} \|\xi\|_{2+\alpha}+\osc_2(f)\big)|w_{h}|_{J},
\end{align}
where the constant in $\lesssim$ %
is the sum of constants in the bounds for $T_1$ to $T_4$ from Table \ref{Constants section 3}. 
\end{proof}
\begin{proof}[Proof of Lemma \ref{boundedA}.b.] 
An integration by parts applied to $a_\pw(I_{h} u,\chi_h)$, cancellation and rearrangement of terms as described in \eqref{equn:IBP-apw} provide
\begin{align*}
     a_{\pw}(I_{h}u,\chi_h)
     &=\sum_{e\in\E} \int_e  [\partial^2 (I_{h}u)/\partial {n}^2]_e  \{\partial \chi_h/\partial {n}\}_e \ds \notag \\
     &\quad+\sum_{e\in\Eint} \int_e  [\partial^2 (I_{h}u)/\partial n\partial \tau]_e  \{\partial \chi_h/\partial {\tau}\}_e \ds+J(I_h u,\chi_h).
\end{align*}
This, the definition of $L_{h}(\bullet)$, and the fact that $[u]_e=[\partial u/\partial n]_e=0$ for all $e\in\Eint$ and $u=g_1$ on $\partial\Omega$ yield
\begin{align}
   A_{h}&(I_{h} u,\chi_h)- L_{h}(\chi_h)\notag\\
   &=a_0\bigg(\sum_{e\in\Eint} \int_e  [\partial^2 (I_{h} u)/\partial {n}^2]_e  \{\partial \chi_h/\partial {n}\}_e \ds +\sum_{e\in\Eint} \int_e  [\partial^2 (I_{h} u)/\partial {n}\partial \tau]_e  \{\partial \chi_h/\partial {\tau}\}_e \ds\notag\\
   &\quad-\sum_{e\in\Eint} \int_e  \{\partial^2 \chi_h/\partial n^2\}_e [\partial(I_{h}
    u)/\partial n]_e \ds-\sum_{e\in\E} \int_e  \{\partial^2 \chi_h/\partial n\partial\tau\}_e [\partial(I_{h}
    u-u)/\partial \tau]_e \ds \notag\\
    &\quad+J_{\sigma}(I_{h} u-u,\chi_h)+\sum_{e\in\Ebdry} \int_e  (\partial^2 (I_{h} u)/\partial {n}^2-g_2) (\partial \chi_h/\partial {n})\ds\notag\\
    &\quad:=a_0(T_1+T_2-T_3-T_4+T_5+T_6).\label{bddA1new}
\end{align}  
An application of the Cauchy--Schwarz inequality followed by Lemma \ref{bounds_apriori}.a (with $f=DW(u)$) and Lemma \ref{enrichment}.c yields
\begin{align*}
    T_1 &:= \sum\limits_{e\in\Eint}\int _e [\partial^2 (I_{h}u)/\partial {n}^2]_e  \{\partial \chi_h/\partial {n}\}_e \ds\\
    &\leq \;\sqrt{ \sum_{e\in\Eint}h_e\|[\partial^2 (I_{h}u)/\partial {n}^2]_e \|_{0,e}^2}\sqrt{\sum_{e\in\Eint}h_e^{-1}\| \{\partial \chi_h/\partial {n}\}_e\|_{0,e}^2} \\
    &\leq  \;\constant[\ref{jump}] \cenrich \left(|u - I_{h}u |_{2,\T}+\osc_2(DW(u))+\osc_2(g_2)\right)|w_h|_{J}.
\end{align*}
Lemma \ref{interpolation}.a shows $T_1\lesssim \left(h_{\max}^{\alpha}\|u\|_{2+\alpha}+\osc_2(DW(u))+\osc_2(g_2)\right)|w_h|_{J}$. %
The estimate $T_2\lesssim    h_{\rm max}^{\alpha}\| u \|_{2+\alpha}|w_{h}|_{J}$ follows analogous to the estimate of $T_2$ in the proof of Lemma \ref{boundedA}.a.
\medskip\noindent
Arguments analogous to the proof of Step 3 in Lemma \ref{boundedA}.a along with $[\partial u/\partial n]_e=0$ for all $e\in \Eint$  yield  
\begin{align*}
    T_3&:= \sum_{e\in\Eint} \int_e  \{\partial^2 \chi_h/\partial {n}^2\}_e  [\partial (I_{h} u)/\partial {n}]_e  \ds
    \lesssim h_{\rm max}^{\alpha} \|u\|_{2+\alpha}| w_h|_J.
\end{align*}
Arguments analogous to \eqref{JP4P2} yield
\begin{align*}
  T_4& :=   \sum_{e\in\E} \int_e  \{\partial^2 \chi_h/\partial {n} \partial {\tau}\}_e  [\partial (I_{h} u-u)/\partial {\tau}]_e  \ds \leq 
     \sqrt{6}|\chi_h|_{2,\T}\sqrt{\sum_{e\in\E}\frac{\sigma_{1,e}}{60 h_e}\|[\partial (I_{h} u-u)/\partial \tau]_e \|_{0,e}^2}.
\end{align*}
An application of Lemma \ref{enrichment}.a and Lemma \ref{interpolation}.d results in $T_4\lesssim h_{\rm max}^{\alpha}\|u\|_{2+\alpha}|w_h|_J$.
The Cauchy--Schwarz inequality and Lemma \ref{interpolation}.b yield
\begin{align*}
  T_5:=J_{\sigma}(I_{h} u-u,\chi_h) \lesssim   %
  h_{\rm max}^{\alpha} \|u\|_{2+\alpha} |w_h|_J.
\end{align*}
An application of the Cauchy--Schwarz inequality followed by Lemma \ref{bounds_apriori}.b (with $f=DW(u)$) and Lemma \ref{enrichment}.c yields
\begin{align*}
    T_6 &:= \sum_{e\in\Ebdry} \int_e  (\partial^2 (I_{h} u)/\partial {n}^2-g_2)( \partial \chi_h/\partial {n})\ds\\
    &\;\leq \sqrt{ \sum_{e\in\Ebdry}h_e\|\partial^2 (I_{h}u/\partial {n}^2) -g_2\|_{0,e}^2}\sqrt{\sum_{e\in\Ebdry}h_e^{-1}\| \partial \chi_h/\partial {n}\|_{0,e}^2} \\
    &\;\leq  \constant[\ref{jump}] \cenrich \left(|u - I_{h}u |_{2,\T}+\osc_2(DW(u))+\osc_2(g_2)\right)|w_h|_J. %
\end{align*}
Lemma \ref{interpolation}.a shows $T_6\lesssim \left(h_{\max}^{\alpha}\|u\|_{2+\alpha}+\osc_2(DW(u))+\osc_2(g_2)\right)|w_h|_{J}$.
This completes the proof with $\constant[\ref{BoundedAConsttNonHom}]$ as the sum of constants in the estimates of $T_1$ to $T_6$ from the second block of Table \ref{Constants section 3}.
\end{proof}

\section{Discrete inf-sup condition}\label{discrete-inf-sup}
In this section, we establish a discrete inf-sup condition that will be helpful  for proving existence and uniqueness of a local solution of the discrete problem. Recall the bilinear forms $A_h(\bullet, \bullet)$ and $b_\eta(\bullet, \bullet)$ from \eqref{Ah_deftn} and \eqref{buDefinition}, respectively. For all $v_{h},w_{h}\in V_h$ and $\eta\in H^2(\Omega)+ V_h$, define $\langle DN_{h}(\eta)\bullet,\bullet\rangle$ by
\begin{equation}\label{dis-bilin}
    \langle DN_{h}(\eta)v_{h},w_{h} \rangle:=A_{h}(v_{h},w_{h})+b_\eta(v_{h},w_{h}).
\end{equation}
\begin{theorem}\label{discreteInfSup}
    Let $u$ be a regular  solution of  \eqref{pde:weak-formulation} with $u\in H^{2+\alpha}(\Omega) \cap H^1_{g_1}(\Omega), 0<\alpha\leq 1$. For 
    a sufficiently small discretization parameter $h_{\rm max}$, there exists a constant $\beta_0>0$
    such that the discrete inf-sup condition in \eqref{diso} holds.    \begin{equation}\label{diso}
    \beta_0<\beta_h:=\inf\limits_{\substack{v_{h}  \in {V_h}\\ \|{v_{h}}\|_{h}=1}} \sup\limits_{\substack{w_{h}  \in {V_h}\\ \|{w_{h}}\|_{h}=1}} \langle DN_{h}(u)v_{h}, w_{h} \rangle.
\end{equation}
\end{theorem}
\begin{proof}
The proof is inspired by the abstract result in \cite{NN-CC-semilinear-abstract}; but modified for dG schemes with nonhomogeneous simply-supported  boundary conditions. Let $v_{h}\in V_h$ with $\|v_{h}\|_{h}=1$ satisfy 
\begin{align*}
    \beta_h:=
    \sup\limits_{\substack{w_{h}  \in {V_h}\\ \|{w_{h}}\|_{h}=1}} \langle DN_{h}(u)v_{h}, w_{h} \rangle =:\norm{A_h(v_h, \bullet)+b_u(v_h, \bullet)}_{V_h^*}.
\end{align*}
The proof is divided into five steps. The first step defines auxiliary linear problems and the regularity of their solutions. The second step utilises the fact that $u$ is a regular solution and establishes a bound for $\|E_h v_h\|_{V}$. The third and fourth steps  bound the terms obtained in Step 2.
Step 5 consolidates the estimates and concludes the proof. 

\noindent {\it Step 1} (auxiliary linear problems). 
Let $0<\bar{\alpha}\leq 1$ denote the elliptic regularity index of $\Omega$ for the linear problem
\begin{equation}\label{linear problem}
  z\in V:\qquad A(z,w)=(g,w)\quad\text{for all }w\in V,
\end{equation}
that is, $\|z\|_{2+\bar{\alpha}}\leq C_{\rm reg}\|g\|_0$ for all $g\in L^2(\Omega)$ and $C_{\rm reg}$ denoting the regularity constant \cite{BlumRannacher1980}.
    For $v\in V+V_h$, Lemma \ref{bddB} implies $b_u(v,\bullet)\in L^2(\Omega)$. Therefore, for a given $v_{h}\in V_h$ with $\|v_{h}\|_{h}=1$, there exist $\xi$ and $ \eta\in H^{2+\bar{\alpha}}(\Omega)\cap H^1_0(\Omega), 0<\bar{\alpha}\leq 1,$ that solve the auxiliary linear equations:
    \begin{align}
        A(\xi,w)&=b_u(v_{h},w)\quad\text{ for all }\; w\in V ,\;\label{p11}\\
        A( \eta,w)&=b_u(E_{h} v_{h},w)\quad\text{ for all }\; w\in V.\label{p12}
    \end{align}
Since $\|v_h\|_h=1$, the elliptic regularity of the biharmonic problem, %
Lemma \ref{bddB}, and \eqref{PoincareLp} yield 
\begin{equation}\label{313}
    \|\xi\|_{2+\bar{\alpha}}\leq  C_{\rm reg} \|b_u(v_{h},\bullet)\|_{0}\leq 
    C_{\rm reg} C(u)  { C_{\rm P}}.
\end{equation}

\medskip\noindent
\noindent {\it Step 2} (bound of $\|E_h v_h\|_V$ and a consequence). 
Since $u$ is a regular solution of \eqref{pde:weak-formulation}, the continuous inf-sup condition \eqref{ciso} and the auxiliary problem in  \eqref{p12} yield
\begin{align}\label{equn:infsup3}
   \beta \|E_{h} v_{h} \|_{V}\leq \|A(E_{h} v_{h},\bullet)+b_u(E_{h} v_{h},\bullet)\|_{V^*}=\|A(E_{h} v_{h}+ \eta,\bullet)\|_{V^*}= a_0 \|E_{h} v_{h}+ \eta\|_{V}.
\end{align}
A triangle inequality leads to
\begin{align}\label{315}
  \|E_{h} v_{h} + \eta\|_{V}  \leq \|v_h-E_{h} v_{h}\|_{h}+\|v_{h}+\xi\|_{h}+\|\xi- \eta\|_{V}.
\end{align}
A use of this and Lemma \ref{enrichment}.b (with $w=-\xi$) in \eqref{equn:infsup3} provides %
\begin{align}\label{equn:inf-sup4}
   \|E_{h} v_{h} \|_{V}  &\leq 
 a_0  \beta^{-1}   (\cenrich +1 )\|v_{h}+\xi\|_{h} + a_0  \beta^{-1} \|\xi- \eta\|_V. %
\end{align}
\begin{table}[t]
\centering
\scriptsize
\setlength{\tabcolsep}{2pt}
\renewcommand{\arraystretch}{0.8}
\captionsetup{font=scriptsize}

\resizebox{0.75\linewidth}{!}{%
\begin{tabular}{|c|c|}
\hline
$\constant{}\label{coff-infsup}:=a_0 \beta^{-1}(\cenrich+1)+\cenrich$
&
$\constant{}\label{coff-infsup2}:=a_0 (\cenrich+1) (\cint+\sqrt{6}C_{\inter})$\\
\hline
$\constant{}\label{infsup7}:=\big(a_0 \constant[\ref{BoundedAConsttHom}] + \constant[\ref{coff-infsup2}] + \constant[\ref{ellipticAConstt}] C_{\inter} \big) C_{\rm reg} C(u) {C_{\rm P}}$&
$\constant{}\label{infsup1}:=C_{\rm P}^3 C_{\inter} \|u\|_{2+\alpha} \times $
\\
 $\qquad \qquad+a_0 \constant[\ref{BoundedAConsttHom}]C(u)C_{\rm P}+ \big(1 + \constant[\ref{coff-infsup}]^{-1}\constant[\ref{ellipticAConstt}] \beta^{-1}\big) C(u) {C_{\rm P}} \Lambda_{\rm E}$& $\qquad \qquad \big(3 a_3 (C_{\rm P} C_{\inter}+2 C_{\rm em}) \|u\|_{2+\alpha} + 2|a_2|\big)$  \\
\hline

\end{tabular}%
}

\caption{Constants in Theorem \ref{discreteInfSup} and Lemma \ref{perturbed}.}
\label{Constants section 4}
\end{table}
The triangle inequality yields $ 1= \norm{v_h}_h \leq  \|v_h-E_h v_h \|_h+  \|E_h v_h\|_{V}.$ This, Lemma \ref{enrichment}.b (with $w=-\xi$) (once again), and \eqref{equn:inf-sup4} yield 
\begin{align}\label{dis-infsup-final}
    1 \leq \constant[\ref{coff-infsup}]  \| v_{h} + \xi \|_h + a_0 \beta^{-1} \|\xi -\eta\|_{V}\leq   \constant[\ref{coff-infsup}] (  \| v_{h} +I_h \xi\|_h + \|\xi-I_h \xi \|_h) + a_0 \beta^{-1} \|\xi -\eta\|_{V}
\end{align}
with a use of triangle inequality in the last step and $\constant[\ref{coff-infsup}]$ displayed in Table \ref{Constants section 4}.

 \medskip

\noindent {\it Step 3} (estimate for $\|v_{h}+I_{h}\xi\|_{h}$).
Since $v_{h}+I_{h}\xi\in V_h$, Lemma \ref{bddA} implies that there exists $w_{h}\in V_h$ with $\|w_{h}\|_{h}=1$ such that 
\begin{align}
    \constant[\ref{ellipticAConstt}] \|v_{h}+I_{h}\xi\|_{h}\leq &A_{h}(v_{h}+I_{h}\xi,w_{h})=\langle DN_{h}(u)v_{h}, w_{h}\rangle+b_u(v_{h},E_{h} w_{h}-w_{h}) 
     \notag\\
     & +A_{h}(I_{h}\xi,w_{h}-E_h w_h) +(A_{h}(I_{h}\xi, E_h w_{h})-A(\xi,E_{h} w_{h}))\label{318}
\end{align}
with the definition of $\langle DN_{h}(u)\bullet, \bullet \rangle$, elementary manipulations, and \eqref{p11} in the last step. Now we estimate the terms on the right hand side of \eqref{318}.
An application of Lemma \ref{bddB}, \eqref{PoincareLp}, and  Lemma \ref{enrichment}.a (with $m=0$) together with $\|v_h\|_h= 1$ and $\|w_h\|_h=1$ reveals
\begin{align}\label{320}
    b_u(v_{h},E_{h} w_{h}
    -w_{h})\leq C(u) C_{\rm P} \|v_{h}\|_{h} \|E_{h} w_{h}-w_{h}\|_0
    \leq C(u)C_{\rm P}\Lambda_{\rm E} h_{\rm max}^2.
\end{align}
Lemma \ref{boundedA}.a (with $f=b_u(v_{h},\cdot)$) and $\|w_h\|_h=1$ (used once again) provide
\begin{align}\label{3200}
        A_{h}(I_{h}\xi,w_{h}-E_{h} w_{h})&\leq a_0\constant[\ref{BoundedAConsttHom}] \big(h_{\rm max}^{\bar{\alpha}} \|\xi\|_{2+\bar{\alpha}}+h_{\max}^2C(u)C_{\rm P}\big)
    \end{align}
{with the fact that $\osc_2(f)$ is of order $O(h_{\rm max}^2)$ in the last step.}
In the definition of $A_h(I_{h}\xi, E_h w_{h})$, the term $J(I_{h}\xi, E_h w_{h})=0$ as  $[\partial (E_{h} w_{h})/\partial n]_e=0=[\partial (E_{h} w_{h})/\partial \tau]_e$ for all $e\in \Eint$ and $\partial (E_{h} w_{h})/ \partial \tau=0$  along the boundary from the Dirichlet boundary condition $E_{h} w_{h}=0$ on $\partial \Omega$. {Moreover,  $J_\sigma(I_{h}\xi, E_h w_{h})=0$  holds as
$[E_{h} w_{h}]_e=0$ for all $e\in \mathcal{E}$ in addition.}
Therefore, we obtain
\begin{align}
  A_{h}(I_{h}\xi, E_h w_{h})-A(\xi,E_{h} w_{h}) =a_0\bigl(a_{\pw}(I_{h}\xi-\xi, E_h w_{h})-J( E_h w_{h},I_{h}\xi)\bigr).
  \label{3180}
\end{align}
The Cauchy--Schwarz inequality  
and Lemma  \ref{interpolation}.a yield 
\begin{align}\label{equn:infsup5}
  a_{\pw}(I_{h}\xi-\xi, E_h w_{h}) \leq    |I_h\xi-\xi|_{2,\T} \|E_h w_h\|_{V} \leq  \cint h_{\rm max}^{\bar{\alpha}}  \|\xi\|_{2+\bar{\alpha}}\|E_h w_h\|_{V}.
\end{align}
Arguments analogous to \eqref{JP4P2}, with $\chi_h=w_h-E_h w_h$ replaced by $E_h w_h$, lead to the following bound for $J( E_h w_{h},I_{h}\xi) $:
\begin{align*}
    J( E_h w_{h},I_{h}\xi) &\leq \sqrt{6}\|E_h w_h\|_V\sqrt{J_{\sigma}(I_h\xi-\xi,I_h\xi-\xi)}%
\end{align*}
Lemma \ref{interpolation}.b leads to the bound $J( E_h w_{h},I_{h}\xi)\leq \sqrt{6}
C_\I h_{\rm max}^{\bar{\alpha}} \|E_h w_h\|_V \|\xi\|_{2+\bar{\alpha}} $. This, \eqref{equn:infsup5} applied to \eqref{3180} together with Lemma \ref{enrichment} yield  
\begin{align}\label{equn:infsup7}
     A_{h}(I_{h}\xi, E_h w_{h})-A(\xi,E_{h} w_{h})  \leq \constant[\ref{coff-infsup2}]h_{\rm max}^{\bar{\alpha}}\norm{\xi}_{2+\bar{\alpha}},
\end{align}
where 
 $\|w_h\|_h=1$ is used in the last step.
A combination of {\eqref{320}--\eqref{3200}  and \eqref{equn:infsup7}} in \eqref{318} provides
\begin{align}\label{322}
   \constant[\ref{ellipticAConstt}] \|v_{h}+I_{h}\xi\|_{h}&\leq \langle DN_{h}(u)v_{h}
    , w_{h} \rangle +  C(u) {C_{\rm P}}\Lambda_{\rm E}  h_{\rm max}^{\bar{\alpha}} + (a_0\constant[\ref{BoundedAConsttHom}]+ \constant[\ref{coff-infsup2}] )h_{\rm max}^{\bar{\alpha}} \|\xi\|_{2+\bar{\alpha}}.
\end{align}

\medskip

\noindent {\it Step 4} (bound for $\|\eta-\xi\|_{V}$). For the choice $w= \eta-\xi \in V,$  the coercivity of the bilinear form $A(\bullet,\bullet)$ and \eqref{p11}-\eqref{p12} yield
\begin{align*}
    a_0\| \eta-\xi\|_{V}^2=A(\eta-\xi,\eta-\xi)=b_u(E_{h} v_{h}-v_h,\eta-\xi)
\end{align*}
 Lemma \ref{bddB}, \eqref{PoincareLp}, and Lemma \ref{enrichment}.a (with $m=2$) yield 
 $$b_u(E_{h} v_{h}-v_h,\eta-\xi) \leq  C(u) {C_{\rm P}}\|E_{h} v_{h}-v_{h}
    \|_0 \|\eta-\xi\|_{V}\leq C(u) {C_{\rm P}}\Lambda_{\rm E}h_{\rm max}^2 \|\eta-\xi\|_{V}.$$  
 with  $\|v_h\|_h=1$ in the last step. The last two displayed inequalities, together with
$h_{\max}^{2}\le h_{\max}^{\bar{\alpha}}$ (valid since $h_{\max}\le 1$ and $\bar{\alpha}\le 2$), yield
\begin{equation}\label{314}
a_0  \| \eta-\xi\|_{V} \leq 
   C(u){C_{\rm P}} \Lambda_{\rm E}h_{\rm max}^{\bar{\alpha}}.
\end{equation}

\medskip

\noindent {\it Step 5} (conclusion).
A substitution of \eqref{322}, \eqref{314}, and Lemma \ref{interpolation}.b in \eqref{dis-infsup-final}, and a use of  $\|\xi\|_{2+\bar{\alpha}}\leq C_{\rm reg} C(u) {C_{\rm P}}$ (from \eqref{313}) leads to 
 $$ \constant[\ref{coff-infsup}]^{-1}\constant[\ref{ellipticAConstt}]   \leq   \langle DN_{h}(u)v_{h}   , w_{h} \rangle  +\constant[\ref{infsup7}] h_{\rm max}^{\bar{\alpha}}. $$
This concludes the proof with 
$
\beta_0:=  \constant[\ref{coff-infsup}]^{-1}\constant[\ref{ellipticAConstt}] /2$ and  $h_{\rm max}<h_0:=({ \constant[\ref{coff-infsup}]^{-1}\constant[\ref{ellipticAConstt}] } /{2\constant[\ref{infsup7}]})^{1/\bar{\alpha}}$. 
\end{proof}
\noindent
The next lemma establishes discrete inf-sup condition for the perturbed bilinear form $\langle DN_{h}(I_{h} u)\bullet,\bullet \rangle$.  For $v_{h}, w_{h}\in V_h$,   recall from \eqref{dis-bilin}, 
$  \langle DN_{h}(I_{h} u)v_{h},w_{h} \rangle=A_{h}(v_{h},w_{h})+b_{I_{h} u}(v_{h},w_{h})$ 
with
\begin{equation*}
    b_{I_{h} u}(v_{h},w_{h})=\int_{\Omega}D^2W(I_{h} u)v_h w_h \dx=\int_{\Omega}(a_1 +2a_2 I_h u+3a_3 (I_h u)^2) v_h w_h\dx. 
\end{equation*}

\begin{lemma}[stability of perturbed bilinear form]\label{perturbed}
    Let $u$ be a regular solution of \eqref{pde:weak-formulation}  with $u\in H^{2+\alpha}(\Omega) \cap H^1_{g_1}(\Omega), 0<\alpha\leq 1$.
Let $I_{h} u$ be the interpolation of $u$ from Lemma \ref{interpolation}. For a sufficiently small discretization parameter $h_{\rm max}$, the perturbed bilinear form $\langle DN_{h}(I_{h} u)\bullet,\bullet \rangle$ satisfies the following discrete inf-sup condition
\begin{equation}\label{disopurturbed}
    0<{\beta_0}/{2}\leq\inf\limits_{\substack{v_{h} \in {V_h}\\ \|{v_{h}}\|_{{h}}=1}} \sup\limits_{\substack{w_{h}  \in {V_h}\\ \|{w_{{h}}}\|_{{h}}=1}} \langle DN_{{h}}(I_{h} u)v_{{h}}, w_{{h}} \rangle .
\end{equation}
\end{lemma}
\begin{proof}
For $\Tilde{u}=u-I_{h} u$, the definition of $b_{u-\Tilde{u}}(\bullet,\bullet)$ from \eqref{buDefinition} leads to the identity
\begin{align*}
     b_{u-\Tilde{u}}(v_{h},w_{h})&
     =b_{u}(v_{h},w_{h})+\int_{\Omega}(3a_3\Tilde{u}^2-6a_3u\Tilde{u}-2a_2\Tilde{u})v_{h}w_{h} \dx.
\end{align*}
This and the definition of $DN_{h}(\bullet)$ in \eqref{dis-bilin} yield 
    \begin{align}\label{equn:inf-supII2}
    \langle DN_{h}(I_{h} u)v_{h},w_{h}    \rangle &
    =\langle DN_{h}( u)v_{h},w_{h} \rangle +(b_{u-\Tilde{u}}(v_{h},w_{h})- b_{u}(v_{h},w_{h}) )\notag \\&= \langle DN_{h}( u)v_{h},w_{h} \rangle+\int_{\Omega}(3a_3\Tilde{u}^2-6a_3u\Tilde{u}-2a_2\Tilde{u})v_{h}w_{h} \dx.
\end{align}
A use of the H$\ddot{\text{o}}$lder's inequality, the  Poincar\'e inequality \eqref{PoincareLp}, and \eqref{embedding} leads to 
\begin{align}\label{equn:inf-supII1}
    \int_{\Omega}(3a_3\Tilde{u}^2-6a_3u\Tilde{u}-2a_2\Tilde{u})v_{h}w_{h} \dx & \leq C_{\rm P}^3(3a_3C_{\rm P}\|\Tilde{u}\|^2_{h}+6a_3C_{\rm em}\|u\|_2 \|\Tilde{u}\|_{h}+2|a_2|\|\Tilde{u}\|_{h})\|v_{h}\|_{h}\|w_{h}\|_{h}\notag\\
    &\leq \constant[\ref{infsup1}]h_{\rm max}^\alpha \|v_{h}\|_{h}\|w_h\|_h
\end{align}
with Lemma \ref{interpolation}.b for the bound of $\norm{\Tilde{u}}_h$ in the last step. A combination of \eqref{equn:inf-supII2}  and \eqref{equn:inf-supII1} leads to
\begin{align*}
  \sup\limits_{\substack{w_{h}  \in {V_h}\\ \|{w_{{h}}}\|_{{h}}=1}} \langle DN_{h}(I_{h} u)v_{h},w_{h} \rangle&\geq \sup\limits_{\substack{w_{h}  \in {V_h}\\ \|{w_{{h}}}\|_{{h}}=1}} \langle DN_{h}( u)v_{h},w_{h} \rangle - \constant[\ref{infsup1}]h_{\rm max}^\alpha.
\end{align*}
for $v_h\in V_h$ with $\|v_h\|_h=1$. Therefore, Theorem \ref{discreteInfSup} reveals that 
\begin{align*}
\inf\limits_{\substack{v_{h} \in {V_h}\\ \|{v_{h}}\|_{{h}}=1}} \sup\limits_{\substack{w_{h}  \in {V_h}\\ \|{w_{{h}}}\|_{{h}}=1}}    
 \langle DN_{h}(I_{h} u)v_{h},w_{h} \rangle
    &\geq \beta_0-\constant[\ref{infsup1}]h_{\rm max}^\alpha \geq  \beta_0/2
\end{align*}
 for a sufficiently small choice of $h_{\rm max}<h_2:=\text{min}\{h_0,h_1\}$ with $h_1:=(\beta_0/{2\constant[\ref{infsup1}]} )^{1/\alpha}.
 $
 This concludes the proof.
\end{proof}
\section{\textit{A priori} error estimates}\label{NK-application}
The proof of \textit{a priori} error estimates is based on an application of the Newton-Kantorovich theorem stated next.
 \begin{theorem}[Newton-Kantorovich]\cite{Kantorovich_1948,zeidler}\label{Kantorovich theorem}
		Let $Z,Y$ be Banach spaces, and  $\mathscr{L}(Y, Z)$ denote the Banach space of bounded linear operators of $Y$ in $Z$. 	Suppose that the mapping $\mathscr{N} : {\rm G} \subset Z \rightarrow Y$ is Fr\'echet differentiable on an open convex set ${\rm G}$, and the derivative  
			$D\mathscr{N}(\bullet)$ is Lipschitz continuous on ${\rm G}$ with Lipschitz constant $\mathfrak{L}$. 
			For a fixed starting point $x^0 \in {\rm G}, $ the inverse $D\mathscr{N}(x^0)^{-1}$ exists as a continuous operator on $Y.$ The real numbers $\mathfrak{a}$ and $\mathfrak{b}$ are chosen such that 
			\begin{align}\label{eq:4.9}
			\norm{D\mathscr{N}(x^0)^{-1}}_{\mathscr{L}(Y;Z )} \leq \mathfrak{a} \quad \text{and} \quad \norm{D\mathscr{N}(x^0)^{-1}\mathscr{N}(x^0)}_{Z} \leq \mathfrak{b}
			\end{align}
			and $h^*:=\mathfrak{abL}\leq \frac{1}{2}.$ Suppose, the first approximation $x^1:= {x^0}- D\mathscr{N}(x^0)^{-1}\mathscr{N}(x^0) $ has a property that the closed ball $\overline{B}_Z(x^1,\mathfrak{r}):= \{x\in Z|\, \norm{x-x^1}_Z \leq \mathfrak{r}  \}$ lies within the domain of definition ${\rm G},$  where $\mathfrak{r}= \frac{1-\sqrt{1-2h^*}}{\mathfrak{a L}}-{\mathfrak{b}}.$ Then 
				$(a)$ there exists a solution $x\in \overline{B}_Z(x^1,\mathfrak{r})$ to $\mathscr{N}(x)=0$ and the solution is unique on $\overline{B}_Z(x^0,\mathfrak{r}^*)\cap {\rm G}$ with $\mathfrak{r}^*=\frac{1+\sqrt{1-2h^*}}{\mathfrak{a L}}, $ and
				$(b)$ the Newton's scheme with initial iterate $x^0$ leads to a sequence  $x^n:= {x^{n-1}}- D\mathscr{N}(x^{n-1})^{-1}\mathscr{N}(x^{n-1}) $ in $\overline{B}_Z(x^0,\mathfrak{r}^*)$, which converges to $x$ with error bound $	\norm{x^n-x}_{Z}\leq \frac{(1-(1-2h^*)^{\frac{1}{2}})^{2^n}}{{2^n}\mathfrak{a L}}, \quad n=0,1, \dots$ .\qed
			
		\end{theorem}

\noindent Define 
\begin{align*}
\boxed{
\mathfrak{a} := 2\beta_0^{-1},
 \hspace{1cm} \mathfrak{b}:=2\beta_0^{-1}\constant[\ref{NK-Nh}]h_{\rm max}^\alpha, \hspace{0.5cm} \text{and}\;\;
\mathfrak{L} := 2C_{\rm P}^3\Big(|a_2| +3a_3 \big(C_{\rm P}+C_{\rm P}C_{\inter}\|u\|_2+\|u\|_{L^4}\big)\Big) 
}
\end{align*}
where $\constant[\ref{NK-Nh}]$ is the sum of the constants appearing in Table \ref{Constants section 5}.

\begin{theorem}[existence and local uniqueness of discrete solution]\label{kantorovich}
    Let $u\in H^{2+\alpha}(\Omega)\cap H^1_{g_1}(\Omega)$ be a regular  solution of ${\langle N(u),v\rangle}  $ $=0$ for all $v\in V$ in \eqref{pde:weak-formulation}. 
    The following results hold true:
    \begin{enumerate}
        \item [(a)] If $h_{\max}$ is small enough that Lemma \ref{perturbed} holds and $\mathfrak{abL}\leq 1/2$, then there exists a solution $u_{h}\in V_h$ to $\langle N_{h}(u_{h}),v_{h}\rangle=0 \;\text{ for all }\; v_{h}\in V_h$ in \eqref{discreteProb} 
        such that  $\|u-u_{h}\|_{h}\leq \rho$, where $\rho:=C_{\inter}h_{\rm max}^\alpha\|u\|_{2+\alpha}+({1-\sqrt{1-2\mathfrak{abL}}})/{\mathfrak{aL}}$. %
        \item [(b)] Moreover, if $\rho \mathfrak{aL}\leq 1/2$ and $2\rho <  1$, then there is at most one root $u_h$ to $N_h$ with $\|u-u_h\|_h\leq \rho$.
        \item [(c)] {If $\mathfrak{abL}< 1/2$, then the Newton scheme with initial iterate $I_h u$ converges quadratically to the root $u_h$ to $N_h$ in (a).}
    \end{enumerate}
\end{theorem}
\begin{rem}[error estimate]\label{errordG}
    A straightforward algebraic manipulation shows $({1-\sqrt{1-2\mathfrak{abL}}})/{\mathfrak{aL}} \le 2 \mathfrak{b}$ in Theorem \ref{kantorovich}.a,  and hence the following error estimate in the energy norm holds:
    \begin{align*}
        \|u-u_h\|_h\leq C_{\inter}h_{\rm max}^\alpha\|u\|_{2+\alpha}+2\mathfrak{b}=(C_{\inter}\|u\|_{2+\alpha}+4\beta_0^{-1}\constant[\ref{NK-Nh}]\big)h_{\rm max}^\alpha
    \end{align*}
     with the definition of $\mathfrak{b}$ in the last step.
\end{rem}

 \begin{centering}
     
 \begin{tikzpicture}[scale=0.6, background rectangle/.style={fill=black}, 
                 ]

\draw[blue!50!black, thick] (1,0) circle (4.5cm);

\filldraw[purple!90!black] (1,0) circle (1.5pt) node[below, purple!90!black] {$x^0$};

\filldraw[purple!90!black] (-1.2,0) circle (1.5pt) node[below right, 
                          purple!90!black] {$x^1$};

\draw[green!50!black, thick] (-1.2,0) circle (1.8cm);

\draw[green!50!black, dotted] (-1.2,0) -- +(-130:1.8cm) 
     node[midway, above, left, green!50!black] {$\mathfrak{r}$};

\draw[green!50!black, thick,-{Stealth}] (-2.2,-0.8) -- +(-125:.5cm) ;    

\draw[green!50!black, thick,-{Stealth}] (-2,-0.5) -- +(52:.8cm) ;    

\filldraw[purple!90!black] (-1.7, 1.1) circle (1.5pt) 
          node[above, magenta!70!black] {$x$};

\draw[blue!50!black, dotted] (1,0) -- (4.3, 3)
node[midway, below, right, blue!50!black] {$\mathfrak{r}^*$};

\draw[blue!50!black, thick,-{Stealth}] (2.8,1.2) -- +(-138:2cm) ;    

\draw[blue!50!black, thick,-{Stealth}] (3.4,1.72) -- +(42:1.5cm) ;  

\draw[white!10!black, dotted] (-1.2,0) -- (1,0)
node[midway, above, black] {$\leq \mathfrak{b}$};
\draw[black, thick,-{Stealth}] (0.4,0.4) -- +(0:0.6cm) ;    

\draw[black, thick,-{Stealth}] (-.6,0.4) -- +(180:.6cm) ;

\end{tikzpicture}

   \end{centering}     

\begin{proof} The proof is divided into six steps. The first step sets up the framework for the Newton-Kantorovich theorem. The second and third steps discuss the Lipschitz continuity bound $\mathfrak{L}$ of $D\mathscr{N}(\cdot)$ and the bound $\mathfrak{a}$ in \eqref{eq:4.9}, %
respectively. Step 4 discusses a key identity that is needed to determine the bound $\mathfrak{b}$ in \eqref{eq:4.9},
while Steps 4(a)-(c) establish the auxiliary estimates required therein.
Step 5 establishes $h^*= \mathfrak{abL}\leq 1/2$ and ensures the inclusion property. Step 6 concludes the proof with the existence of a locally unique solution of \eqref{discreteProb} and the error bounds in the energy norm.

\medskip

\noindent  \textit{Step 1 (sets up the framework for the Newton-Kantorovich theorem).}
Choose the Banach space $Z=V_h$ with the norm $\norm{\bullet}_{h}$ and $Y:=V_h^*.$ Set ${\rm G}:=B_h(I_{h} u,1)=\{v_h\in V_h: \|I_hu-v_h\|_h<1\} $, a convex, open subset of $V_h$.
The map $\mathscr{N}: {\rm G} \rightarrow V_h^*$ defined by $\langle \mathscr{N}(w_h),v_{h} \rangle{:=\langle N_h(w_h),v_h\rangle}$ for all $v_{h} \in V_h$
is Fr\'echet differentiable on $V_h$. Set the initial iterate $x^0=I_h u$ of the Newton scheme. 

\medskip

\noindent \textit{Step 2 (verifies the Lipschitz continuity of $DN_h$).}
Let  $u_{h}, \widetilde{u}_{h}\in B_h(I_{h} u,1) \subset V_h$. For $v_{h}, w_h \in V_h,$ the definition of $D{N_h}(u_{h})$ from \eqref{dis-bilin} leads to the identity $$\langle (DN_h(u_{h})-DN_h(\widetilde{u}_{h}))v_{h},  w_h \rangle= b_{u_{h}}(v_{h}, w_h)-b_{\widetilde{u}_{h}}(v_{h}, w_h).$$ This reveals
\begin{align}
    \|DN_h(u_{h})-DN_h&(\widetilde{u}_{h})\|_{\mathcal{L}\left(V_h,V_h^*\right)}
    =\sup\limits_{\substack{v_{h}  \in {{V_h}}\\ \|{v_{h}}\|_{{h}}=1}}\sup\limits_{\substack{w_{h}  \in {{V_h}}\\ \|{w_{h}}\|_{{h}}=1}} |b_{u_{h}}(v_{h},w_{h})-b_{\widetilde{u}_{h}}(v_{h},w_{h})|.\label{NKLipschitz}
\end{align}
The definition of the bilinear form $b_{u_{h}}(\bullet,\bullet)$ and a cancellation of the linear terms yield
\begin{align}
    b_{u_{h}}(v_{h},w_{h})-b_{\widetilde{u}_{h}}(v_{h},w_{h})
    &=\int _{\Omega}\left(2a_2(u_{h}-\widetilde{u}_{h})+3a_3 (u_{h}^2-\widetilde{u}_{h}^2)\right)v_{h} w_{h} \dx\notag.
\end{align}
The H$\ddot{\text{o}}$lder's inequality and the Poincar\'e inequality \eqref{PoincareLp}  provide
\begin{align}\label{equn:per-err-b}
    |b_{u_{h}}&(v_{h},w_{h})-b_{\widetilde{u}_{h}}(v_{h},w_{h})|\notag\\&\leq2|a_2| \|u_{h}-\widetilde{u}_{h}\|_{L^3} \|v_{h}\|_{L^3}\|w_{h}\|_
    {L^3}+ 3a_3\|u_{h}-\widetilde{u}_{h}\|_{L^4}\|u_{h}+\widetilde{u}_{h}\|_{L^4} \|v_{h}\|_{L^4}\|w_{h}\|_{L^4}
    \notag \\&\leq C_{\rm P}^3(2|a_2| +3a_3 \|u_{h}+\widetilde{u}_{h}\|_{L^4} ) \|u_{h}-\widetilde{u}_{h}\|_{h}  \|v_{h}\|_{h}\|w_{h}\|_{h}.
\end{align} 
Note that the estimate of a (smooth) exact solution $u$ in the discrete norm $\|\bullet\|_h$, that is, $\| u\|_h$ blows up when $h \rightarrow 0$  whenever $u \neq 0$ on the boundary.
However, this term is managed in the sequel by a clever use of $I_h u$ and some additional manipulations. 

\medskip \noindent 
An application of  triangle inequality and \eqref{PoincareLp} lead to
\begin{align*}
    \|u_{h}+\widetilde{u}_{h}\|_{L^4}  &\leq \|u_{h}-I_h {u} \|_{L^4} +\|I_h {u}-\widetilde{u}_{h}\|_{L^4} +2 \|I_h {u}-u \|_{L^4}+2 \|u \|_{L^4}\\
&\leq C_{\rm P}\big(\|u_{h}-I_h {u} \|_{h} +\|I_h {u}-\widetilde{u}_{h}\|_{h} +2 \|I_h {u}-u \|_{h}\big)+2 \|u \|_{L^4}.
\end{align*}
Since $u_{h}, \widetilde{u}_{h}\in B_h(I_{h} u,1)$, Lemma \ref{interpolation}.b (with $\alpha=0$) reveals $\|u_{h}+\widetilde{u}_{h}\|_{L^4}\leq 2\big(C_{\rm P}+C_{\rm P}C_{\inter}\|u\|_2+\|u\|_{L^4}\big)$. A combination of this with \eqref{NKLipschitz}--\eqref{equn:per-err-b} yields 
\begin{align*}
     \|DN_h(u_{h})-DN_h(\widetilde{u}_{h})\|_{\mathscr{L}\left(V_h,V_h^*\right)}
     &\leq \mathfrak{L} \|u_{h}-\widetilde{u}_{h}\|_{h},\notag
\end{align*}
where $\mathfrak{L}=2C_{\rm P}^3\Big(|a_2| +3a_3 \big(C_{\rm P}+C_{\rm P}C_{\inter}\|u\|_2+\|u\|_{L^4}\big)\Big) $.
\medskip

\noindent \textit{Step 3} \textit{(introduces an inf-sup stability constant and shows invertibility of $DN_h(I_h u)$)}.
    Lemma \ref{perturbed} confirms the invertibility of $DN_h(I_h u)$ and shows
    \begin{equation}\label{kantorovich1}
        \|DN_h(I_{h} u)^{-1}\|_{\mathscr{L}(V_h^*;V_h)}
        \leq 2 \beta_0^{-1}
    \end{equation}
  and thus verifies the first estimate in \eqref{eq:4.9}  with $\mathfrak{a}=2\beta_0^{-1}$.
\medskip

\noindent\textit{Step 4} \textit{(controls the residual $\norm{N_h(I_h u)}_{V_h^*}$)}. Let $w_h\in V_h$ with $\|w_h\|_h=1$. Since $E_h w_h \in V$, the solution $u$ of \eqref{pde:weak-formulation}  satisfies 
    \begin{equation}\label{inconsistent}
        {\langle N(u),E_h w_h\rangle=}  A(u,E_{h} w_{h})+(DW(u),E_{h} w_{h})-L(E_h w_h)=0.
    \end{equation} 
This and \eqref{discreteProb} with a rearrangement of terms lead to the following identity
\begin{align}
        \langle N_h(I_h u),w_h\rangle &= A_{h}(I_{h} u ,w_{h})+(DW(I_{h} u),w_{h})-L_{h}(w_{h})\notag\\
        &=\big(A_{h}(I_{h} u ,w_{h} - E_h w_h)-L_{h}(w_{h}-E_{h} w_{h})\big)\notag\\
        &\quad+\big(A_{h}(I_{h} u , E_h w_h)-A(u,E_{h} w_{h}) -L_h(E_h w_h)+L(E_h w_h)\big)\notag\\
         & \quad+\big((DW(I_{h} u),w_{h})-(DW( u),E_{h} w_{h})\big)=:T_1+T_2+T_3. \label{N}
\end{align}
\noindent\textit{Step 4(a) (estimates the linear term $T_1$ in \eqref{N}).}
Lemma \ref{boundedA}.b with $|w_h|_{J}\leq \|w_h\|_h=1$ and Remark \ref{osc DW} yield $$T_1:= A_{h}(I_{h} u ,w_{h} - E_h w_h)-L_{h}(w_{h}-E_{h} w_{h})
\lesssim h_{\rm max}^\alpha.$$

\medskip

\noindent\textit{Step 4(b) (estimates the linear term $T_2$ in \eqref{N}).}
Arguments analogous to \eqref{3180}, with $I_h \xi$ replaced by $I_h u$ show $$A_{h}(I_{h} u ,E_h w_{h})-A(u,E_{h} w_{h})=a_0\bigl(a_{\pw}(I_{h}u-u, E_h w_{h})-J( E_h w_{h},I_{h}u)\bigr).$$ 
The definitions of $L_h(\bullet)$ and $L(\bullet)$ in Subsections \ref{discrete-weak-formulation} and \ref{continuous-weak-formulation}, respectively, yield the following identity $$L(E_h w_h)-L_h(E_h w_h)=a_0\int_{\partial\Omega}({\partial g_1 }/{\partial {\tau}}) ({\partial^2 (E_h w_h)}/{\partial {n}\partial {\tau}})\ds=a_0J(E_h w_h,u),$$
since $[\partial u/\partial n]_e=0=[\partial u/\partial \tau]_e$ for all $e\in \Eint$ and $\partial u/\partial \tau =\partial g_1/\partial \tau$ on $\partial\Omega$. A combination of these two identities with $[{\partial u }/{\partial {n}}]_e=0=[{\partial u }/{\partial {\tau}}]_e$ for all  $e\in \Eint$ yields
 \begin{align*}
     T_2&:=A_{h}(I_{h} u , E_h w_h)-A(u,E_{h} w_{h}) -L_h(E_h w_h)+L(E_h w_h)\\
     &\;=a_0\bigl(a_{\pw}(I_{h}u-u, E_h w_{h})-J( E_h w_{h},I_{h}u-u)\bigr).
 \end{align*}
\begin{table}[t]
\centering
\scriptsize
\setlength{\tabcolsep}{3pt}
\renewcommand{\arraystretch}{0.85}
\resizebox{0.8\linewidth}{!}{%
\begin{tabular}{|c|c|c|c|}
\hline
\textbf{Term} & \textbf{Constants in $\lesssim$} & \textbf{Term} & \textbf{Constants in $\lesssim$} \\
\hline
$T_1$ & $a_0 \constant[\ref{BoundedAConsttNonHom}]\big(\|u\|_{2+\alpha}+C_{\rm DW}+C_{g_2}\big) $ with  $\constant[\ref{BoundedAConsttNonHom}]$ from Lemma \ref{boundedA}.b 
& $\widetilde{T_1}$ & $|a_1| C_{\rm P} \cint \|u\|_{2+\alpha}$\\
\hline
$T_2$ & $a_0  C_{\inter}\left(\cenrich +\sqrt{6}(\Lambda_{\rm E}+1)\right)\|u\|_{2+\alpha}$  
& $\widetilde{T_2}$ & $|a_2| C_{\rm P}^2C_{\inter} \big(C_{\rm P}C_{\inter}\|u\|_{2}+2\|u\|_{L^3}\big) \|u\|_{2+\alpha}$\\
\hline
 & 
& $\widetilde{T_3}$ & $a_3 C_{\rm P}^2 C_{\inter}  \Big(\big( C_{\rm P}C_{\inter}\|u\|_2+\|u\|_{L^4}\big)^2+\|u\|_{L^4}+\big( C_{\rm P}C_{\inter}\|u\|_2+\|u\|_{L^4}\big)\|u\|_{L^4}\Big)\|u\|_{2+\alpha}$\\
\cline{3-4}
 &  & $\widetilde{T_4}$ & $\Big(|a_1|\|u\|_0+ C_{\rm em}^2\|u\|_2^2\big(   |a_2| + a_3 C_{\rm em} \|u\|_2 \big)\Big)\Lambda_{\rm E}$\\
\hline
\end{tabular}%
}
\caption{Constants in Steps 5 and 6 of Theorem \ref{kantorovich}.}
\label{Constants section 5}
\end{table}
\noindent The Cauchy--Schwarz inequality together with Lemma \ref{interpolation}.a and Lemma \ref{enrichment} provide
\begin{align*}%
  a_{\pw}(I_{h}u-u, E_h w_{h}) &\leq  |I_h u-u|_{2,\T} \|E_h w_h\|_{V} \leq C_{\inter} \cenrich h_{\rm max}^{\alpha}\|u\|_{2+\alpha} \|w_h\|_h.
\end{align*}
Arguments analogous to those used for the terms $T_3$ and $T_4$ in the proof of
Lemma~\ref{boundedA}.b yield
\begin{align*}
J(E_hw_h,u-I_hu)\le\sqrt6\,C_{\inter} h_{\rm max}^{\alpha}\,|E_hw_h|_{2,\T}\,\|u\|_{2+\alpha}.
\end{align*}
By the triangle inequality and Lemma~\ref{enrichment}.a,
\begin{align*}
|E_hw_h|_{2,\T}\le|E_hw_h-w_h|_{2,\T}+|w_h|_{2,\T}\le(\Lambda_{\rm E}+1)\|w_h\|_h,
\end{align*}
and therefore
\begin{align*}
J(E_hw_h,u-I_hu)\le\sqrt6\,C_{\inter}(\Lambda_{\rm E}+1)\,h_{\rm max}^{\alpha}\|u\|_{2+\alpha}\|w_h\|_h.
\end{align*}
A combination of the last two displayed inequalities with  $\|w_h\|_h=1$ yields  $T_2 \lesssim  h_{\rm max}^\alpha.$
\medskip

\noindent\textit{Step 4(c) (estimates the nonlinear term $T_3$ in \eqref{N}).} Recall the definition of $(DW(\bullet),\bullet) $ from Subsections \ref{continuous-weak-formulation} and \ref{discrete-weak-formulation}. A re-arrangement of terms yields

\begin{align*}
    T_3&:
    = \int _{\Omega} a_1(I_{h} u-u)w_{h}\dx+\int _{\Omega} a_2\big((I_{h} u)^2-u^2\big)w_{h}\dx+\int _{\Omega} a_3\big((I_{h} u)^3-u^3\big)w_{h}\dx\\
    &\qquad-\int _{\Omega}(a_1 u+a_2u^2+a_3 u^3 )(E_{h} w_{h}- w_{h})\dx=:\widetilde{T_1}+\widetilde{T_2}+\widetilde{T_3}-\widetilde{T_4}.
\end{align*}
Set $\Tilde{u}:=I_h u-u$. 
The Cauchy--Schwarz inequality, \eqref{PoincareLp} and Lemma \ref{interpolation}.a with $\|w_h\|_h=1$ provide
\begin{align*}
    \widetilde{T_1}:=\int _{\Omega}a_1 \Tilde{u} w_{h} \dx \leq |a_1|  \|\Tilde{u}\|_0 \|w_{h}\|_0 
    \lesssim
    h_{\rm max}^{2+\alpha}.
\end{align*}
Analogous arguments with algebraic manipulations and $\|w_h\|_h=1$ reveal
\begin{align*}
     \widetilde{T_2} & :=\int _{\Omega} a_2\big((I_{h} u)^2-u^2\big)w_{h}\dx =\int _{\Omega}a_2
    \Tilde{u} (\Tilde{u} +2u)w_{h} \dx \leq  |a_2| C_{\rm P}^2 \|\Tilde{u}\|_h (C_{\rm P}\|\Tilde{u}\|_h+2\|u\|_{L^3}) \lesssim   
    h_{\rm max}^{\alpha}, \text{ and } \\
    \widetilde{T_3} & :=\int _{\Omega} a_3\big((I_{h} u)^3-u^3\big)w_{h}\dx = \int _{\Omega} a_3\Tilde{u} \big( (I_{h} u)^2   + u^2 +(I_{h} u)u\big) w_{h}\dx 
    \\&
    = \int _{\Omega} a_3\Tilde{u} (I_{h} u)^2 w_h\dx + \int _{\Omega} a_3\Tilde{u} u^2 w_h\dx +
   \int _{\Omega} a_3 \Tilde{u} (I_hu) \: u w_h \dx \\
   &\leq a_3 C_{\rm P}^2\|\Tilde{u}\|_h\big(\|I_h u\|_{L^4}^2+\| u\|_{L^4}^2+\|I_h u\|_{L^4}\|u\|_{L^4}\big)\lesssim
    h_{\rm max}^{\alpha}
\end{align*}
with a use of $\|I_h u\|_{L^4}\leq \|I_h u-u\|_{L^4}+\| u\|_{L^4}\leq C_{\rm P}C_{\inter}\|u\|_2+\|u\|_{L^4}$ from Lemma~\ref{interpolation}.b and \eqref{PoincareLp} in the last step. The Cauchy--Schwarz inequality, \eqref{embedding}, and Lemma \ref{enrichment}.a (with $m=0$) yield 
\begin{align*}
    \widetilde{T_4}&:=\int _{\Omega}(a_1 u+a_2u^2+a_3 u^3 )(E_{h} w_{h}- w_{h})\dx \\
    & \leq \big(|a_1|\|u\|_0+|a_2|C_{\rm em}^2\|u\|_2^2+a_3C_{\rm em}^3\|u\|_2^3\big) \|E_h w_h-w_h\|_0\lesssim
     h_{\rm max}^{2}.
\end{align*}
 A combination of the above estimates yields
$ T_3 \lesssim
h_{\rm max}^\alpha$, where the constant in $\lesssim$ is the sum of constants for $\widetilde{T_1}$-$\widetilde{T_4}$ from Table \ref{Constants section 5}.
\noindent A substitution of the bounds for $T_1, T_2$, and $T_3$  into \eqref{N} implies
\begin{equation}\label{kantorovich2}
    \norm{N_h(I_h u)}_{V_h^*} = \sup\limits_{\substack{w_{h}  \in {{V_h}}\\ \|{w_{h}}\|_{{h}}=1}} \langle N_h(I_{h} u),w_{h} \rangle \leq \constant[\ref{NK-Nh}] h_{\rm max}^\alpha, 
\end{equation}
where  $\constant{}\label{NK-Nh}$ is sum of the constants (displayed in Table \ref{Constants section 5}) appearing in the bounds of $T_1, T_2$, and $T_3$ above. The details are omitted for the sake of brevity.
 Now \eqref{kantorovich1} and \eqref{kantorovich2} yield
\begin{equation*}
    \|DN_h(I_{h} u)^{-1}N_h(I_{h} u)\|_{h}\leq \|DN_h(I_{h} u)^{-1}\|_{\mathscr{L}(V_h^*;V_h)}\|N_h(I_{h} u)\|_{V_h^*}\leq \mathfrak{b}
\end{equation*}
with $\mathfrak{b}=2\beta_0^{-1}\constant[\ref{NK-Nh}]h_{\rm max}^\alpha$. %

\medskip

\noindent \textit{Step 5 (establishes $h^*\leq 1/2$ and the inclusion property).} Since $$h^*=\mathfrak{abL}=C_K h_{\rm max}^\alpha$$ with $C_K=4\mathfrak{L}\constant[\ref{NK-Nh}]\beta_0^{-2}$,
the choice $h_{\rm max}< h_5:=\text{min}\{h_2,h_3,h_4\}$ with $h_3:=\left( 1/ (2 C_K)\right)^{1/\alpha}$ and $h_4:=\left(\beta_0/(4\constant[\ref{NK-Nh}])\right)^{1/\alpha}$ assures $ h^*
\leq 1/2$ and $\mathfrak{b}<1/2$. 

\medskip\noindent Next we verify the inclusion property $\overline{B}_h(u_{h}^1,\mathfrak{r}){\subset} B_h(I_{h} u,1)$. Note that $(1-2h^*)^2<1-2h^*<1$ implies $-1<-\sqrt{1-2h^*}<-(1-2h^*)$ and hence $0<1-\sqrt{1-2h^*}<2h^*$. Also, $(1-h^*)^2>1-2h^*$ implies $1-\sqrt{1-2h^*}>h^*=\mathfrak{abL}$, and hence $\mathfrak{r}>0$. This implies $0<\mathfrak{r}:=\frac{1-\sqrt{1-2h^*}}{\mathfrak{aL}}-\mathfrak{b}<\frac{2h^*}{\mathfrak{aL}}-\mathfrak{b}=\mathfrak{b}$.
By definition, the Newton-Kantorovich iterate, $u_{h}^1=I_{h} u-DN_h(I_{h} u)^{-1}N_h(I_{h} u)$. For arbitrary choice of $v_{h}\in \overline{B}_h(u_{h}^1,\mathfrak{r})$, a triangle inequality and Step 4 yield
\begin{align*}
    \|v_{h}-I_{h} u\|_{h}\leq \|v_{h}-u_{h}^1\|_{h}+\|u_{h}^1-I_{h} u\|_{h}\leq \mathfrak{r}+\mathfrak{b}\leq 2\mathfrak{b}< 1,
\end{align*}%
that is, $v_{h}\in B_h(I_{h} u,1)$ and hence we have the inclusion property $\overline{B}_h(u_{h}^1,\mathfrak{r}){\subset} B_h(I_{h} u,1)$.

\medskip

\noindent \textit{Step 6 (establishes $(a)$ and $(b)$).}
  All the hypotheses of the Newton-Kantorovich theorem are satisfied. Therefore, there exists a discrete solution $u_{h}$ in $\widebar{B}_h(u_h^1 ,\mathfrak{r})$ with $\mathfrak{r}=\frac{1-\sqrt{1-2h^*}}{\mathfrak{aL}}-\mathfrak{b}$, and the solution is unique in $\widebar{B}_h(I_{h} u,\mathfrak{r}^*) \cap B_h(I_{h} u,1) $ with $\mathfrak{r}^*=\frac{1+\sqrt{1-2h^*}}{\mathfrak{aL}}$.  Moreover, $\|I_{h} u-u_{h}\|_{h}\leq\frac{1-\sqrt{1-2h^*}}{\mathfrak{aL}}$. A triangle inequality, Lemma \ref{interpolation}.b, and an estimate for the first Newton iterate $u_h^1$ lead to the error bound
\begin{equation*}
    \|u-u_{h}\|_{h}\leq \|u-I_{h} u\|_{h}+\|I_{h} u-u_{h}^1\|_{h}+\|u_{h}^1-u_{h}\|_{h}\leq C_{\inter}h_{\rm max}^\alpha \|u\|_{2+\alpha}+\mathfrak{b}+\mathfrak{r}=:\rho.
\end{equation*}
This concludes the proof of $(a)$. Suppose that there exists another solution $\widetilde{u}_h$ to $N_h(\widetilde{u}_h)=0$ in $ \widebar{B}(u,\rho) \cap V_h$. 
Since $u_h$ is unique in $\overline{B}_h(I_h u, \mathfrak{r}^*) \cap B_h(I_{h} u,1) $, $\widetilde{u}_h$ lies either outside $\overline{B}_h(I_h u, \mathfrak{r}^*) $ or outside $B_h(I_{h} u,1) $. In the case $\widetilde{u}_h$ lies outside $\overline{B}_h(I_h u, \mathfrak{r}^*) $, the triangle inequality yields
\begin{align*}
    \frac{1}{\mathfrak{aL}} \leq  \mathfrak{r}^* < \|I_h u -\widetilde{u}_h\|_h &\leq \|I_h u-u\|_h+\|u-\widetilde{u}_h\|_h\\
    &\leq C_{\inter}h_{\max}^{\alpha} \|u\|_{2+\alpha}+\rho=2\rho-(\mathfrak{b}+\mathfrak{r})< 2\rho \leq  \frac{1}{\mathfrak{aL}}
\end{align*}
from the definition of $\rho$ above and the hypothesis  $\rho \mathfrak{aL}\leq 1/2$. Similarly, when $\widetilde{u}_h$ lies outside $B_h(I_{h} u,1) $, the triangle inequality yields $1 \leq  \|I_h u -\widetilde{u}_h\|_h \leq 2\rho <  1$
from the hypothesis  $2\rho <  1$.
These contradictions prove the uniqueness of the discrete solution in a neighbourhood of $u$ and complete the proof of $(b)$. The quadratic convergence of Newton iterates in $(c)$ follows from Theorem \ref{Kantorovich theorem}.b.
\end{proof}

\section{Broken $H^1$ error estimate}\label{sec: lower order}
Properties of the Morley interpolation operator are useful in deriving the $H^1$ error estimates. Following \cite{BRENNER_Morley}, we define the \emph{Morley space} $M(\mathcal{T})$ by
\begin{equation*}
  \begin{aligned}
    M(\mathcal{T})=\{\,v&\in L_2(\Omega):\ v|_T\in {P}_2(T),\ v\text{ is continuous at the vertices, and its normal derivative}\\
    &\text{ is continuous at the midpoints of the edges}\}.
  \end{aligned}
\end{equation*}
The next lemma collects the properties of the Morley interpolation operator that are needed later.

\begin{lemma}[Morley interpolation operator]\label{Morley interpolation}\cite{CC_Gallistl, BRENNER_Morley}
    The Morley interpolation operator $I_{\rm M}:H^2(\Omega)\rightarrow M(\T)\subset P_2(\T)$ defined by
    \begin{align*}
  I_{\rm M}v(p)&=v(p)\; \;  \text{ for all vertices } p \in \T, \;\; %
  \int_e\frac{\partial(I_{\rm M}v)}{\partial n}\ds=\int_e\frac{\partial v}{\partial n}\ds
    \; \;  \text{ for all } e\in\E
\end{align*}
    satisfies, for all $v\in H^2(\Omega)$,
    \begin{align*}
        \int_e [\nabla(v-I_{\rm M}v)]_e\ds=0 \; \text{ for all } e\in \E, \qquad  \int_{K}D^2(v-I_{\rm M}v)\dx=0 \; \text{ for all } K\in \T.
    \end{align*}
    Moreover, for $0\leq\alpha\leq1$ and all $v\in H^{2+\alpha}(\Omega)$, the following interpolation estimates hold:
    \begin{align*}
        &(a)\, |v-I_{\rm M}v|_{\ell,\T}\lesssim h_{\rm max}^{2+\alpha-\ell}\|v\|_{2+\alpha}\; \text{ for } \ell=0,1,2,\;\quad(b)\,
    \|v-I_{\rm M} v\|_{h} \lesssim
    h_{\rm max}^\alpha \|v\|_{2+\alpha},\\
    &(c)\;\sqrt{\sum_{e\in\E} h_e\|[\partial(v-I_{\rm M}
    v)/\partial n]_e \|_{0,e}^2}+\sqrt{\sum_{e\in\E} h_e\|[\partial(v-I_{\rm M}
    v)/\partial \tau]_e \|_{0,e}^2}\lesssim h_{\rm max}^{1+\alpha}\|v\|_{2+\alpha},\text{ and } \\
    &(d)\;\sqrt{\sum_{e\in\E} \frac{\sigma_{1,e}}{60 h_e}\|[\partial(v-I_{\rm M}
    v)/\partial \tau]_e \|_{0,e}^2}\lesssim h_{\rm max}^{\alpha}\|v\|_{2+\alpha}.
    \end{align*}
where the constants in $\lesssim$ are independent of $h_{\rm max}$.
\end{lemma}
\begin{proof}[Sketch of the proof.]
The first identity is the definition of the degrees of freedom of $I_{\rm M}$ (the tangential part follows by integrating along $e$), and the second follows from it by the divergence theorem. Part~$(a)$ is well known (see, e.g., \cite{CC_Gallistl, BRENNER_Morley}). The other estimates are consequences of $(a)$ and the trace inequality of Lemma~\ref{trace}; they are proved by arguments analogous to those in the proof of Lemma~\ref{interpolation}, so we do not repeat the details. %
\end{proof}

\noindent Recall $0<\bar\alpha\leq 1$, the elliptic regularity index of $\Omega$ for the linear problem \eqref{linear problem}. For every $F\in L^2(\Omega)$, the solution
$\zeta_F\in V$ of $A(\zeta_F, \Phi)=(F,\Phi)$ for all $\Phi\in V$ belongs to $H^{2+\bar\alpha}(\Omega)$ and
$\|\zeta_F\|_{2+\bar\alpha}\le C\|F\|_{-1}$, where
$\|F\|_{-1}:=\sup_{0\ne\phi\in H^1_0(\Omega)}(F,\phi)/\|\phi\|_1$ \cite{BlumRannacher1980}, \cite[Thm.~2.1]{Tami2019}. Let $\rho_h:=I_{\rm M} u - u_h$, and $C>0$ is independent of $F$. Consider the following linear dual problem that corresponds to 
\eqref{pde}--\eqref{boundary}: %
find $\zeta\in V$ such that
\begin{align}\label{dual H1}
    A(\Phi,\zeta) + b_u(\Phi,\zeta)=(-\Delta E_h\rho_h,\Phi) \quad \text{ for all } \Phi\in V.
\end{align}
Equivalently, $\zeta\in V$ solves $A(\zeta, \Phi) =(F,\Phi)$ for all $\Phi\in V$ with $F=-\Delta E_h\rho_h-D^2W(u)\zeta$. %
Hence, there is a constant $C_{\rm reg}>0$, depending only on $\Omega$, $\bar{\alpha}, \beta$, and $C(u)$, such that %
$\zeta\in V$ belongs to
$H^{2+\bar{\alpha}}(\Omega)$ and
\begin{equation}\label{dual a priori}
    \|\zeta\|_{2+\bar{\alpha}}\le C_{\rm reg}\|-\Delta E_h\rho_h\|_{-1}.
\end{equation}

\noindent An application of the triangle inequality, followed by Lemma \ref{Morley interpolation}.b and Theorem \ref{kantorovich}.a, yields 
    \begin{align}\label{rho h bound}
        \|\rho_h\|_h\leq \|I_{\rm M} u-u\|_h + \|u-u_h\|_h \lesssim h_{\rm max}^{\alpha}\|u\|_{2+\alpha}.
    \end{align}
\noindent The next result is helpful in proving the broken $H^1$ norm error estimates.
\begin{lemma}[intermediate result]\label{h1 auxiliary}
Let $u \in \mathcal{A}(g_1)\cap H^{2+\alpha}(\Omega)$ for $0< \alpha\leq 1$ and $u_h \in V_h$ be solutions of 
\eqref{pde:weak-formulation} and \eqref{discreteProb}, respectively, satisfying the hypotheses of Theorem \ref{kantorovich}. Let $\zeta\in V\cap H^{2+\bar{\alpha}}$ for $0<\bar{\alpha}\leq 1$ be the solution of \eqref{dual H1}. Set $\gamma:=\alpha+\min\{\alpha,\bar{\alpha}\}$. Then,
\begin{align*}
    A(E_h \rho_h, E_h I_{h} \zeta) + b_u(E_h \rho_h, E_h I_{h} \zeta)\lesssim h_{\rm max}^{2+2\alpha} + h_{\max}^{\gamma}\|\zeta\|_{2+\bar{\alpha}},  
\end{align*}
where the constant in $\lesssim$ is independent of $h_{\max}$ and depends on $\|u\|_{2+\alpha}$, $\|DW(u)\|_0$, $C(u)$, $\|g_2\|_{L^2(\partial\Omega)}$, $C_{\rm reg}$, and $\Lambda_E$.
\end{lemma}
\begin{rem}[choice of interpolation operator]
The bound $T_1=\mathcal{O}(h_{\rm max}^{\alpha+\bar{\alpha}})$ below depends mainly on the estimate \eqref{Morley consequences} in the proof that follows. That estimate holds because $I_{\rm M}$ preserves certain integral means (Lemma~\ref{Morley interpolation}). If $\rho_h$ were built from the interpolation operator $I_h$ of Lemma~\ref{interpolation} instead, the order $\alpha+\bar{\alpha}$ for $T_1$ might not be reachable. This is why $\rho_h$ is defined through the Morley interpolation operator.
\end{rem}
\begin{proof}
Since $E_h \rho_h, E_h I_{h} \zeta \in V$, all jump terms vanish and hence $A(E_h \rho_h, E_h I_{h} \zeta)=A_h(E_h \rho_h, E_h I_{h} \zeta)$. This and simple algebraic manipulations yield
\begin{align}\label{B2 identity}
    A&(E_h \rho_h, E_h I_{h} \zeta) + b_u(E_h \rho_h, E_h I_{h} \zeta)=\big(A_h( \rho_h, I_{h} \zeta ) + b_u( \rho_h, I_{h} \zeta)\big)+ A_h( E_h \rho_h -\rho_h, I_{h} \zeta)\notag\\
    & -A_h( E_h\rho_h, I_{h} \zeta - E_h I_{h} \zeta) + \big(b_u( E_h\rho_h-\rho_h, I_{h} \zeta )-b_u( E_h\rho_h, I_{h} \zeta -E_h I_{h} \zeta )\big)=:S_1+S_2-S_3+S_4.
\end{align}    
Next we estimate the terms $S_1-S_4$.

\medskip\noindent \textit{(Estimate for $S_1$).}
 Since $I_{h} \zeta\in V_h$, \eqref{discreteProb} yields $A_{{h}}(u_{h},I_{h} \zeta)+(DW(u_{h}),I_{h} \zeta)=L_{h}(I_{h} \zeta)$. A rearrangement of terms yields
\begin{align*}
    S_1&:=A_h(\rho_h, I_{h} \zeta ) + b_u( \rho_h, I_{h} \zeta)= \big(A_h( I_{\rm M} u, E_h I_{h} \zeta ) +(DW(u), E_h I_{h} \zeta)-L_{h}(E_h I_{h} \zeta)\big)\\
    &\qquad +\big(A_h( I_{\rm M} u, I_{h} \zeta- E_hI_{h} \zeta ) +(DW(u), I_{h} \zeta-E_h I_{h} \zeta)-L_{h}(I_{h} \zeta-E_h I_{h} \zeta)\big)\\
    &\qquad+(DW(u_h)-DW(u)-D^2W(u)(u_h-u), I_{h} \zeta)+ b_u(  I_{\rm M} u-u, I_{h} \zeta)=:T_1+\cdots +T_4.
\end{align*}
Since $E_hI_{h} \zeta \in V$, \eqref{pde:weak-formulation} yields  $A(u, E_hI_{h} \zeta)+(DW(u), E_h I_{h} \zeta)=L(E_h I_{h} \zeta)$. Arguments analogous to \eqref{3180} with $I_h \xi$ replaced by $I_{\rm M} u$, show 
\begin{align*}
    T_1&:=A_h( I_{\rm M} u, E_h I_{h} \zeta ) +(DW(u), E_h I_{h} \zeta)-L_{h}(E_h I_{h} \zeta)\\
    &\;=a_0\big(a_{\pw}(I_{\rm M}u-u, E_h I_{h} \zeta)-J(E_h I_{h} \zeta, I_{\rm M}u-u)\big).
\end{align*}
Since $D^2(I_{h} \zeta)$ is piecewise constant, Lemma \ref{Morley interpolation} yields
\begin{align}\label{Morley consequences}
    a_{\pw}(I_{\rm M}u-u, I_{h} \zeta)=\sum_{K\in\T}D^2(I_{h} \zeta)|_K:\int_{K}D^2(I_{\rm M}u-u)\dx=0,\qquad J( I_{h} \zeta, I_{\rm M}u-u)=0.
\end{align}
A use of this in the above displayed identity for $T_1$ results in
\begin{align*}
    T_1&=a_0\big(a_{\pw}(I_{\rm M}u-u, E_h I_{h} \zeta-I_{h} \zeta)-J(E_h I_{h} \zeta-I_{h} \zeta, I_{\rm M}u-u)\big)\\
    &\lesssim a_0\left(|I_{\rm M}u-u|_{2,\T} |E_h I_{h} \zeta-I_{h} \zeta|_{2,\T}+h_{\rm max}^{\alpha}|E_h I_{h} \zeta-I_{h} \zeta|_{2,\T}\|u\|_{2+\alpha}\right)
\end{align*}
with the Cauchy--Schwarz inequality and arguments similar to those used for the terms $T_3$ and $T_4$ in the proof of Lemma~\ref{boundedA}.b in the last step. These arguments, and indeed Lemma~\ref{boundedA}.b itself, remain valid for $I_{\rm M}$: they only utilize the interpolation estimates of Lemma~\ref{interpolation}, which $I_{\rm M}$ satisfies by Lemma~\ref{Morley interpolation}, and the fact that $I_h v\in P_2(\T)$, which also holds for $I_{\rm M}v$. Lemma~\ref{Morley interpolation}.a, Lemma~\ref{enrichment}.b (with $w=\zeta$), and Lemma~\ref{interpolation}.b lead to $T_1\lesssim h_{\rm max}^{\alpha+\bar{\alpha}}\|u\|_{2+\alpha}\|\zeta\|_{2+\bar{\alpha}}$. Lemma~\ref{boundedA}.b (for $I_{\rm M}$, see above) and Remark~\ref{osc DW}, followed by Lemma~\ref{interpolation}.b, yield
\[
A_{h}(I_{\rm M} u,I_{h} \zeta-E_h I_{h} \zeta)- L_{h}(I_{h} \zeta-E_h I_{h} \zeta) \lesssim  h_{\rm max}^\alpha|I_{h} \zeta|_{J}\lesssim h_{\rm max}^{\alpha+\bar{\alpha}}\|\zeta\|_{2+\bar{\alpha}},
\]
where the last step uses $|I_h\zeta|_J=|I_h\zeta-\zeta|_J$ since $\zeta\in V$. Lemma \ref{enrichment}.a (with $m=0$) and Lemma \ref{interpolation}.b yield $$(DW(u),I_{h} \zeta-E_h I_{h} \zeta)\leq \|DW(u)\|_0h_{\max}^2|I_{h} \zeta|_J\lesssim h_{\max}^{\alpha+\bar{\alpha}}\|\zeta\|_{2+\bar{\alpha}}.$$ Hence $T_2:=A_h( I_{\rm M} u, I_{h} \zeta- E_hI_{h} \zeta ) +(DW(u), I_{h} \zeta-E_h I_{h} \zeta)-L_{h}(I_{h} \zeta-E_h I_{h} \zeta)\lesssim h_{\rm max}^{\alpha+\bar{\alpha}}\|\zeta\|_{2+\bar{\alpha}}$. Simple algebraic manipulations show
\begin{align*}
    T_3:= (DW(u_h)-DW(u)-&D^2W(u)(u_h-u), I_{h} \zeta)= (a_2(u_h-u)^2+a_3\big((u_h-u)^3+3u(u_h-u)^2\big), I_{h} \zeta)\\
    &\leq \|u_h-u\|_{L^6}^2\big(|a_2||\Omega|^{1/6}+a_3\|u_h-u\|_{L^6}+3a_3\|u\|_{L^6}\big)\|I_{h} \zeta\|_0
\end{align*}
with H$\ddot{\text{o}}$lder's inequality with exponents $(6,6,6,2)$ in the last step. The inequalities  \eqref{PoincareLp}, \eqref{embedding}, Remark \ref{errordG}, and Lemma \ref{interpolation}.a yield the bound $T_3\lesssim h_{\max}^{2\alpha}\|\zeta\|_{2+\bar{\alpha}}\lesssim h_{\max}^{\gamma}\|\zeta\|_{2+\bar{\alpha}}$ with $\gamma\leq 2\alpha$ and $h_{\max}\leq 1$ in the last step. Lemma \ref{bddB} and Lemma \ref{Morley interpolation}.a result in $T_4:= b_u(  I_{\rm M} u-u, I_{h} \zeta)\lesssim h_{\max}^{2+{\alpha}}\|u\|_{2+\alpha}\|\zeta\|_{2+\bar{\alpha}}$. The estimates for the terms $T_1-T_4$ yield $S_1\lesssim h_{\max}^{\gamma}\|\zeta\|_{2+\bar{\alpha}}$.

\medskip 
\medskip\noindent \textit{(Estimate for $S_2$).} It follows from \eqref{dual H1} that $\zeta$ solves $A(\zeta, \Phi) =(F,\Phi)$ for all $\Phi\in V$ with $F=-\Delta E_h\rho_h-D^2W(u)\zeta$. Lemma~\ref{boundedA}.a then yields
\begin{align*}
S_2 = A_h(E_h\rho_h-\rho_h,\,I_{h} \zeta)
\lesssim\bigl(h_{\max}^{\bar{\alpha}}\|\zeta\|_{2+\bar{\alpha}}+\osc_2(F)\bigr)\|\rho_h\|_h .
\end{align*}
It remains to bound $\osc_2(F)$. With $F=-\Delta E_h\rho_h-D^2W(u)\zeta$ and $\overline{F} = -\Delta\rho_h\in P_0(\mathcal{T})$, the bound $\|\Delta v\|_{0,K}\leq \sqrt{2}|v|_{2,K}$, 
Lemma~\ref{enrichment}.a, \eqref{constant D2W}, and \eqref{rho h bound} yield
\begin{align*}
\inf_{\overline{F}\in P_0(\mathcal{T})}\|F-\overline{F}\|_0
&\le\|\Delta E_h\rho_h+D^2W(u)\zeta-\Delta\rho_h\|_0\lesssim|E_h\rho_h-\rho_h|_{2,\mathcal{T}}+C(u)\|\zeta\|_0
\lesssim h_{\max}^{\alpha}+\|\zeta\|_{2+\bar{\alpha}}.
\end{align*}
Since $\osc_2(F)\le h_{\max}^{2}\inf_{\overline{F}\in P_0(\mathcal{T})}\|F-\overline{F}\|_0$, we obtain $\osc_2(F)\lesssim h_{\max}^{2+\alpha}+h_{\max}^{2}\|\zeta\|_{2+\bar{\alpha}}.$
This and $\|\rho_h\|_h\lesssim h_{\max}^{\alpha}$ from \eqref{rho h bound}
in the bound for $S_2$ with $h_{\max}^{2+\alpha}\lesssim h_{\max}^{\gamma}$ and $h_{\max}^{\alpha+\bar{\alpha}}\lesssim h_{\max}^{\gamma}$ yields $S_2\lesssim h_{\max}^{2+2\alpha}+h_{\max}^{\gamma}\|\zeta\|_{2+\bar{\alpha}}$. %

\medskip\noindent \textit{(Estimate for $S_3$).}  Since $E_h \rho_h \in V$, all jumps of $E_h \rho_h$ vanish and so $J(I_{h} \zeta - E_h I_{h} \zeta, E_h\rho_h)=0$ and $J_{\sigma}(E_h\rho_h, I_{h} \zeta - E_h I_{h} \zeta)=0$. 
\begin{align*}
    S_3:= A_h( E_h\rho_h&, I_{h} \zeta - E_h I_{h} \zeta)=a_0\big(a_{\pw}(E_h\rho_h, I_{h} \zeta - E_h I_{h} \zeta)-J(E_h\rho_h, I_{h} \zeta - E_h I_{h} \zeta)\big)\\
    &\lesssim |E_h\rho_h|_{2,\T} \left( |I_{h} \zeta - E_h I_{h} \zeta|_{2,\T}+|I_{h} \zeta - E_h I_{h} \zeta|_{J} \right)
\end{align*}
with the Cauchy--Schwarz inequality and arguments analogous to \eqref{JP4P2} (with $E_h\rho_h$ in place of $\chi_h$) in the last step. Lemma \ref{enrichment}.a,b and Lemma \ref{interpolation}.b yield $S_3\lesssim h_{\max}^{\bar{\alpha}}\|\zeta\|_{2+\bar{\alpha}}\|\rho_h\|_h$. The bound $S_3\lesssim h_{\max}^{\gamma}\|\zeta\|_{2+\bar{\alpha}}$ follows using \eqref{rho h bound} and $\gamma\leq \alpha+\bar{\alpha}$.

\medskip\noindent \textit{(Estimate for $S_4$).}  Lemma \ref{bddB} and Lemma \ref{enrichment}.a yield
\begin{align*}
    S_4&:= b_u( E_h\rho_h-\rho_h, I_{h} \zeta )-b_u( E_h\rho_h, I_{h} \zeta -E_h I_{h} \zeta ) \\
    &\;\leq C(u)\big(\| E_h\rho_h-\rho_h\|_0\| I_{h} \zeta\|_0+\|E_h\rho_h \|_0\|I_{h} \zeta -E_h I_{h} \zeta\|_0\big) \lesssim h_{\max}^2\|\rho_h\|_h(\|I_{h} \zeta\|_0+\|I_{h} \zeta\|_h).
\end{align*}
Lemma \ref{interpolation}.a,b and \eqref{rho h bound} show $S_4\lesssim h_{\max}^{2+\alpha}\|\zeta\|_{2+\bar{\alpha}}\lesssim h_{\max}^{\gamma}\|\zeta\|_{2+\bar{\alpha}}$ with $\gamma\leq 2+\alpha$ in the last step. The estimates for $S_1-S_4$ conclude the proof.
\end{proof}

\begin{theorem}[$H^1$ error estimate]\label{h1 estimate}
    Let the hypotheses of Lemma \ref{h1 auxiliary} hold. Then, 
    $   \|u - u_h\|_{1,\T} \lesssim h_{\rm max}^{\gamma}$,
where the constant in $\lesssim$ is independent of $h_{\max}$ but depends on $\|u\|_{2+\alpha}$, $\|DW(u)\|_0$, $C(u)$, $\|g_2\|_{L^2(\partial\Omega)}$, $C_{\rm reg}$, $C_{\inter}$, and $\Lambda_E$.
\end{theorem}
\begin{proof}
        Recall $\rho_h:=I_{\rm M} u-u_h$. The triangle inequality yields
    \begin{align}\label{H1 first}
        \|u-u_h\|_{1,\T}&\leq \|u-I_{\rm M} u\|_{1,\T}+\|I_{\rm M} u-u_h\|_{1,\T}\notag\\
        &\leq \|u-I_{\rm M} u\|_{1,\T}+\|\rho_h-E_h \rho_h\|_{1,\T}+\|E_h\rho_h\|_{1}.
    \end{align}
    The choice $\Phi=E_h \rho_h$ in the dual problem \eqref{dual H1} and some algebraic manipulations lead to
    \begin{align}\label{key identity}
      (\nabla E_h \rho_h, \nabla E_h \rho_h) = (-\Delta E_h \rho_h, E_h \rho_h)& = A(E_h \rho_h, \zeta) + b_u(E_h \rho_h, \zeta)\notag\\
      &=\big(A(E_h \rho_h, \zeta-E_h I_{h} \zeta) + b_u(E_h \rho_h, \zeta-E_h I_{h} \zeta)\big)\notag\\
      &\quad + \big(A(E_h \rho_h, E_h I_{h} \zeta) + b_u(E_h \rho_h, E_h I_{h} \zeta)\big)=:T_1+T_2.
    \end{align}
Since $\zeta-E_h I_{h} \zeta\in H^2(\Omega)\cap H^1_0(\Omega)$, $\|\zeta-E_h I_{h} \zeta\|_2\lesssim |\zeta-E_h I_{h} \zeta|_2$. This, the triangle inequality, Lemma \ref{interpolation}.a and Lemma \ref{enrichment}.b (with $w=\zeta$) yield
\begin{align*}
    \|\zeta-E_h I_{h} \zeta\|_2\lesssim|\zeta-E_h I_{h} \zeta|_2\lesssim |\zeta- I_{h} \zeta|_{2,\T}+|I_{h} \zeta-E_h I_{h} \zeta|_{2,\T} \lesssim h_{\max}^{\bar{\alpha}} \|\zeta\|_{2+\bar{\alpha}}.
\end{align*}
Hence, by Lemma \ref{bddB}, Lemma \ref{enrichment}.b, and \eqref{rho h bound} we obtain
\begin{align*}
    T_1:=A(E_h \rho_h, \zeta-E_h I_{h} \zeta)+ b_u(E_h \rho_h, \zeta-E_h I_{h} \zeta)\lesssim |E_h \rho_h|_2 \|\zeta-E_h I_{h} \zeta\|_2  \lesssim h_{\max}^{\alpha+\bar{\alpha}} \|\zeta\|_{2+\bar{\alpha}}.
\end{align*}
It follows from Lemma \ref{h1 auxiliary} that
$T_2:=A(E_h \rho_h, E_h I_{h} \zeta) + b_u(E_h \rho_h, E_h I_{h} \zeta)\lesssim h_{\rm max}^{2+2\alpha} + h_{\max}^{\gamma}\|\zeta\|_{2+\bar{\alpha}}.$ Use the Poincar\'e estimate $\|E_h\rho_h\|_{1}\lesssim |E_h\rho_h|_{1}$ and
substitute the estimates for $T_1$ and $T_2$ into \eqref{key identity} to obtain the first inequality below, and the second follows from the \textit{a priori} estimate \eqref{dual a priori} for the dual solution $\zeta$:
\begin{align*}
\|E_h\rho_h\|_{1}^2
\lesssim h_{\max}^{2+2\alpha}+h_{\max}^{\gamma}\|\zeta\|_{2+\bar{\alpha}}
\lesssim h_{\max}^{2+2\alpha}+h_{\max}^{\gamma}\|E_h\rho_h\|_{1}.
\end{align*}
By Young's inequality,
$
C\,h_{\max}^{\gamma}\|E_h\rho_h\|_{1}
\le \tfrac12\,C^2h_{\max}^{2\gamma}+\tfrac12\,\|E_h\rho_h\|_{1}^2,
$
where $C$ is the constant hidden in the last displayed $\lesssim$. Absorbing the term $\tfrac12\|E_h\rho_h\|_{1}^2$ into the left-hand side results in
\begin{align*}
\|E_h\rho_h\|_{1}^2\lesssim h_{\max}^{2+2\alpha}+h_{\max}^{2\gamma}\lesssim h_{\max}^{2\gamma},
\end{align*}
since $1+\alpha\ge \gamma$ for $\alpha\le 1$ and $h_{\max}\le 1$. Hence $\|E_h\rho_h\|_{1}\lesssim h_{\max}^{2\gamma}$.
Combining this bound with \eqref{H1 first}, Lemma \ref{Morley interpolation}.a, Lemma \ref{enrichment} and \eqref{rho h bound}, we conclude that
\begin{align*}
\|u-u_h\|_{1,\mathcal{T}}\lesssim h_{\max}^{1+\alpha}+h_{\max}^{1+\alpha}+h_{\max}^{2\gamma}\lesssim h_{\max}^{2\gamma},
\end{align*}
where the last step again uses $1+\alpha\ge 2\gamma$ and $h_{\max}\le 1$.
\end{proof}
\begin{rem}
   The $L^2$ norm convergence rates observed in Section \ref{Numerical-Experiments} fall below the optimal order, a phenomenon that is not unexpected given the analogous suboptimality documented for the clamped boundary condition case \cite[Corollary 5.13]{Georgoulis_Houston}.
\end{rem}

\section{$C^0$IP method}\label{c0ip}
While the dG method offers considerable flexibility in accommodating non-conforming meshes and $hp$-adaptivity, the $C^0$IP method retains several advantages that make it a worthy alternative. It enforces the essential boundary condition $u=g_1$ strongly, and employs fewer degrees of freedom owing to the use of globally continuous basis functions. %

\medskip\noindent
In this section, we discuss the $C^0$IP method, establish the existence and local uniqueness result for the discrete solution, and the error estimates in the energy norm using the Newton-Kantorovich theorem.

\medskip\noindent
For the $C^0$IP method, $I_h\colon H^2(\Omega)\to V_h\cap H^1(\Omega)$ is the Lagrange
interpolation operator \cite[Cor. 19.8]{Ern-Guermond}, which satisfies the estimates of Lemma~\ref{interpolation}. Let
$I_h^{\partial}$ denote the piecewise quadratic Lagrange interpolation operator on $\partial\Omega$.
The discrete test space is $S^2_0(\mathcal{T}) := V_h\cap H^1_0(\Omega),$ and the discrete admissible set is $S^2_{g_1}(\mathcal{T}) := \{v_h\in V_h\cap H^1(\Omega) : v_h = I_h^{\partial}g_1 \text{ on } \partial\Omega\}.$
\noindent
For $\omega>1$, define the local penalty parameter $\sigma_{\ip,e}$ by
\begin{align}\label{def_penaltypara_CG}
    \sigma_{\ip,e}:=\frac{3\omega h_e^2}{4}\left(\frac{1}{|K_+|}+\frac{1}{|K_-|}\right) \text{ for all } e=\partial K_+\cap \partial K_-\in \Eint.
\end{align}

\medskip\noindent
The $C^0$IP formulation that corresponds to \eqref{pde}- \eqref{boundary} seeks $u_{\rm IP}\in S^2_{g_1}(\T)$ such that
\begin{align}\label{discreteProbC0IP}
  \langle N_{\rm IP}(u_{\rm IP}),v_{h} \rangle:=A_{\rm IP}(u_{\rm IP},v_{h})+(DW(u_{\rm IP}),v_{h}) 
-L_{\rm IP}(v_{h})=0 \;\;\text{ for all } v_h\in S^2_0(\T),
\end{align}
where for all $w_h, v_h\in S^2_0(\T)+S^2_{g_1}(\T)$,
\begin{align*}
A_{\ip}(w_{h}&,v_{h}):=a_0\big( a_{\pw}(w_{h},v_{h})-J_{\ip}(w_{h},v_{h})-J_{\ip}(v_{h},w_{h})+J_{\ip,\sigma}(w_{h},v_{h}) \big)  \\
   \text{ with }\;& a_{\pw}(w_{h},v_{h})=\sum\limits_{K\in\T}\int _{K} D^2 w_{h}: D^2 v_{h} \dx,\\
\qquad \qquad&J_{\ip}(w_{h},v_{h}):=\sum_{e\in\Eint} \int_e  \{\partial^2 w_{h}/\partial {n}^2\}_e [\partial v_{h}/\partial {n}]_{e}\ds,\\
    \qquad&J_{\ip,\sigma}(w_{h},v_{h}):=\sum_{e\in\Eint} \frac{\sigma_{\ip,e}}{ h_e }\int_e  \left[{\partial w_{h}}/{\partial {n}}\right]_e\left[{\partial v_{h}}/{\partial {n}}\right]_e\ds,\\
(DW(&w_{h}),v_{h})=\int _{\Omega}(a_1 w_{h}+a_2w_{h}^2+a_3 w_{h}^3) v_{h} \dx,  \text{ and }\; L_{\ip}(v_{h}):=a_0\sum_{e\in\Ebdry} \int_e  g_2 \:{\partial v_h}/{\partial {n}}\ds.
\end{align*}%
  For $v\in H^2(\T)$, define the mesh dependent energy norm $\|\bullet\|_{\ip}$ by
\begin{equation}\label{energy-normc0ip}
    \|v\|_{\rm IP}^2:=\sum\limits_{K\in\T}|v|_{2,K}^2+\sum\limits_{e\in\Eint}\frac{\sigma_{\ip,e}}{ h_e }\left\|\left[{\partial v}/{\partial {n}}\right]_e \right\|_{0,e}^2.
\end{equation}
Since $[v_h]_e$ vanishes for all functions in $S^2_0(\T)$ and for all $e\in \E$, it follows that $\|v_h\|_h=\|v_h\|_{\rm IP}$ for all $v_h\in S^2_0(\T)$. Moreover, since $S^2_0(\T)$ is a subspace of $V_h$, the auxiliary results in Section \ref{preliminary} remain valid for the functions arising in the $C^0$IP formulation. An interpolation operator $I_h: H^2(\Omega)\to V_{h}\cap C^0(\Omega)$ satisfying the similar approximation estimates as in Lemma \ref{interpolation}.a is well-established in the literature, see, e.g., \cite[Corollary 19.8]{Ern-Guermond}.

\medskip\noindent
The results established in Section \ref{auxiliary} carry over to the $C^0$IP setting with minor modifications to the respective proofs. 

\medskip \noindent In the absence of the tangential derivative coupling term $\sum\limits_{e\in E}\int_e  \left\{{\partial^2 w_h}/{\partial {n}\partial\tau} \right\}_e  \left[{\partial v_h}/{\partial \tau}\right]_e \ds $ in the bilinear form $J_{\ip}(w_h,v_h)$, an argument analogous to that employed in the derivation of \eqref{equn:bdd4} for $J(w_h, v_h)$ yields the bound
\begin{align}\label{JipBound}
    J_{\ip}(w_h,v_h) &\leq \frac{1}{\sqrt{\omega}}|w_{h}|_{2,\T}\sqrt{J_{\ip,\sigma}(v_h,v_h) }
\end{align}
that holds for all $w_h, v_h\in S^2_0(\T)$. %
\begin{theorem}[Existence and local uniqueness of discrete solution]\label{kantorovichC0IP}
    Let $u\in H^{2+\alpha}(\Omega)\cap H^1_{g_1}(\Omega)$ be a regular  solution of $\langle N(u),v\rangle=0$ for all $v\in V$ in \eqref{pde:weak-formulation}. (a) if $h_{\max}$ is small enough that Lemma \ref{perturbed} holds (for $N_{\ip}$) and ${\mathfrak{a}}{\mathfrak{b}}\mathfrak{L}\leq 1/2$, then there exists a solution $u_{\ip}\in S^2_{g_1}(\T)$ to $\langle N_{\rm IP}(u_{\rm IP}),v_{h} \rangle=0 \;\text{ for all }\; v_{h}\in S^2_0(\T)$ in \eqref{discreteProbC0IP} such that  $\|u-u_{\ip}\|_{\ip}\leq \rho$, where ${\rho}:=C_{\inter}h_{\rm max}^\alpha\|u\|_{2+\alpha}+({1-\sqrt{1-2{\mathfrak{a}}{\mathfrak{bL}}}})/{{\mathfrak{aL}} }$. (b) moreover, if ${\rho} {\mathfrak{aL}} \leq 1/2$ and $2\rho<1/2$, then there exists at most one root $u_{\ip}$ to $N_{\ip}$ with $\|u-u_{\ip}\|_\ip\leq \rho$, and (c) if $\mathfrak{abL}< 1/2$, then the Newton scheme with initial iterate $I_h u$ converges quadratically to the root $u_{\ip}$ to $N_{\ip}$ in (a).
\end{theorem}

\begin{proof}
  The proof follows from an application of the Newton-Kantorovich theorem stated in Theorem \ref{Kantorovich theorem}, and is analogous to the proof of Theorem \ref{kantorovich}. We provide a sketch indicating the differences from the dG method. 

  \medskip\noindent \textit{Step 1 (establishes $(a)$).}
  The choices $Z=S^2_0(\T)$, $Y=S^2_0(\T)^*$, $x_0=0$, ${\rm G}:=B_h(0,1)=\{v_\ip\in S^2_0(\T): \|v_\ip\|_\ip<1\} $, and $\mathscr{N}: {\rm G} \rightarrow S^2_0(\T)^*$ defined by $\langle \mathscr{N}(w_h),v_{h} \rangle:=\langle N_{\rm IP}(w_h+I_h u),v_{h}\rangle$ for all $v_{h} \in S^2_0(\T)$ results in the existence of a zero $\widetilde{u_{\rm IP}}\in S^2_0(\T)$ of the map $\mathscr{N}$, with uniqueness in $\widebar{B}(0,\mathfrak{r}^*) \cap B(0,1) $ with $\mathfrak{r}^*=\frac{1+\sqrt{1-2{\mathfrak{a}}{\mathfrak{bL}}}}{2{\beta}_0^{-1}\mathfrak{L}}$. Moreover, $\|\widetilde{u_\ip}\|_{\rm IP}\leq \mathfrak{b}+\mathfrak{r}$. 
  Now, for a root of the operator $N_{\ip}$, define $u_{\rm IP}:=\widetilde{u_{\rm IP}}+I_h u$. Then,
$$\|u-u_{\rm IP}\|_{\rm IP}\leq \|u-I_hu\|_{\rm IP}+\|I_h u-u_{\rm IP}\|_{\rm IP}\leq C_{\inter}h_{\rm max}^{\alpha}\|u\|_{2+\alpha}+\mathfrak{b}+\mathfrak{r}=\rho.$$
This proves the existence of a root of $N_{\ip}$ in a neighbourhood of $u$ and completes the proof of $(a)$.

  \medskip\noindent \textit{Step 2 (establishes $(b)$).} To prove the local uniqueness, suppose that there exists another solution ${u}_{\ip}^*$ to $\langle N_{\ip}({u}_{\ip}^*),\bullet \rangle=0$ in $ \widebar{B}(u,{\rho}) \cap S^2_{g_1}(\T)$. Then $u_{\ip}^*-I_h u\in S^2_0(\T)$ and $\mathscr{N}(u_{\ip}^*-I_h u)=0$. Since $\widetilde{u_{\ip}}$ is the unique solution of $\mathscr{N}(\widetilde{u_{\ip}})$ in $\overline{B}_h(0, \mathfrak{r}^*)\cap B_h(0,1)$, ${u}_{\ip}^*-I_h u$ lies either outside $\overline{B}_h(I_h u, \mathfrak{r}^*) $ or outside $B_h(I_{h} u,1) $. In the case $\widetilde{u_{\ip}}$ lies outside $\overline{B}_h(I_h u, \mathfrak{r}^*) $, the triangle inequality yields
\begin{align*}
    \frac{1}{{\mathfrak{aL}}} \leq  \mathfrak{r}^* &< \|u_{\ip}^*- I_h u\|_{\ip}\leq \|u_{\ip}^*-u\|_{\ip}+\|u- I_h u \|_{\ip}
    \leq {\rho}+ C_{\inter}h_{\rm max}^{\alpha} \|u\|_{2+\alpha}=2\rho-(\mathfrak{b}+\mathfrak{r})< 2{\rho} \leq  \frac{1}{{\mathfrak{aL}}}
\end{align*}
with a use of ${\rho} {\mathfrak{aL}} \leq 1/2$ in the last step. If ${u}_{\ip}^*-I_h u$ lies outside $B_h(0,1)$, then
$1 \leq \|{u}_{\ip}^*-I_h u\|_{\ip} \leq 2\rho < 1$, a contradiction. This proves the uniqueness of the discrete solution in a neighbourhood of $u$ and completes the proof of $(b)$. The Newton iterates with initial iterate $I_h u$ converges quadratically with a use of Theorem \ref{Kantorovich theorem}.b and completes the proof of $(c)$.
\end{proof}

\begin{rem}[error estimate]\label{errorc0ip}
    Similar to Remark \ref{errordG}, a straightforward algebraic manipulation of the term $({1-\sqrt{1-2\mathfrak{abL}}})/{\mathfrak{aL}}$ in Theorem \ref{kantorovichC0IP}.a, combined with the definition of $\mathfrak{b}$, yields the following error estimate in the energy norm:
    \begin{align*}
        \|u-u_{\ip}\|_{\ip}\leq C_{\inter}h_{\rm max}^\alpha\|u\|_{2+\alpha}+2\mathfrak{b}=(C_{\inter}\|u\|_{2+\alpha}+4\beta_0^{-1}\constant[\ref{NK-Nh}]\big)h_{\rm max}^\alpha.
    \end{align*}
\end{rem}

\begin{rem}[Broken $H^1$ error estimate]\label{H1errorc0ip}
   For the solutions $u \in \mathcal{A}(g_1)\cap H^{2+\alpha}(\Omega)$, $0< \alpha\leq 1$ and $u_\ip \in S^2_{g_1}(\T)$, of 
\eqref{pde:weak-formulation} and \eqref{discreteProbC0IP}, respectively, that satisfy the hypotheses of Theorem \ref{kantorovichC0IP}, the broken $H^1$ norm error bound 
    $   \|u - u_\ip\|_{1,\T} \lesssim h_{\rm max}^{\gamma}$ holds
 with the constant in $\lesssim$ independent of the mesh discretization parameter. The dual problems for the $C^0$IP discretization coincide with those of the dG case. Hence the assertion follows by arguments analogous to those employed in the proof of Theorem \ref{h1 estimate}. The only new term is
$\sum_{e\in\mathcal{E}}\int_e \{\partial^2(I_h\zeta)/\partial n\partial\tau\}_e\,[\partial\rho_h/\partial\tau]_e\,\mathrm{d}s$ 
from the integration by parts in $S_2$.
It vanishes: $\partial^2(I_h\zeta)/\partial n\partial\tau$ is constant on $e$ from each side, and $[\rho_h]_e=0$ at the endpoints of $e$, because $I_{\mathrm{M}}u$ interpolates $u$ at the vertices, $u_{\mathrm{IP}}$ is continuous, and $u_{\mathrm{IP}}=g_1$ at boundary vertices. Moreover, $\|\rho_h\|_{\ip}\leq \|I_{\rm M}u-u\|_{\ip}+\|u-u_{\ip}\|_{\ip}\lesssim h_{\max}^{\alpha}$ by Lemma \ref{Morley interpolation}.b and Remark \ref{errorc0ip}.
\end{rem}

\section{Numerical experiments}\label{Numerical-Experiments}
In this section, we investigate the numerical errors and convergence rates associated with the dG and $C^0$IP discretization for representative benchmark problems. The numerical experiments confirm the results of the theoretical convergence rate achieved in Theorems  \ref{kantorovich}  and \ref{kantorovichC0IP}. The manufactured solutions considered in this paper give rise to nonhomogeneous source terms.  Accordingly, we modify the Euler--Lagrange equation and the associated energy functional. 
All simulations were carried out with FEniCS 2019.1.0 \cite{Fenics}.%
\subsection{Preliminaries}\label{algorithm}
With an initial iterate $u_h^0$, the Newton-Kantorovich algorithm to obtain $n^{\text{th}}$ iterate $u_h^n$ from $(n-1)^{\text{th}}$ iterate $u_h^{n-1}$ reads $u_h^n=u_h^{n-1}-(D\mathscr{N}(u_h^{n-1}))^{-1}\mathscr{N}(u_h^{n-1}),$ that is,
\begin{align}\label{alg:Newton}
    D\mathscr{N}(u_h^{n-1})(u_h^n)=D\mathscr{N}(u_h^{n-1})(u_h^{n-1})-\mathscr{N}(u_h^{n-1}).
\end{align}
The definition of the operators involved leads to
\begin{align*}
    A_{h}(u_h^n,w_{h})+b_{u_h^{n-1}}(u_h^n,w_{h})=b_{u_h^{n-1}}(u_h^{n-1},w_{h})-(DW(u_h^{n-1}),w_{h})+L_{h}(w_{h}) \qquad \text{ for all } w_{h}\in V_h.
\end{align*}
This has been implemented using the built-in Newton Solver in FEniCS with the stopping criterion $\|u_h^n-u_h^{n-1}\|_{h}<10^{-10}$. In  Examples \ref{benchmark}--\ref{different omega}, the initial guesses $u_h^0$ are chosen to be the discrete solutions of the 
corresponding linear problem 
\begin{align*}
    \nabla\cdot(\nabla\cdot D^2 u)= f  &\text{ in }\; \Omega\; \text{ and }\
    u=g_1 ,\; \partial^2 u/\partial n^2=g_2  \text{ on }\partial\Omega.
\end{align*}
In all the numerical experiments reported in this paper, the convergence of the Newton's method is achieved within four to five iterations. The domain $\Omega$ is discretized into triangles using CGAL's mesh generator in FEniCS. 

\begin{figure}[H]
    \centering
    \begin{tabular}{cc}
        \includegraphics[scale=0.40]{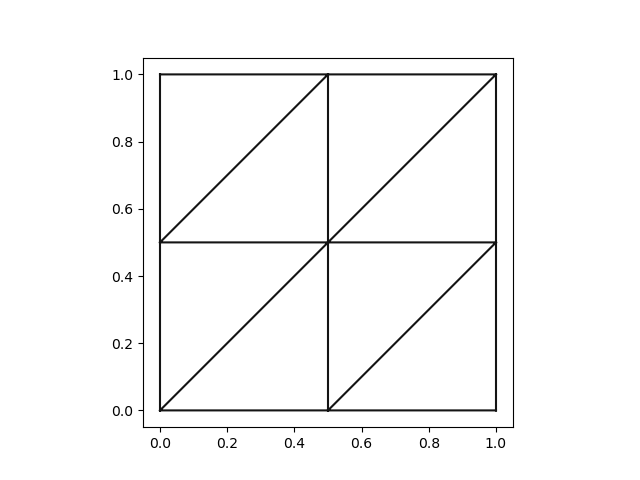}  & \includegraphics[scale=0.40]{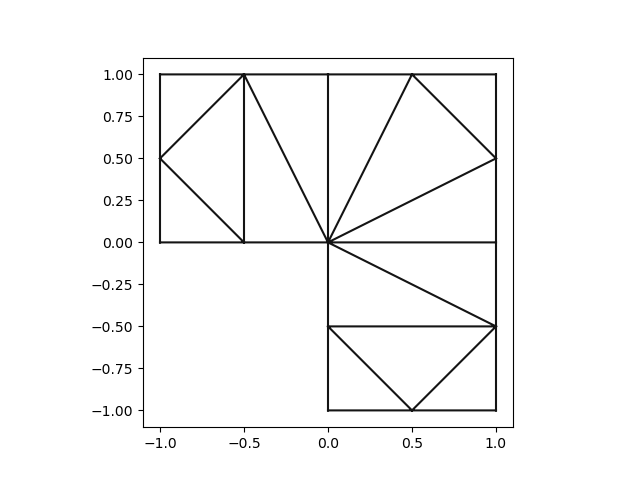}  
    \end{tabular}
        \caption{Initial mesh with first refinement for the unit square domain (left) and a non-convex domain (right).}
    \label{Initial Mesh}
\end{figure}

 For the exact solution $u$ of \eqref{pde:weak-formulation}
and the computed (either using dGFEM or $C^0$IP method) solution $u_h^i$ at the $i^{\text{th}}$-triangulation level $\mathcal{T}_i$, we define the  numerical error,  $\text{err}(i):=\|u-u_h^i \|_h$ and the mesh-size $h_{\text{max}}(i)$. The corresponding empirical convergence rate is given by
\begin{align*}
	\text{order} =  \ln\left(\frac{\text{err}(i)}{\text{err}(i-1)}\right)/\ln\left(\frac{h_{\text{max}}(i)}{h_{\text{max}}(i-1)}\right).
\end{align*} 
In addition, we report the numerical errors and convergence rates in the $|\bullet|_2$, $|\bullet|_1$, and $\|\bullet\|_0$ norms, obtained analogously with the corresponding modification of $\text{err}(i)$.
When the exact solution is unavailable, $\text{err}(i)$ instead refers to the piecewise incremental error
$\|u_h^{i+1}-u_h^{i} \|_h$ as the difference between two consecutive solutions $u_h^{i+1}$ and $u_h^{i}$ computed on $\mathcal{T}_{i+1}$ and $\mathcal{T}_{i}$, respectively.

\noindent %
In this section we include a source term $f\in L^2(\Omega)$ for an ease of construction of manufactured solution.
The discrete problem is then \eqref{discreteProb} with $L_h(v_h)$ replaced by $L_h(v_h)+(f,v_h)$ for all $v_h\in V_h$, and the discrete energy is
\begin{equation}\label{equn:dis-ener}
  \begin{aligned}
      \mathcal{J}_h(v_h)&:=\frac12A_h(v_h,v_h)+\int_\Omega W(v_h)\,\mathrm{d}x-L_h(v_h)-(f,v_h)+\frac{a_0}{2}\sum_{e\in\Ebdry}\frac{\sigma_{1,e}}{h_e^{3}}\|g_1\|_{0,e}^2,\\
  \mathcal{J}_h(v_h)&:=\frac12A_h(v_h,v_h)+\int_\Omega W(v_h)\,\mathrm{d}x-L_h(v_h)-(f,v_h),
  \end{aligned}
\end{equation}
for the dG and the $C^0$IP discretizations, respectively.
Since $A_h(\bullet,\bullet)$ is symmetric for $\theta=-1$, the discrete solutions are exactly the
critical points of $\mathcal{J}_h$ on $V_h$. Because $f$ enters only through the load, the Hessian of
$\mathcal{J}_h$ at $u_h$ is still $DN_h(u_h)$, so the Morse index is defined as the number of negative eigenvalues of $DN_h(u_h)$. For the
$C^0$IP method, $\mathcal{J}_h$ is defined analogously with $A_{\ip}$, $L_{\ip}$ and the
admissible set $S^2_{g_1}(\mathcal{T})$.

Following \cite{Apala_model}, we choose $a_0=0.001, a_1=-5, a_2=10, a_3=10$ for the  numerical experiments. The value of $\omega$ is chosen as $2$ in the formula for penalty parameter \eqref{def_penaltypara_dG}, \eqref{def_penaltypara2_dG} for both the discretizations, %
except in Example \ref{different omega}.

In Sections \ref{benchmark}--\ref{Lshaped}, we present computational results for the two solutions shown in Figure \ref{computed_solution}. Section \ref{different omega} discusses the effect of $\omega$ associated to the penalty parameters in both dGFEM and $C^0$IP method.
Section \ref{multiple-soln} is devoted to an example admitting multiple solutions, for which the exact solution is unknown.

\subsection{Numerical experiment on a smooth benchmark example}\label{benchmark}
The manufactured solution is chosen as $u=x^2y^2(1-x)^2(1-y)^2$ on a square domain $\Omega=(0,1)^2 $, and is plotted in Figure \ref{computed_solution} (left).  This is an example with a homogeneous essential boundary condition and a nonhomogeneous natural boundary condition. The associated source term $f$ and the boundary data $g_2$ are
derived  by substituting this manufactured solution into the left-hand side of \eqref{pde}. The errors are computed by comparing the computed solution with the exact solution. Optimal convergence rates are achieved for the $\|\bullet\|_{h}$ norm and confirms the theoretical convergence rate predicted in Theorem~\ref{kantorovich} and Remark \ref{errordG} for the dG method, and in Theorem \ref{kantorovichC0IP} and Remark \ref{errorc0ip} for the $C^0$IP method (see Table~\ref{table:Example1}). The table further reports the experimentally observed convergence rates in the norms $\|\bullet\|_0$, $|\bullet|_1$, and $|\bullet|_2$, which are in good agreement with the theoretical predictions of Theorem \ref{h1 estimate} and Remark \ref{H1errorc0ip}. %
For the $P_2$ polynomial approximation, convergence in the $\|\bullet\|_0$ norm and $|\bullet|_1$ seminorm are observed to be suboptimal and optimal, respectively, as theoretically expected. 
The computed values of the energy  $\mathcal{J}_h(\bullet)$ defined in \eqref{equn:dis-ener} are reported in the final column of the table.
\begin{figure}[H]
    \centering
    \begin{tabular}{cc}
        \includegraphics[scale=0.30]{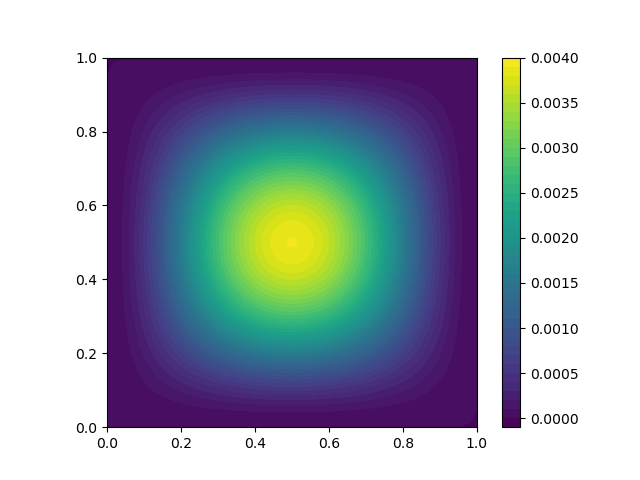}  & \includegraphics[scale=0.30]{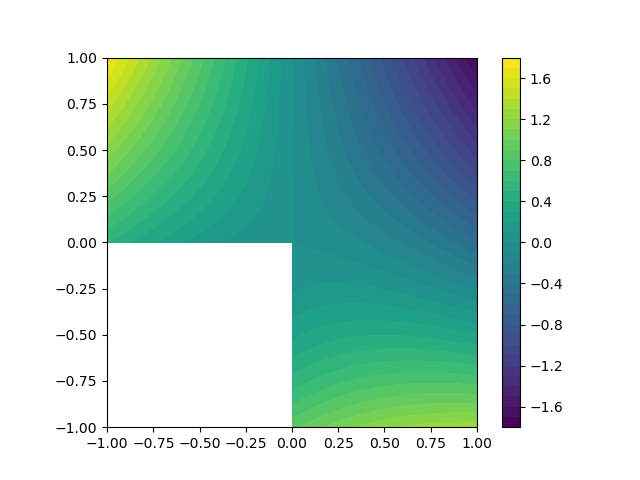} %
    \end{tabular}
    
    \caption{Computed solutions for experiment \ref{benchmark} (left) and \ref{Lshaped}(right).}
    \label{computed_solution}
\end{figure}

\begin{table}[H]
    \centering
\resizebox{\linewidth}{!}{
    \begin{tabular}{||c|c|c|c|c|c|c|c|c|c|}
    \hline
     $h$    & $\|e\|_h$ &   Order   & $|e|_2$ &   Order   & $|e|_1$ &  Order    & $\|e\|_{0}$ &  Order & Energy\\
    \hline\hline
  0.7071 & 6.88e-02 & -- & 5.39e-02 & --  & 3.33e-03 & -- & 3.07e-04 & -- & 5.73e-06\\
 0.3536 & 3.89e-02 & 0.824 & 3.32e-02 & 0.699  & 2.06e-03 & 0.688 & 2.25e-04 & 0.444 & 5.04e-06\\
 0.1768 & 2.25e-02 & 0.788 & 1.92e-02 & 0.789  & 1.36e-03 & 0.604 & 1.53e-04 & 0.559 & 4.75e-06\\
 0.0884 & 1.16e-02 & 0.959 & 9.13e-03 & 1.074  & 5.47e-04 & 1.312 & 6.15e-05 & 1.314 & 4.66e-06\\
 0.0442 & 5.68e-03 & 1.027 & 4.14e-03 & 1.140  & 1.60e-04 & 1.772 & 1.80e-05 & 1.774 & 4.63e-06\\
 0.0221 & 2.81e-03 & 1.014 & 1.98e-03 & 1.063  & 4.18e-05 & 1.940 & 4.69e-06 & 1.941 & 4.62e-06\\
 \hline
0.7071  & 7.16e-02 & -- & 5.62e-02 & --  & 3.72e-03 & -- & 3.25e-04 & -- & 6.15e-06\\
0.3536  & 4.09e-02 & 0.810 & 3.83e-02 & 0.553  & 2.65e-03 & 0.488 & 2.80e-04 & 0.212 & 5.22e-06\\
0.1768  & 2.60e-02 & 0.655 & 2.44e-02 & 0.651  & 1.95e-03 & 0.446 & 2.16e-04 & 0.377 & 4.82e-06\\
0.0884  & 1.42e-02 & 0.867 & 1.24e-02 & 0.971  & 9.55e-04 & 1.027 & 1.07e-04 & 1.018 & 4.69e-06\\
0.0442  & 6.88e-03 & 1.048 & 5.39e-03 & 1.206  & 3.17e-04 & 1.592 & 3.54e-05 & 1.591 & 4.64e-06\\
0.0221  & 3.34e-03 & 1.044 & 2.42e-03 & 1.153  & 8.65e-05 & 1.872 & 9.67e-06 & 1.872 & 4.62e-06\\
\hline
        \end{tabular}}
    \caption{Numerical errors and orders of convergence in energy norm, $H^2,\;H^1$ semi-norms and $L^2$ norm for the dG method (top) and the $C^0$IP method (bottom).}
    \label{table:Example1}
\end{table}

}
\subsection{Example with non-smooth boundary data}\label{Lshaped}
We consider the problem \eqref{pde}--\eqref{boundary} on the non-convex domain $\Omega=(-1,1)^2\setminus [0,1)\times(-1,0]$ with the exact solution $u=r^{5/3}\sin({5\theta}/{3})$ for which both boundary functions $g_1$ and $g_2$ are non-vanishing. The presence of the re-entrant corner reduces the regularity of the solution to $H^{2+{2}/{3}-\epsilon}(\Omega)$ for arbitrarily small $\epsilon>0$ \cite{Georgoulis_Houston}, so $\alpha$ can be taken arbitrarily close to $2/3$. { Since $\osc_2(g_2)=\mathcal{O}(h_{\max}^\alpha$) the theoretical convergence rate in the energy-norm is arbitrarily close to $2/3$.} %
The numerical errors, computed by comparing the discrete solution with the exact solution and reported in Table 
\ref{table:Example3}, confirm this theoretical prediction.  The table further reports the experimentally observed convergence rates in the norms $\|\bullet\|_0$, $|\bullet|_1$, and $|\bullet|_2$, along with the corresponding values of the energy functional $\mathcal{J}_h(\bullet)$. Due to the nonconvexity of the domain, the dual solution $\zeta$ generally has lower regularity ($\zeta\in H^{2+1/3-\epsilon}(\Omega)$), which 
yields linear convergence in the piecewise $H^1$ seminorm and $L^2$ norm.

\begin{table}[H]
    \centering
     \begin{tabular}{||c|c|c|c|c|c|c|c|c|c|}
    \hline
     $h$    & $\|e\|_h$ &   Order   & $|e|_2$ &   Order   & $|e|_1$ &  Order    & $\|e\|_{0}$ &  Order & Energy\\
    \hline\hline
0.6278  & 9.11e-01 & -- & 5.72e-01 & --  & 5.33e-02 & -- & 7.12e-03 & -- & -8.053927\\
0.3175  & 5.75e-01 & 0.676 & 4.48e-01 & 0.360  & 3.95e-02 & 0.439 & 5.12e-03 & 0.484 & -8.052348\\
0.1590  & 4.64e-01 & 0.311 & 3.73e-01 & 0.262  & 3.32e-02 & 0.253 & 3.78e-03 & 0.439 & -8.052003\\
0.0795  & 2.56e-01 & 0.858 & 2.05e-01 & 0.868  & 1.51e-02 & 1.134 & 1.70e-03 & 1.148 & -8.051719\\
0.0398  & 1.63e-01 & 0.652 & 1.17e-01 & 0.812  & 6.18e-03 & 1.291 & 6.84e-04 & 1.316 & -8.051629\\
 \hline
0.6278  & 8.07e-01 & -- & 5.51e-01 & --  & 4.44e-02 & -- & 4.83e-03 & -- & -8.053968\\
0.3175  & 5.44e-01 & 0.577 & 4.42e-01 & 0.322  & 3.57e-02 & 0.319 & 4.62e-03 & 0.063 & -8.052350\\
0.1590  & 4.47e-01 & 0.285 & 3.64e-01 & 0.280  & 3.05e-02 & 0.226 & 3.47e-03 & 0.413 & -8.052000\\
0.0795  & 2.59e-01 & 0.787 & 2.17e-01 & 0.749  & 1.52e-02 & 1.003 & 1.73e-03 & 1.007 & -8.051719\\
0.0398  & 1.60e-01 & 0.698 & 1.20e-01 & 0.849  & 5.45e-03 & 1.483 & 5.87e-04 & 1.559 & -8.051629\\
\hline
    \end{tabular}
    \caption{Numerical errors and orders of convergence in energy norm, $H^2,\;H^1$ semi-norms and $L^2$ norm for the dG method (top) and the $C^0$IP method (bottom).}
    \label{table:Example3}
\end{table}

\subsection{Investigation of parameter $\omega$}\label{different omega}

The manufactured solution $u = \sin x \sin y$ on the domain $\Omega=(0,1)^2$ is adopted to investigate the influence of the parameter $\omega$ on the order of convergence and the condition number. For this choice of exact solution, both boundary conditions $g_1$ and $g_2$ are non-vanishing.

\medskip\noindent
Recall that the guaranteed lower bound $a_0\bigl(1-\sqrt{1/\omega}\bigr)$ established in Lemma \ref{bddA}.b is  theoretically valid only for $\omega > 1$. Interestingly, even the choice $\omega = 1$, and indeed values as small as $\omega\geq 0.6$, produces a stable discretization in the example under consideration. Analogous behaviour is observed for the $C^0$IP discretization.

\medskip\noindent

\begin{figure}[H]
\centering

\begin{minipage}{0.48\textwidth}
\centering
\begin{tikzpicture}
\begin{loglogaxis}[
    title={dG Discretization},
    xlabel={$h$},
    ylabel={Energy Norm Error},
    grid=major,
    legend pos=south west,
    legend style={font=\small},
    xmin=0.015, xmax=0.6,
    ymin=1.1e-02, ymax=0.46,      %
    width=7.5cm, height=8cm,
    xtick={0.0221, 0.0442, 0.0884, 0.1768, 0.3536},
    xticklabels={0.0221, 0.0442, 0.0884, 0.1768, 0.3536},
    x dir=reverse,
    mark size=2pt,
]

\addplot[blue, thick, mark=*]
  coordinates {(0.3536,2.44e-01)(0.1768,1.40e-01)(0.0884,6.72e-02)(0.0442,3.58e-02)(0.0221,2.22e-01)};
\addlegendentry{$\omega=0.5$}

\addplot[green!70!black, thick, mark=triangle*]
  coordinates {(0.3536,2.47e-01)(0.1768,1.22e-01)(0.0884,6.09e-02)(0.0442,3.03e-02)(0.0221,1.51e-02)};
\addlegendentry{$\omega=0.6$}

\addplot[orange, thick, mark=diamond*]
  coordinates {(0.3536,2.68e-01)(0.1768,1.32e-01)(0.0884,6.59e-02)(0.0442,3.29e-02)(0.0221,1.64e-02)};
\addlegendentry{$\omega=1$}

\addplot[purple, thick, mark=pentagon*]
  coordinates {(0.3536,3.23e-01)(0.1768,1.61e-01)(0.0884,7.97e-02)(0.0442,3.98e-02)(0.0221,1.99e-02)};
\addlegendentry{$\omega=2$}

\addplot[brown, thick, mark=star]
  coordinates {(0.3536,3.67e-01)(0.1768,1.91e-01)(0.0884,9.18e-02)(0.0442,4.58e-02)(0.0221,2.29e-02)};
\addlegendentry{$\omega=3$}

\addplot[black, thick] coordinates {(0.05, 0.03) (0.1, 0.03)};
\addplot[black, thick] coordinates {(0.1, 0.03) (0.1, 0.06)};
\addplot[black, thick] coordinates {(0.05, 0.03) (0.1, 0.06)};
\fill[gray!15](0.05, 0.03) -- (0.1, 0.03) -- (0.1, 0.06) -- cycle;
\node at (axis cs: 0.07, 0.027) {\small $1$};
\node at (axis cs: 0.108, 0.044) {\small $1$};

\end{loglogaxis}
\end{tikzpicture}
\end{minipage}
\hfill
\begin{minipage}{0.48\textwidth}
\centering
\begin{tikzpicture}
\begin{loglogaxis}[
    title={$C^0$IP Discretization},
    xlabel={$h$},
    ylabel={Energy Norm Error},
    grid=major,
    legend pos=south west,
    legend style={font=\small},
    xmin=0.016, xmax=0.6,
    ymin=1.3e-02, ymax=0.5,      %
    width=7.5cm, height=8cm,
    xtick={0.0221, 0.0442, 0.0884, 0.1768, 0.3536},
    xticklabels={0.0221, 0.0442, 0.0884, 0.1768, 0.3536},
    x dir=reverse,
    mark size=2pt,
]

\addplot[blue, thick, mark=*]
  coordinates {(0.3536,2.94e-01)(0.1768,1.43e-01)(0.0884,9.29e-02)(0.0442,5.07e-02)(0.0221,1.85e-02)};
\addlegendentry{$\omega=0.5$}

\addplot[green!70!black, thick, mark=triangle*]
  coordinates {(0.3536,3.17e-01)(0.1768,1.47e-01)(0.0884,7.47e-02)(0.0442,3.76e-02)(0.0221,1.87e-02)};
\addlegendentry{$\omega=0.6$}

\addplot[orange, thick, mark=diamond*]
  coordinates {(0.3536,3.48e-01)(0.1768,1.66e-01)(0.0884,8.27e-02)(0.0442,4.14e-02)(0.0221,2.08e-02)};
\addlegendentry{$\omega=1$}

\addplot[purple, thick, mark=pentagon*]
  coordinates {(0.3536,3.92e-01)(0.1768,2.27e-01)(0.0884,1.03e-01)(0.0442,5.15e-02)(0.0221,2.58e-02)};
\addlegendentry{$\omega=2$}

\addplot[brown, thick, mark=star]
  coordinates {(0.3536,4.48e-01)(0.1768,3.36e-01)(0.0884,1.20e-01)(0.0442,5.99e-02)(0.0221,3.00e-02)};
\addlegendentry{$\omega=3$}
\addplot[black, thick] coordinates {(0.04, 0.03) (0.08, 0.03)};
\addplot[black, thick] coordinates {(0.08, 0.03) (0.08, 0.06)};
\addplot[black, thick] coordinates {(0.04, 0.03) (0.08, 0.06)};
\fill[gray!15](0.04, 0.03) -- (0.08, 0.03) -- (0.08, 0.06) -- cycle;
\node at (axis cs: 0.06, 0.027) {\small $1$};
\node at (axis cs: 0.088, 0.044) {\small $1$};

\end{loglogaxis}
\end{tikzpicture}
\end{minipage}

\caption{Errors in the energy norm for $\omega=0.5, 0.6, 1, 2, 3$ for dG (left) and $C^0$IP (right).}
\label{fig:energy-norm-errors}
\end{figure}
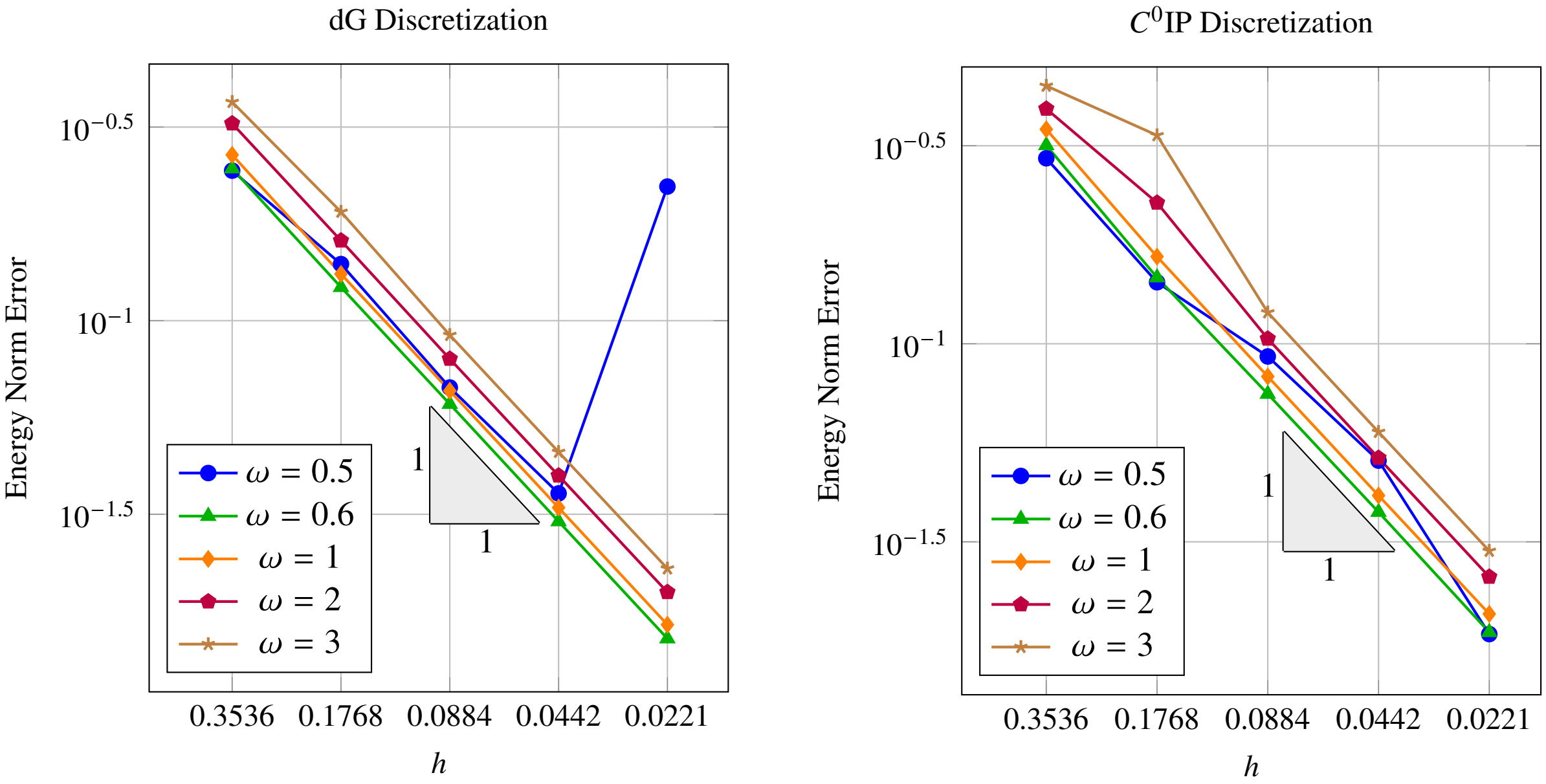

\begin{figure}[H]
\centering

\begin{minipage}{0.48\textwidth}
\centering
\begin{tikzpicture}
\begin{loglogaxis}[
    title={dG Discretization},
    xlabel={$h$},
    ylabel={Condition Number},
    grid=major,
    legend pos=north west,
    legend style={font=\tiny},
    xmin=0.04, xmax=1.4,
    width=7cm, height=6cm,
    xtick={0.0884, 0.1768, 0.3536, 0.7071},
    xticklabels={0.0884, 0.1768, 0.3536, 0.7071},
    x dir=reverse,
    mark size=2pt,
]

\addplot[blue, thick, mark=square*]
  coordinates {(0.7071,4.25e+02)(0.3536,6.67e+03)(0.1768,1.11e+05)(0.0884,1.80e+06)};
\addlegendentry{$\omega=1$}

\addplot[red, thick, mark=*]
 coordinates {(0.7071,6.50e+02)(0.3536,1.26e+04)(0.1768,2.22e+05 )(0.0884,3.64e+06)};
\addlegendentry{$\omega=2$}

\addplot[green!70!black, thick, mark=triangle*]
  coordinates {(0.7071,1.04e+03)(0.3536,2.75e+04)(0.1768,5.37e+05)(0.0884,9.11e+06)};
\addlegendentry{$\omega=5$}

\addplot[orange, thick, mark=diamond*]
  coordinates {(0.7071,1.34e+03)(0.3536,4.63e+04)(0.1768,1.01e+06)(0.0884,1.80e+07)};
\addlegendentry{$\omega=10$}

\addplot[purple, thick, mark=pentagon*]
  coordinates {(0.7071,2.93e+03)(0.3536,1.92e+05)(0.1768,5.67e+06)(0.0884,1.41e+08)};
\addlegendentry{$\omega=100$}
\end{loglogaxis}
\end{tikzpicture}
\end{minipage}
\hfill
\begin{minipage}{0.48\textwidth}
\centering
\begin{tikzpicture}
\begin{loglogaxis}[
    title={$C^0$IP Discretization},
    xlabel={$h$},
    ylabel={Condition Number},
    grid=major,
    legend pos=north west,
    legend style={font=\tiny},
    xmin=0.04, xmax=1.4,
    width=7cm, height=6cm,
    xtick={0.0884, 0.1768, 0.3536, 0.7071},
    xticklabels={0.0884, 0.1768, 0.3536, 0.7071},
    x dir=reverse,
    mark size=2pt,
]

\addplot[blue, thick, mark=square*]
  coordinates {(0.7071,7.00e+03)(0.3536,9.10e+04)(0.1768,1.26e+06)(0.0884,1.86e+07)};
\addlegendentry{$\omega=1$}

\addplot[red, thick, mark=*]
  coordinates {(0.7071,1.59e+04)(0.3536,2.12e+05)(0.1768,2.94e+06)(0.0884,4.32e+07)};
\addlegendentry{$\omega=2$}

\addplot[green!70!black, thick, mark=triangle*]
  coordinates {(0.7071,4.28e+04)(0.3536,5.75e+05)(0.1768,8.13e+06)(0.0884,1.20e+08)};
\addlegendentry{$\omega=5$}

\addplot[orange, thick, mark=diamond*]
  coordinates {(0.7071,8.76e+04)(0.3536,1.18e+06)(0.1768,1.68e+07)(0.0884,2.48e+08)};
\addlegendentry{$\omega=10$}

\addplot[purple, thick, mark=pentagon*]
  coordinates {(0.7071,8.93e+05)(0.3536,1.21e+07)(0.1768,1.72e+08)(0.0884,2.54e+09)};
\addlegendentry{$\omega=100$}
\end{loglogaxis}
\end{tikzpicture}
\end{minipage}

\caption{Condition number for $\omega=1,2,5,10,100$ for dG (left) and $C^0$IP (right).}
\label{fig:condition-numbers}
\end{figure}
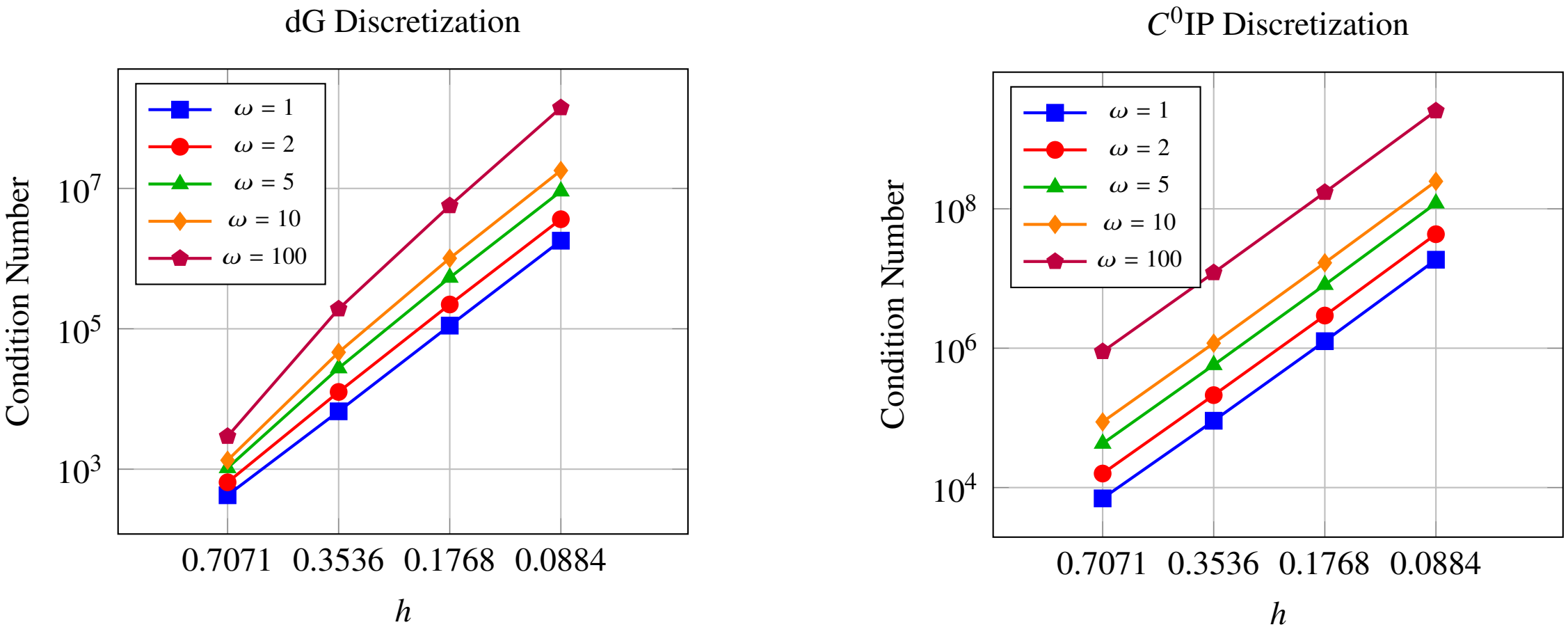

\noindent As noted in \cite{local-penalty-parameter}, moderate choices of the penalty parameter $\omega$ tend to be more effective in practice; excessively large values can adversely affect the conditioning of the stiffness matrix. To investigate this effect, the condition numbers corresponding to $\omega = 1, 2, 5, 10,$ and $100$ are reported in Figure \ref{fig:condition-numbers} for both the dG and $C^0$IP discretizations.

\subsection{Multiple solutions for different initial points in the NK algorithm}\label{multiple-soln}
The non-convex energy under consideration indeed exhibits multiple critical points. In this example, 
we report such observation of  multiple discrete solutions to \eqref{discreteProb}, obtained through different choices of initial guesses in the Newton-Kantorovich iteration \eqref{alg:Newton}.

\begin{figure}[H]
    \centering
    \begin{tabular}{  c c}
       \hspace{-2 mm} 
       \includegraphics[scale=0.32]{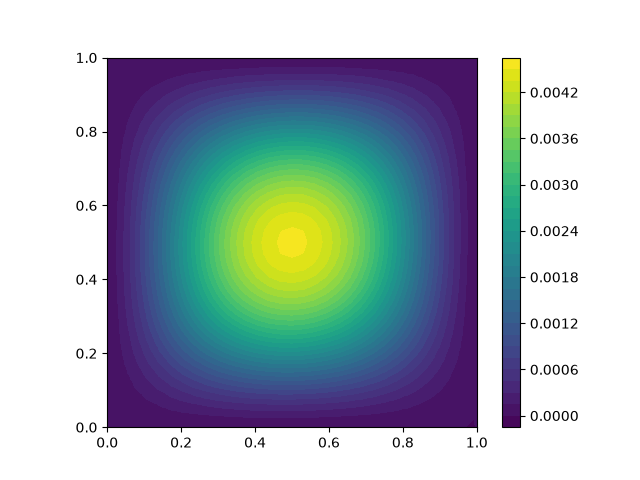} & \includegraphics[scale=0.32]{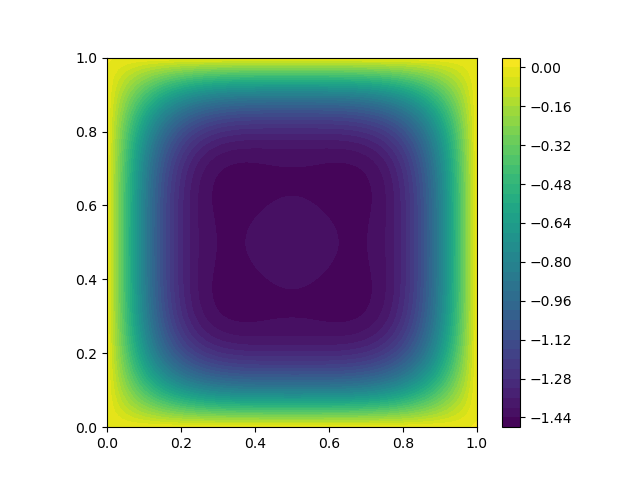}
    \end{tabular}
    \caption{Discrete solutions for $u_h^0=$ solution of the linear problem (left)  and $u_h^0=-1$ (right) in Newton algorithm.}
    \label{tab:Example3.1}
\end{figure}

\smallskip\noindent We study \eqref{pde}-\eqref{boundary} on the unit square domain $\Omega=(0,1)^2 $, and  the boundary conditions   corresponding to  $u=x^2y^2(1-x)^2(1-y)^2 $, that is, $g_1 =u|_{\partial\Omega}$ and $g_2=\left.{\partial^2 u}/{\partial {n}^2}\right|_{\partial\Omega}$. In this case, the source term satisfies $f=0$ in the discrete energy functional \eqref{equn:dis-ener}, and consequently the exact solution is unknown. Therefore, the errors are computed by comparing discrete solutions at two consecutive discretization levels. 
To investigate the multiplicity of solutions, we employ two different initial guesses in the Newton iteration: (i) the solution of the corresponding linearized problem, denoted by $u_h^0$, and (ii) the constant initial guess $u_h^0=-1$. These choices lead to two distinct discrete solutions, shown in Figure \ref{tab:Example3.1}.

\smallskip\noindent To determine the nature of these critical points of $\mathcal{J}_{h}(\bullet)$, we compute the discrete Morse index at several levels of mesh refinement. On every mesh with $h_{\max}\le\sqrt2/4$, the Morse index is $3$ for the solution obtained from the first initial guess and $0$ for the solution obtained from $u_h^0=-1$. Consequently, the first of the two numerically observed solutions of \eqref{equn:dis-ener} is a saddle point of $\mathcal{J}_{h}(\bullet)$, whereas the second is a local minimizer.

\section{Conclusion} \label{conclusions}
{
This paper discusses the dG and $C^0$IP   finite element framework for the fourth-order nonlinear partial differential equations with simply-supported boundary conditions that appear in Smectic-A liquid crystal models. The existence and local uniqueness of the discrete  solution approximating a regular solution of the continuous PDE, error estimates in energy norm and broken $H^1$ norm are established. The analysis accommodates reduced regularity of the exact solution in non-convex Lipschitz domains. Furthermore, a local choice of the penalty parameters, based on the underlying triangulation geometry, establishes the stability properties of the discrete bilinear form $A_h(\bullet, \bullet ).$ %

Numerical experiments are conducted on three representative examples to demonstrate the broad applicability of our method: a smooth benchmark problem, a case with non-smooth boundary data, and a problem with smooth data $f, g_1, g_2$ for which the associated energy functional admits multiple critical points. The results empirically confirm the optimal convergence rate predicted by Theorem \ref{kantorovich} in the energy norm, alongside the quadratic convergence of Newton's method. Furthermore, we report the convergence rates on the norms $\|\bullet\|_0$, $|\bullet|_1$, and $|\bullet|_2$ for the selected examples utilizing $P_2$-polynomial approximations. 
The example featuring multiple minimizers confirms the non-convex characteristics of the energy functional, and opens the door for intriguing numerical studies into equilibrium configurations and bifurcations across various confined geometries, as well as the impact of bifurcations on theoretical analyses. 
Furthermore, we are interested in extending the finite element framework to address the complexities of the coupled nonlinear system of equations governed by the Landau-de Gennes theory, in both 2D and 3D,  for smectic-A liquid crystals.}

\section*{Acknowledgements}        
N. N. acknowledges the support of J.C. Bose grant ANRF/JBG/2025/000209/HAA and the local hospitality from VIASM during her visit. R. M. acknowledges the support of Department of Science and Technology, India (INSPIRE Faculty Fellowship, IFA24-MA 208). S. M. acknowledges the support of National Board for Higher Mathematics, India. The authors acknowledge the use of Claude (Anthropic) for assistance with language editing.

\bibliographystyle{amsplain}
		\bibliography{reference}

@article{BlumRannacher1980,
  author  = {Blum, H. and Rannacher, R.},
  title   = {On the boundary value problem of the biharmonic operator on domains with angular corners},
  journal = {Math. Methods Appl. Sci.},
  volume  = {2},
  number  = {4},
  pages   = {556--581},
  year    = {1980},
  doi     = {10.1002/mma.1670020416}
}

@article{Tami2019,
  author  = {Tami, A.},
  title   = {The elliptic problems in a family of planar open sets},
  journal = {Appl. Math.}, volume = {64}, number = {5}, pages = {485--499}, year = {2019},
  doi     = {10.21136/AM.2019.0057-19}}

@article{Worsey-Farin,
  author  = {Worsey, A. J. and Farin, G.},
  title   = {An {$n$}-dimensional {Clough-Tocher} interpolant},
  journal = {Constr. Approx.},
  volume  = {3},
  pages   = {99--110},
  year    = {1987},
  doi     = {10.1007/BF01890556}
}

@article{BRENNER_Morley,
title = {{A Morley finite element method for the displacement obstacle problem of clamped Kirchhoff plates}},
journal = {J. Comput. Appl. Maths.},
volume = {254},
pages = {31-42},
year = {2013},
author = {S. C. Brenner and L. Y. Sung and H. Zhang and Y. Zhang}
}

@article{CC_Gallistl,
author = {Carstensen, C. and Gallistl, D.},
year = {2014},
month = {01},
pages = {},
title = {Guaranteed lower eigenvalue bounds for the biharmonic equation},
volume = {1},
journal = {Numer. Math.},
doi = {10.1007/s00211-013-0559-z}
}

@article{Georgoulis_Houston,
author = {Georgoulis, E. H. and Houston, P.},
year = {2009},
month = {06},
pages = {573-594},
title = {{Discontinuous Galerkin methods for the biharmonic problem}},
volume = {29},
journal = {IMA J. Numer. Anal.},
doi = {10.1093/imanum/drn015}
}

@article{farrell2023finiteelementdiscretizationsmecticdensity,
      title={Finite-element discretization of the smectic density equation}, 
      author={P. E. Farrell and A. Hamdan and S. P. MacLachlan},
      year={2023},
      journal={arXiv preprint arXiv:2207.12916},
      archivePrefix={arXiv},
      primaryClass={math.NA},
      url={https://arxiv.org/abs/2207.12916}, 
}

@article{DEGENNESModel,
title = {An analogy between superconductors and smectics {A}},
journal = {Solid State Communications},
volume = {10},
number = {9},
pages = {753-756},
year = {1972},
issn = {0038-1098},
doi = {https://doi.org/10.1016/0038-1098(72)90186-X},
url = {https://www.sciencedirect.com/science/article/pii/003810987290186X},
author = {P. G. {de Gennes}}
}

@article{BallBedfordModel,
author = {J. M. Ball and S. J. Bedford},
title = {Discontinuous Order Parameters in Liquid Crystal Theories},
journal = {Molecular Crystals and Liquid Crystals},
volume = {612},
number = {1},
pages = {1--23},
year = {2015},
publisher = {Taylor \& Francis},
doi = {10.1080/15421406.2015.1030571},


URL = { 
    
        https://doi.org/10.1080/15421406.2015.1030571
    
    

},
eprint = { 
    
        https://doi.org/10.1080/15421406.2015.1030571
    
    

}

}

@article{PSS-Model,
  title = {Modeling smectic layers in confined geometries: Order parameter and defects},
  author = {Pevnyi, M. Y. and Selinger, J. V. and Sluckin, T. J.},
  journal = {Phys. Rev. E},
  volume = {90},
  issue = {3},
  pages = {032507},
  numpages = {8},
  year = {2014},
  month = {Sep},
  publisher = {American Physical Society},
  doi = {10.1103/PhysRevE.90.032507},
  url = {https://link.aps.org/doi/10.1103/PhysRevE.90.032507}
}

@book{Ern-Guermond,
author = {Ern, A. and Guermond, J. L.},
year = {2021},
pages = {},
title = {Finite Elements {I}: Approximation and Interpolation},
isbn = {978-3-030-56340-0},
publisher = {Cham, Switzerland: Springer},
doi = {10.1007/978-3-030-56341-7}
}

@article{Gudi2013,
  title={Analysis of an Interior Penalty Method for Fourth Order Problems on Polygonal Domains},
  author={Gudi, T. and Gupta, H. S. and Nataraj, N.},
  journal={J. Sci. Comput.},
  volume={54},
  number={1},
  pages={177--199},
  year={2013},
  month={Jan},
  publisher={Springer},
  doi={10.1007/s10915-012-9612-9}
}

@book{virga1994,
  author    = {E. G. Virga},
  title     = {Variational Theories for Liquid Crystals},
  edition   = {1st},
  year      = {1994},
  address   = {Boca Raton},
  publisher = {Chapman and Hall/CRC},
  isbn      = {9780203734421},
  doi       = {10.1201/9780203734421},
  pages     = {398},
}

@book {CC-NN-book,
    AUTHOR = {Carstensen, C. and Nataraj, N.},
     TITLE = {Mathematics and Computation of Fourth-order Problems},
 PUBLISHER = {Under Preparation},
}

@article{NEILAN-enrichment,
title = {Discrete {M}iranda–{T}alenti estimates and applications to linear and nonlinear PDEs},
journal = {J. Comput. Appl. Math.},
volume = {356},
pages = {358-376},
year = {2019},
issn = {0377-0427},
doi = {https://doi.org/10.1016/j.cam.2019.01.032},
url = {https://www.sciencedirect.com/science/article/pii/S0377042719300482},
author = {Neilan, M. and Wu, M.}
}

@article{Linear-Neumann,
author = {Mangal, S. and Nataraj, N.},
title = {Discontinuous {G}alerkin finite element method for biharmonic problem with {N}eumann-type boundary conditions},
journal = {arxiv preprint}
}

@article{local-penalty-parameter,
url = {https://doi.org/10.1515/jnma-2023-0028},
title = {Local parameter selection in the ${C}^0$interior penalty method for the biharmonic equation},
author = {Bringmann, P. and Carstensen, C. and Streitberger, J.},
pages = {257--273},
volume = {32},
number = {3},
journal = {J. Numer. Math.},
doi = {doi:10.1515/jnma-2023-0028},
year = {2024},
lastchecked = {2026-03-24}
}

@article{Exact-inverse,
title = {What are C and h?: Inequalities for the analysis and design of finite element methods},
journal = {Comput. Meth. Appl. Mech. Eng.},
volume = {97},
number = {2},
pages = {157-192},
year = {1992},
issn = {0045-7825},
doi = {https://doi.org/10.1016/0045-7825(92)90162-D},
url = {https://www.sciencedirect.com/science/article/pii/004578259290162D},
author = {Harari, I. and Hughes, T. J. R.}
}

@article{exact-discretetrace,
title = {On the constants in hp-finite element trace inverse inequalities},
journal = {Computer. Meth. Appl. Mech. Engin.},
volume = {192},
number = {25},
pages = {2765-2773},
year = {2003},
issn = {0045-7825},
doi = {https://doi.org/10.1016/S0045-7825(03)00294-9},
url = {https://www.sciencedirect.com/science/article/pii/S0045782503002949},
author = {T. Warburton and J.S. Hesthaven}
}

@article{NN-CC-semilinear-abstract,
author = {Carstensen, C. and Nataraj, N. and C. Remesan, G. and Shylaja, D.},
year = {2023},
month = {06},
pages = {1-46},
title = {Unified a priori analysis of four second-order FEM for fourth-order quadratic semilinear problems},
volume = {154},
journal = {Numer. Math.},
doi = {10.1007/s00211-023-01356-w}
}

@article{Fenics,
  title     = {The {FEniCS} Project Version 1.5},
  author    = {Alnæs, M. S. and Blechta, J. and Hake, J. and Johansson, A. and Kehlet, B. and Logg, A. and Richardson, C. N. and Ring, J. and Rognes, M. E. and Wells, G. N.},
  journal   = {Archive of Numerical Software},
  year      = {2015},
  pages = {9-23},
  volume    = {3},
  doi       = {10.11588/ans.2015.100.20553},
}

@article{Suli-Mozolevski-dG-biharmonic,
author = {Mozolevski, I. and Süli, E. and Bösing, P.},
year = {2007},
month = {03},
pages = {465-491},
title = {hp
-Version 
a priori
Error Analysis of Interior Penalty Discontinuous {G}alerkin Finite Element Approximations to the Biharmonic Equation},
volume = {30},
journal = {J. Sci. Comput.},
doi = {10.1007/s10915-006-9100-1}
}

@article{Brenner_Sung_C0IP,
author = {Brenner, S. C. and Sung, L. Y.},
year = {2005},
month = {06},
pages = {83-118},
title = {${C}^0$ Interior Penalty Methods for Fourth Order Elliptic Boundary Value Problems on Polygonal Domains},
volume = {22-23},
journal = {J. Sci. Comput.},
doi = {10.1007/s10915-004-4135-7}
}

@article{CARSTENSEN202627,
title = {Crouzeix-{R}aviart finite elements for lower energy bounds in {G}inzburg-{L}andau-type minimisation},
journal = {Comput. Math. Appl.},
volume = {214},
pages = {27-50},
year = {2026},
issn = {0898-1221},
doi = {https://doi.org/10.1016/j.camwa.2026.03.029},
url = {https://www.sciencedirect.com/science/article/pii/S0898122126001318},
author = {C. Carstensen and A. K. Dond and R. R. Maity and N. Nataraj},
}

@article {ruma_ferronematics,
    AUTHOR = {Maity, R. R. and Majumdar, A. and Nataraj, N.},
     TITLE = {Parameter dependent finite element analysis for ferronematics
              solutions},
   JOURNAL = {Comput. Math. Appl.},
  FJOURNAL = {Computers \& Mathematics with Applications. An International
              Journal},
    VOLUME = {103},
      YEAR = {2021},
     PAGES = {127--155},
      ISSN = {0898-1221,1873-7668},
   MRCLASS = {65N30 (65N15 76A15)},
       DOI = {10.1016/j.camwa.2021.10.027},
       URL = {https://doi.org/10.1016/j.camwa.2021.10.027},
}

@article{Carstensen2025AdaptiveCR,
title = {Adaptive {C}rouzeix-{R}aviart finite elements for a non-convex {G}inzburg-{L}andau model for nematic liquid crystals},
journal = {Comput. Meth. Appl. Mech. Eng.},
volume = {452},
pages = {118646},
year = {2026},
issn = {0045-7825},
doi = {https://doi.org/10.1016/j.cma.2025.118646},
url = {https://www.sciencedirect.com/science/article/pii/S0045782525009181},
author = {C. Carstensen and A. K. Dond and R. R. Maity and N. Nataraj and L. Th\'eallier},
}

@article{Ruma_m2an,
    title = {{\it {A} priori} and {\it a posteriori} error analysis for
              semilinear problems in liquid crystals},
    author = {Maity, R. R. and Majumdar, A. and Nataraj, N.},
   journal = {ESAIM Math. Model. Numer. Anal.},
  FJOURNAL = {ESAIM. Mathematical Modelling and Numerical Analysis},
    VOLUME = {57},
      YEAR = {2023},
    NUMBER = {6},
     PAGES = {3201--3250},
      ISSN = {2822-7840,2804-7214},
   MRCLASS = {65N12 (35J15 35J47 65N30 76A15 82D30)},
       DOI = {10.1051/m2an/2023056},
       URL = {https://doi.org/10.1051/m2an/2023056},
}

@article{Norbert_smectic,
      title={Tensor finite elements for Smectic liquid crystals}, 
      author={Führer, T. and Heuer, N. and Linß, T.},
      year={2025},
      journal={arXiv preprint arXiv:2505.20493},
      eprint={2505.20493},
      archivePrefix={arXiv},
      primaryClass={math.NA},
      url={https://arxiv.org/abs/2505.20493}, 
}

@article{Apala_model,
author = {Shi, B. and Han, Y. and Ma, C. and Majumdar, A. and Zhang, L.},
title = {A Modified {L}andau-de {G}ennes Theory for {S}mectic Liquid Crystals: Phase Transitions and Structural Transitions},
journal={SIAM J. Appl. Math.},
volume = {85},
number = {2},
pages = {821-847},
year = {2025},
doi = {10.1137/24M1682105},

URL = { 
    
        https://doi.org/10.1137/24M1682105
    
    

},
eprint = { 
    
        https://doi.org/10.1137/24M1682105
    
    

}
}

@book{Kantorovich_1948,
  title={Functional Analysis and Applied Mathematics},
  author={Kantorovich, L.V.},
  url={https://books.google.co.in/books?id=Q1xzxwEACAAJ},
  year={1952},
  publisher={National Bureau of Standards}
}

@book{zeidler,
  title={Nonlinear Functional Analysis and Its Applications},
  author={Zeidler, E.},
  number={v. 1},
  isbn={9783540909149},
  lccn={83020455},
  url={https://books.google.co.in/books?id=sCNXnAEACAAJ},
  year={1986},
  publisher={Springer}
}

@article {Xia_Farrell_2023,
    AUTHOR = {Xia, J. and Farrell, P. E.},
     TITLE = {Variational and numerical analysis of a $\bf {Q}$-tensor model
              for {S}mectic-{A} liquid crystals},
   JOURNAL = {ESAIM Math. Model. Numer. Anal.},
  FJOURNAL = {ESAIM. Mathematical Modelling and Numerical Analysis},
    VOLUME = {57},
      YEAR = {2023},
    NUMBER = {2},
     PAGES = {693--716},
      ISSN = {2822-7840,2804-7214},
   MRCLASS = {65N12 (35B45 49J10 65N30 76A15)},
MRREVIEWER = {Pingwen\ Zhang},
       DOI = {10.1051/m2an/2022083},
       URL = {https://doi.org/10.1051/m2an/2022083},
}

@book {Brenner,
    AUTHOR = {Brenner, S. C. and Scott, L. R.},
     TITLE = {The mathematical theory of finite element methods},
    SERIES = {Texts in Applied Mathematics},
    VOLUME = {15},
 PUBLISHER = {Springer-Verlag, New York},
      YEAR = {1994},
     PAGES = {xii+294},
      ISBN = {0-387-94193-2},
   MRCLASS = {65-01 (46N40 65L60 65M60 65N30 73V05 76M10)},
MRREVIEWER = {J.\ T.\ Oden},
       DOI = {10.1007/978-1-4757-4338-8},
       URL = {https://doi.org/10.1007/978-1-4757-4338-8},
}

@article{BrennerTrace,
author = {Brenner, S. C. and Owens, L. and Sung, L.},
journal = {ETNA. Elect. Transac. on Numer. Anal. [electronic only]},
language = {eng},
pages = {107-127},
publisher = {Kent State University, Department of Mathematics and Computer Science},
title = {A weakly over-penalized symmetric interior penalty method},
url = {http://eudml.org/doc/130642},
volume = {30},
year = {2008},
}

@article{Enrichment,
    author = {Georgoulis, E. H. and Houston, P. and Virtanen, J.},
    journal = {IMA J. Numer. Anal.},
title = {An a posteriori error indicator for discontinuous {G}alerkin approximations of fourth-order elliptic problems},
    volume = {31},
    number = {1},
    pages = {281-298},
    year = {2009},
    month = {09},
    issn = {0272-4979},
    doi = {10.1093/imanum/drp023},
    url = {https://doi.org/10.1093/imanum/drp023},
    eprint = {https://academic.oup.com/imajna/article-pdf/31/1/281/2355455/drp023.pdf},
}

@article {Poincare_Brenner_H^2,
    AUTHOR = {Brenner, S. C. and Wang, K. and Zhao, J.},
     TITLE = {Poincar\'e-{F}riedrichs inequalities for piecewise {${H^2}$}
              functions},
   JOURNAL = {Numer. Funct. Anal. Optim.},
  FJOURNAL = {Numerical Functional Analysis and Optimization. An
              International Journal},
    VOLUME = {25},
      YEAR = {2004},
    NUMBER = {5-6},
     PAGES = {463--478},
      ISSN = {0163-0563,1532-2467},
   MRCLASS = {65N30 (26D15 46E35 65N55)},
       DOI = {10.1081/NFA-200042165},
       URL = {https://doi.org/10.1081/NFA-200042165},
}

@article{Model_Problem_Xia,
  title = {Structural Landscapes in Geometrically Frustrated {S}mectics},
  author = {Xia, J. and MacLachlan, S. and Atherton, T. J. and Farrell, P. E.},
  journal = {Phys. Rev. Lett.},
  volume = {126},
  issue = {17},
  pages = {177801},
  numpages = {6},
  year = {2021},
  month = {Apr},
  publisher = {American Physical Society},
  doi = {10.1103/PhysRevLett.126.177801},
  url = {https://link.aps.org/doi/10.1103/PhysRevLett.126.177801}
}

@article {Ruma_dG,
    AUTHOR = {R. Maity, R. and Majumdar, A. and Nataraj, N.},
     TITLE = {Discontinuous {G}alerkin finite element methods for the
              {L}andau--de {G}ennes minimization problem of liquid crystals},
   JOURNAL = {IMA J. Numer. Anal.},
  FJOURNAL = {IMA Journal of Numerical Analysis},
    VOLUME = {41},
      YEAR = {2021},
    NUMBER = {2},
     PAGES = {1130--1163},
      ISSN = {0272-4979,1464-3642},
   MRCLASS = {65N30 (35J15 65N12 76A15 82D30 82M10)},
MRREVIEWER = {Long\ An\ Ying},
       DOI = {10.1093/imanum/draa008},
       URL = {https://doi.org/10.1093/imanum/draa008},
}

@article {Gouranga_dG,
    AUTHOR = {Carstensen, C. and Mallik, G. and Nataraj, N.},
     TITLE = {{\it {A} priori} and {\it a posteriori} error control of
              discontinuous {G}alerkin finite element methods for the von
              {K}\'arm\'an equations},
   JOURNAL = {IMA J. Numer. Anal.},
  FJOURNAL = {IMA Journal of Numerical Analysis},
    VOLUME = {39},
      YEAR = {2019},
    NUMBER = {1},
     PAGES = {167--200},
      ISSN = {0272-4979,1464-3642},
   MRCLASS = {65N30 (35J58 35Q74)},
       DOI = {10.1093/imanum/dry003},
       URL = {https://doi.org/10.1093/imanum/dry003},
}

@article{Regular_Solution,
  title={Approximation methods for nonlinear problems with application to two-point boundary value problems},
  author={H. B. Keller},
  journal={Math. Comput.},
  year={1975},
  volume={29},
  pages={464-474},
  url={https://api.semanticscholar.org/CorpusID:15724196}
}

@book{Ciarlet_book,
  title={The Finite Element Method for Elliptic Problems},
  author={Ciarlet, P. G.},
  isbn={9780444850287},
  lccn={77024477},
  url={https://books.google.co.in/books?id=r2UsngEACAAJ},
  year={1978},
  publisher={North-Holland Publishing Company}
}

@techreport{Poincare_Suli,
  author      = {Lasis, A. and S{\"u}li, E.},
  title       = {Poincar{\'e}-type inequalities for broken {S}obolev spaces},
  institution = {Oxford Univ. Comput. Lab.},
  address     = {Oxford, UK},
  number      = {03/10},
  year        = {2003}
}

@article{SULI_dG_formulation,
title = {hp-version interior penalty {DGFEM}s for the biharmonic equation},
journal = {Computer. Meth. Appl. Mech. Engin.},
volume = {196},
number = {13},
pages = {1851-1863},
year = {2007},
issn = {0045-7825},
doi = {https://doi.org/10.1016/j.cma.2006.06.014},
url = {https://www.sciencedirect.com/science/article/pii/S0045782506003756},
author = {E. Süli and I. Mozolevski}
}

@article{Interpolation_Babuska,
author = {Babuska, I. and Suri, M.},
year = {1987},
month = {01},
pages = {199--238},
title = {The h – p Version of the Finite Element Method with Quasiuniform Meshes},
volume = {21},
journal = {ESAIM : M2AN},
doi = {10.1051/m2an/1987210201991}
}

@incollection {Brenner_2010,
    AUTHOR = {Brenner, S. C.},
     TITLE = {{$C^0$} interior penalty methods},
 BOOKTITLE = {Frontiers in numerical analysis---{D}urham 2010},
    SERIES = {Lect. Notes Comput. Sci. Eng., edited by J. Blowey and M. Jensen},
    VOLUME = {85},
     PAGES = {79--147},
 PUBLISHER = {Springer, Heidelberg},
      YEAR = {2012},
      ISBN = {978-3-642-23913-7; 978-3-642-23914-4},
   MRCLASS = {65N30 (65N15)},
MRREVIEWER = {H.\ P.\ Dikshit},
       DOI = {10.1007/978-3-642-23914-4\_2},
       URL = {https://doi.org/10.1007/978-3-642-23914-4_2},
}

\appendix

\section{Derivation of the dG formulation}\label{appen: discreter formulation derivation}
In this section, we derive the dG formulation corresponding to \eqref{pde}-\eqref{boundary}, and mainly focus on the formulation of $A_h(\bullet,\bullet)$ and $L_h(\bullet)$ in \eqref{discreteProb}, as the derivation of $(DW(\bullet),\bullet)$ is straightforward.   
Assume $u\in H^4(\Omega)$, multiply \eqref{pde} by $v\in P_2(\T)$, and integrate over $K\in \T$ to obtain
\begin{align}\label{EL}
     a_0 \int_K \nabla\cdot(\nabla\cdot {D}^2 u) v\dx + \int_K (a_1 u+a_2 u^2+a_3 u^3) v\dx= 0 &\text{ in }\; \Omega.
\end{align}
For $K \in \T$, let $n$ and $\tau$ be the unit normal and tangent on  boundary $\partial K.$
Integration by parts (twice) of the first term in the above displayed inequality (omitting $a_0$ for convenience) leads to
\begin{align}\label{equn2: dG-formult}
   &  \int_{K} (\nabla\cdot(\nabla\cdot D^2 u))v\dx= - \int_{K} (\nabla\cdot D^2 u)\cdot\nabla v \dx+  \int_{\partial K} (\nabla\cdot D^2 u)\cdot n v\ds \notag \\&
    = \int_{K} D^2 u: D^2 v \dx - \int_{\partial K} (D^2 u \: n)\cdot\nabla v \ds + \int_{\partial K} (\nabla\cdot D^2 u)\cdot n  v \ds.
\end{align}
Since the discrete formulation involves test and trial functions in $V_h$, the second boundary integral on the right-hand side of \eqref{equn2: dG-formult} is omitted from the bilinear form, as this term vanishes for functions in $V_h$.
The identity
$\nabla v=(\partial v/\partial {n}) \: n + (\partial v/\partial \tau) \:\tau$
applied to the  first boundary integral term on the right hand side of \eqref{equn2: dG-formult} reveals
\begin{equation}\label{equn2B: dG-formult} 
    \int_{\partial K} (D^2 u \: n)\cdot\nabla v \ds 
 = \int_{\partial K} \big(({\partial v}/{\partial {n}})({\partial^2 u}/{\partial {n}^2})+({\partial v}/{\partial \tau})({\partial^2 u}/{\partial {n} \partial\tau})\big)\ds .
\end{equation}
For any interior edge $e$ shared by two triangles $K_+$ and $K_-$, recall that the unit normal pointing from $K_+$ to $K_-$ is denoted as $n_e .$  
Simple algebraic  manipulation with the identity $a_1 b_1 -a_2 b_2= \frac{a_1+a_2}{2}(b_1-b_2)+(a_1-a_2) \frac{b_1+b_2}{2}$ for all $a_1,a_2, b_1,b_2 \in \mathbb{R}$ in the second term of \eqref{equn2B: dG-formult} shows that on a common edge $e\in \Eint$ with $e=\partial K_+\cap \partial K_-$,
\begin{align*}
  &\int\limits_{(\partial K_+\cap e)\cup (\partial K_-\cap e)}  ({\partial v}/{\partial {n}})({\partial^2 u}/{\partial {n}^2}) \ds \\
 &\qquad
 = \int_e  \big( (\nabla v|_{K_+}\cdot  n_e ) (n_e\cdot D^2 u|_{K_+}\;  n_e ) +(\nabla v|_{K_-}\cdot (- n_e )) ((-n_e)\cdot D^2 u|_{K_-}\;  (-n_e) ) \big)\ds\\&
 \qquad=\int_e  \big( \left\{ {\partial^2 u}/{\partial {n}^2} \right\}_e  \left[{\partial v}/{\partial {n}}\right]_e \ds, %
\end{align*}
where the last identity follows from $\left[ {\partial^2 u}/{\partial {n}^2} \right]_e =0$ for all $e\in \E_\I$ since $u\in H^4(\Omega).$ 
For a symmetric discrete bilinear form, we add  a zero term owing to $\left[{\partial u}/{\partial {n}}\right ]_e =0$  and obtain 
\begin{align}\label{equn3: dG-formult}
    \sum_{K\in\T} &\int_{\partial K} ({\partial v}/{\partial {n}})({\partial^2 u}/{\partial {n}^2}) \ds\notag\\
    &= \sum_{e\in\Eint} \int_e  \big( \left\{ {\partial^2 u}/{\partial {n}^2} \right\}_e  \left[{\partial v}/{\partial {n}}\right]_e + \left\{{\partial^2 v}/{\partial {n}^2} \right\}_e  \left[{\partial u}/{\partial {n}}\right]_e  \big)\ds
 +\sum_{e\in\Ebdry} \int_e  ({\partial^2 u}/{\partial {n}^2})({\partial v}/{\partial {n}})\ds\notag\\
 &= \sum_{e\in\Eint} \int_e  \big( \left\{ {\partial^2 u}/{\partial {n}^2} \right\}_e  \left[{\partial v}/{\partial {n}}\right]_e + \left\{{\partial^2 v}/{\partial {n}^2} \right\}_e  \left[{\partial u}/{\partial {n}}\right]_e  \big)\ds  +\sum_{e\in\Ebdry} \int_e  g_2({\partial v}/{\partial {n}})\ds,
\end{align}
where the boundary conditions \eqref{boundary} are employed for the boundary edge terms in the last step.
A minor modification of arguments applied to the second boundary integral term on the right hand side of \eqref{equn2B: dG-formult} yields
\begin{align}\label{equn4: dG-formult}
    &\sum_{K\in\T} \int_{\partial K} ({\partial v}/{\partial \tau})({\partial^2 u}/{\partial {n} \partial\tau})\ds\notag\\
    &\quad=\sum_{e\in\E} \int_e  \big( \left\{ {\partial^2 u}/{\partial {n}\partial\tau} \right\}_e  \left[{\partial v}/{\partial \tau}\right]_e + \left\{{\partial^2 v}/{\partial {n}\partial\tau} \right\}_e  \left[{\partial u}/{\partial \tau}\right]_e  \big)\ds-\sum_{e\in\Ebdry} \int_e  ({\partial^2 v}/{\partial {n}\partial\tau})({\partial u}/{\partial \tau})\ds\notag\\
    &\quad=\sum_{e\in\E} \int_e  \big( \left\{ {\partial^2 u}/{\partial {n}\partial\tau} \right\}_e  \left[{\partial v}/{\partial \tau}\right]_e + \left\{{\partial^2 v}/{\partial {n}\partial\tau} \right\}_e  \left[{\partial u}/{\partial \tau}\right]_e  \big)\ds-\sum_{e\in\Ebdry} \int_e  ({\partial^2 v}/{\partial {n}\partial\tau})({\partial g_1}/{\partial \tau})\ds.
\end{align}
To enforce the continuity of the solution at the interface of the elements, the penalty terms $\frac{\sigma_{1,e}}{ h_e  ^3}\int_e  [u]_e [v]_e\ds$ and $\frac{\sigma_{2,e}}{ h_e  }\int_e  \left[{\partial u}/{\partial {n}}\right]_e\left[{\partial v}/{\partial {n}}\right]_e\ds$ for all $e\in \E_\I$ are added in the discrete formulation. Note that these terms are zero for smooth  $u\in H^4(\Omega)$ as $[u]_e =0=\left[{\partial u}/{\partial {n}}\right]_e .$ 
The Dirichlet boundary condition is penalized by introducing the term  
$\frac{\sigma_{1,e}}{ h_e  ^3}\int_e  (u-g_1) v\ds$ for all $e\in \Ebdry.$
A substitution of \eqref{equn3: dG-formult}--\eqref{equn4: dG-formult} into \eqref{equn2: dG-formult}, followed by the introduction of the aforementioned penalty terms, leads to
\begin{align*}
    &\sum_{K\in\T} \int_{K} (\nabla\cdot(\nabla\cdot D^2 u))v \dx=a_{\rm pw}(u,v)-J(u,v)-J(v,u) + J_\sigma(u,v)  \\
    &-\sum_{e\in\Ebdry} \frac{\sigma_{1,e}}{ h_e  ^3}\int_e  {g_1 } v\ds
 +\sum_{e\in\Ebdry} \int_e  ({{\partial g_1 }/{\partial \tau}} )({\partial^2 v}/{\partial {n}\partial\tau})\ds  -\sum_{e\in\Ebdry} \int_e  g_2 \:({\partial v}/{\partial {n}})\ds,
\end{align*}
where the bilinear forms $a_{\pw}(\bullet,\bullet), J(\bullet, \bullet),$ and $J_{\sigma}(\bullet, \bullet)$ are defined by
\begin{align*}
   & a_{\pw}(w,v):=\sum\limits_{K\in\T}\int _{K} D^2 w: D^2 v \dx,\\
&J(w,v):=\sum_{e\in\Eint} \int_e  \{\partial^2 w/\partial {n}^2\}_e [\partial v/\partial {n}]_{e}\ds+\sum_{e\in\E} \int_e  \{\partial^2 w/\partial {n} \partial {\tau}\}_e [\partial v/\partial {\tau}]_{e}\ds,\\
 &  J_{\sigma}(w,v):=\sum_{e\in\E} \frac{\sigma_{1,e}}{ h_e ^3}\int_e  [w]_e [v]_e\ds+\sum_{e\in\Eint} \frac{\sigma_{2,e}}{ h_e }\int_e  \left[{\partial w}/{\partial {n}}\right]_e\left[{\partial v}/{\partial {n}}\right]_e\ds.
\end{align*}
A subsequent substitution into \eqref{EL}, together with the definitions
\begin{align*}
&A_h(w,v):=a_0\big( a_{\pw}(w,v)-J(w,v)-J(v,w)+J_{\sigma}(w,v) \big),\\
 &(DW(w),v):=\int _{\Omega}(a_1 w+a_2w^2+a_3 w^3) v \dx,\quad \text{ and}\\   
 &L_{h}(v):=a_0\sum\limits_{e\in\Ebdry}\int _e \big( g_2(\partial v/\partial n)-({\partial g_1 }/{\partial {\tau}}) \: ({\partial^2v}/{\partial {n}\partial {\tau}})+\frac{\sigma_{1,e}}{ h_e ^3} g_1  v\big)\ds
\end{align*}
yields the following dG formulation: find $u\in V_h$ such that
\begin{align*}
A_h(u,v) +(DW(u),v)-L_{h}(v)=0 \quad \text{ for all } v\in V_h.
\end{align*}

\end{document}